\documentclass[preprint,11pt,nopreprintline]{elsarticle}
\usepackage[a4paper,margin=27mm]{geometry}
\usepackage{amsmath,amssymb,amsthm,mathtools,booktabs,microtype}
\usepackage{tikz}
\usepackage[hidelinks]{hyperref}
\journal{European Journal of Combinatorics}
\hypersetup{pdftitle={The all-ones class in sandpile groups of wired rectangles at the prime two},
  pdfauthor={Hankun He},pdfsubject={Algebraic combinatorics}}
\newtheorem{theorem}{Theorem}[section]
\newtheorem{proposition}[theorem]{Proposition}
\newtheorem{lemma}[theorem]{Lemma}
\newtheorem{corollary}[theorem]{Corollary}
\theoremstyle{remark}
\newtheorem{remark}[theorem]{Remark}
\newtheorem{example}[theorem]{Example}
\newcommand{\Z}{\mathbb Z}
\newcommand{\Q}{\mathbb Q}
\newcommand{\F}{\mathbb F}
\newcommand{\one}{\mathbf 1}
\newcommand{\vTwo}{\nu_2}
\DeclareMathOperator{\ord}{ord}
\DeclareMathOperator{\den}{den}
\DeclareMathOperator{\diag}{diag}
\begin{document}
\begin{frontmatter}
\title{The all-ones class in sandpile groups\\of wired rectangles at the prime two}
\author[uw]{Hankun He\corref{corresponding}}
\ead{hankunhe@uw.edu}
\cortext[corresponding]{Corresponding author.}
\address[uw]{University of Washington, 1410 NE Campus Parkway, Seattle, WA 98195, USA}
\begin{abstract}
Adding one grain of sand at every nonsink vertex of the wired $m\times n$ grid and stabilizing acts on the recurrent sandpiles as translation by the all-ones class in the sandpile group $K$. Put $g=\gcd(m+1,n+1)$. We locate this class in the $2$-primary part of $K$ up to automorphisms, answering a question that Akyar et al.\ (2026) raised for squares, and we describe the group of orbits: at odd primes the class generates a direct summand, and at two we determine the quotient. We also give a different proof of the decomposition of the $2$-primary part of $K$ found by Akyar, Delchev, Lupercio, Serrano, and Shkolnikov (2026). The period of the translation is the exponent of the subgroup fixed by both midline reflections, whose $2$-primary part we determine. Hence the all-ones and all-twos classes have the same order exactly when $g=1$, answering a question of Florescu et al.\ (2015). The $2$-adic valuations of the denominators of the discrete Poisson solution are periodic modulo $g$ and form nested patterns of square rings and diagonals. We determine these valuations at every vertex, count the vertices of each valuation, and find the solution modulo the $2$-adic integers. On one family of vertices the valuations depend on $2$-adic zeros that can be computed to any precision. Finally, we find the exact power of two in the domino tiling numbers of even-by-even M\"obius boards and give a $2$-adic proof of Pachter's formula (1997) for odd-by-even rectangles.
\end{abstract}
\end{frontmatter}
\thispagestyle{plain}

\section{Introduction}
Add one grain of sand at every nonsink vertex of a wired rectangular grid and stabilize. What is the period of this operation on the recurrent sandpiles? This question of Irena Swanson, recorded by Florescu, Morar, Perkinson, Salter, and Xu \cite[\S6, question~2]{dominos}, asks for the order of the all-ones class in the sandpile group of the grid. Akyar et al.~\cite{square} recently determined the exact power of two in this order on square grids. They also asked for the structure of the whole sandpile group at the prime two and for the position of the all-ones class in it \cite[\S4]{square}. Akyar, Delchev, Lupercio, Serrano, and Shkolnikov have since determined this structure on every rectangle \cite[Theorem~7.1]{rings}. We give a different proof, locate the all-ones class on every rectangle, and describe the orbits of Swanson's operation.

Let $m,n\ge1$. Replace every missing nearest neighbor of the $m\times n$ grid by a common sink, counting sink edges with multiplicity. Denote the adjacency matrix of a path on $k$ vertices by $D_k$. The reduced Laplacian and the sandpile group are
\begin{equation}\label{eq:laplacian}
A_{m,n}=4I_{mn}-D_m\otimes I_n-I_m\otimes D_n,\qquad
K_{m,n}=\Z^{mn}/A_{m,n}\Z^{mn}.
\end{equation}
The matrix $A_{m,n}$ is positive definite, since its quadratic form is a Dirichlet energy. For a finite abelian group $G$ write $G_{(p)}$ for its $p$-primary subgroup and $G^j$ for the direct sum of $j$ copies of $G$, with $G^0$ the trivial group. We write $\nu_p$ for the $p$-adic valuation, with $\nu_p(0)=+\infty$, and throughout the paper we put
\[
g=\gcd(m+1,n+1),\qquad r=\vTwo(m+1),\qquad s=\vTwo(n+1).
\]
Our main results are Theorems~\ref{thm:position} and~\ref{thm:depth}. Theorem~\ref{thm:position} locates the all-ones class in the $2$-primary part of $K_{m,n}$ up to automorphisms; together with Corollary~\ref{cor:orbits}, it determines the group of orbits of Swanson's operation. Theorem~\ref{thm:depth} determines, at every vertex, the $2$-adic valuation of the denominator of the solution of $A_{m,n}w=\one$, where $\one$ is the all-ones vector. We first recall the decomposition of the $2$-primary part of $K_{m,n}$, which Akyar et al.\ also obtained \cite[Theorem~7.1]{rings}. Our proof of it in Section~\ref{sec:full} supplies the Smith data used to locate the all-ones class and the rational parametrization used again in Section~\ref{sec:corner}.

\begin{theorem}[The sandpile group at two; {see also \cite[Theorem~7.1]{rings}}]\label{thm:full}
Let $t=\min(r,s)=\vTwo(g)$. Then
\[
(K_{m,n})_{(2)}\simeq\bigoplus_{j=1}^{t}\Z/2^{|r-s|+2j}\Z\ \oplus\ \bigl(\Z/2^{\max(r,s)+3}\Z\bigr)^{g-1-t}.
\]
\end{theorem}
For instance, $(K_{3,3})_{(2)}\simeq\Z/4\Z\oplus\Z/16\Z\oplus\Z/32\Z$, and $(K_{m,m})_{(2)}\simeq(\Z/8\Z)^m$ for even $m$. Since $|K_{m,n}|$ is the number of spanning trees of the wired grid, Theorem~\ref{thm:full} also shows that the $2$-adic valuation of this number is $(g-1)(\max(r,s)+3)-2t$; see also \cite[\S7.7]{rings}.

\subsection{The symmetric subgroup and the all-ones class}
Write $H_{m,n}$ for the subgroup of $K_{m,n}$ fixed by both coordinate reflections, and set
\[
w=A_{m,n}^{-1}\one,\qquad L(m,n)=\ord_{K_{m,n}}([\one]).
\]
The period $L(m,n)$ is the least positive integer $k$ for which $kw$ is integral, and hence the least common multiple of the reduced denominators $\den(w_{ij})$.

\begin{theorem}[The symmetric subgroup]\label{thm:structure}
The all-ones order $L(m,n)$ equals the exponent of $H_{m,n}$, and
\begin{equation}\label{eq:structure}
(H_{m,n})_{(2)}\simeq
\begin{cases}
(\Z/2\Z)^{(g-1)/2}, & \text{at least one of $m,n$ even},\\[2pt]
(\Z/2\Z)^{g/2}, & m,n\text{ odd},\ r\ne s,\\[2pt]
\Z/2^{s+1}\Z\ \oplus\ (\Z/2^{s+2}\Z)^{g/2-1},
    & m,n\text{ odd},\ r=s .
\end{cases}
\end{equation}
\end{theorem}

\begin{corollary}[All-ones order]\label{cor:valuation}
The $2$-adic valuation of the period is
\[
\vTwo L(m,n)=
\begin{cases}
0,   & g=1,\\
1,   & g>1\text{, and $g$ is odd or }r\ne s,\\
2,   & g=2\text{ and }r=s,\\
s+2, & g>2\text{ is even and }r=s.
\end{cases}
\]
\end{corollary}
\begin{proof}
Take exponents in \eqref{eq:structure}, using exponent one for the trivial group. The parity of $g$ distinguishes the first case of \eqref{eq:structure} from the other two. In the third case a factor of order $2^{s+2}$ occurs exactly when $g>2$. For $g=2$ and $r=s$ we have $s=\vTwo(g)=1$, so the single factor has order four.
\end{proof}

For example, the $5\times9$ and $5\times17$ rectangles both have $r=s=1$, but $g=2$ and $g=6$, respectively, so $\vTwo L(5,9)=2$ while $\vTwo L(5,17)=3$. For $m=n$, Corollary~\ref{cor:valuation} recovers the theorem of Akyar et al.~\cite{square}: $\vTwo L(n,n)$ is $\vTwo(n+1)+2$ for odd $n\ge3$, $2$ for $n=1$, and $1$ for even $n$. Our argument does not rely on their result. For odd $n$, Section~\ref{sec:smith} computes the $2$-primary part of $H_{n,n}$ directly, using a finite-difference version of their remainder calculation. Even $n$ is covered by the even-side case in Section~\ref{sec:even}.

\begin{corollary}\label{cor:twos}
The all-ones and all-twos classes have the same order if $g=1$. Otherwise the all-ones class has twice the order of the all-twos class.
\end{corollary}
\begin{proof}
The order of $2x$ is $\ord(x)/\gcd(2,\ord(x))$, and $L(m,n)$ is even exactly when $g>1$.
\end{proof}
Corollary~\ref{cor:twos} answers the question of Florescu et al.~\cite[\S6, question~2]{dominos} as to which of the two possibilities in \cite[Proposition~25(3)]{dominos} occurs. On square grids it also follows from the theorem of Akyar et al.~\cite{square} recalled above, and for even squares it appears in \cite[Proposition~2.4]{novgorodtsev}. In addition, Section~\ref{sec:fold} gives a direct proof modulo two.

The next theorem locates the all-ones class in the decomposition of Theorem~\ref{thm:full}. If $g=1$, the group $(K_{m,n})_{(2)}$ is trivial.
\begin{theorem}[Position of the all-ones class]\label{thm:position}
Let $g>1$ and $t=\min(r,s)$, and consider the image of the all-ones class in $(K_{m,n})_{(2)}$.
\begin{enumerate}
\item[(a)] If $r=s\ge1$ and $g>2$, this image is $e+2f$, where $e$ and $f$ generate a direct summand $\langle e\rangle\oplus\langle f\rangle\simeq\Z/4\Z\oplus\Z/2^{s+3}\Z$. If $r=s=1$ and $g=2$, it generates $(K_{m,n})_{(2)}\simeq\Z/4\Z$.
\item[(b)] If $r\ne s$ or $r=s=0$, this image is $2^{E-1}f$, where $f$ generates a direct summand of order $2^E$. Here $E=\max(r,s)+3$ if $t=0$, and $E=|r-s|+\min(2t,t+3)$ if $t\ge1$.
\item[(c)] Let $Q$ be the quotient of $(K_{m,n})_{(2)}$ by the subgroup generated by this image. In case~(a) with $g>2$, write $(K_{m,n})_{(2)}=\langle e\rangle\oplus\langle f\rangle\oplus C$; then $Q\simeq\Z/8\Z\oplus C$. If $r=s=1$ and $g=2$, then $Q=0$. In case~(b), write $(K_{m,n})_{(2)}=\langle f\rangle\oplus C$; then $Q\simeq\Z/2^{E-1}\Z\oplus C$.
\end{enumerate}
\end{theorem}
Theorem~\ref{thm:position} answers the second question of Akyar et al.~\cite[\S4]{square} mentioned above. Adding one grain of sand at every nonsink vertex and stabilizing acts on the recurrent sandpiles as translation by the all-ones class. Its orbits are therefore the cosets of the subgroup generated by this class, and they form the group $K_{m,n}/\langle[\one]\rangle$, whose $2$-primary part is the group $Q$ of part~(c). In the group $\Z/4\Z\oplus\Z/16\Z\oplus\Z/32\Z$ of the $3\times3$ square, for example, the all-ones class has order $16$. It is the sum of an element of order four and twice an element of order $32$, so $Q\simeq\Z/8\Z\oplus\Z/16\Z$. The element $(0,1,0)$ also has order $16$ and is not twice another element, but the quotient by it is $\Z/4\Z\oplus\Z/32\Z$. Thus the order of the all-ones class, together with the fact that it is not divisible by two, does not determine its position. Directly, the reduced Laplacian of the $3\times3$ grid has nontrivial invariant factors $4,112,224$, and the matrix obtained from it by appending the column $\one$ has $56,112$. So the orbits form the group $\Z/56\Z\oplus\Z/112\Z$, and $L(3,3)=4\cdot112\cdot224/(56\cdot112)=16$.

At odd primes the position is forced. For an odd prime $p$, averaging over the two reflections projects $(K_{m,n})_{(p)}$ onto $(H_{m,n})_{(p)}$, in which the all-ones class has the largest possible order by Theorem~\ref{thm:structure}. Hence its image generates a direct summand of $(K_{m,n})_{(p)}$, of order $p^{\nu_pL(m,n)}$, and $(K_{m,n}/\langle[\one]\rangle)_{(p)}$ is obtained from $(K_{m,n})_{(p)}$, which Akyar et al.\ determined \cite{rings}, by deleting one cyclic factor of this order if $\nu_pL(m,n)>0$ (Corollary~\ref{cor:orbits}). In the example above, $\nu_7L(3,3)=0$, and the two factors of order seven are untouched. Together with Theorem~\ref{thm:position}, it follows that the subgroup generated by the all-ones class is a direct summand of $K_{m,n}$ exactly when $g=1$, or $g=2$ and $r=s$.

\subsection{Where the denominators occur}
\begin{figure}[!t]
\centering
\input{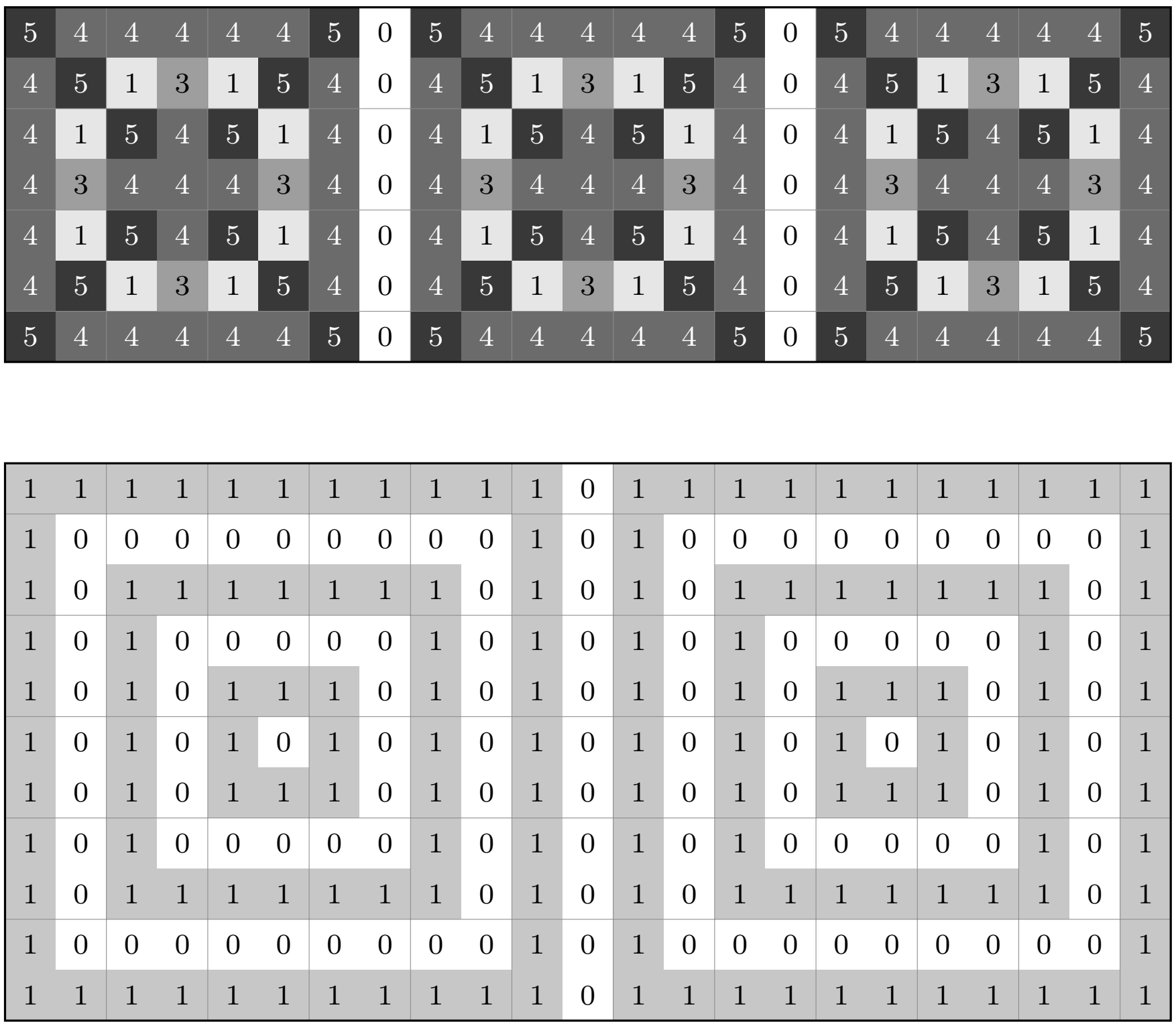}
\caption{Denominator depths $\delta(i,j)=\vTwo(\den(w_{ij}))$, with $i$ indexing rows and $j$ columns. Top: the wired $7\times23$ grid, where $g=8$ and $r=s=3$, so that $\vTwo L(7,23)=5$. Columns $8$ and $16$ have depth zero, and each $7\times7$ block repeats the depths of the $7\times7$ square. In each block the maximal depth $5$ occurs on the diagonals except at their crossing. Off the diagonals, the first and third rings have depth $4$, and the second ring has depth $3$ at its vertices with even coordinates and depth $1$ at the others (Theorem~\ref{thm:depth}(d)). Bottom: the wired $11\times23$ grid, where $g=12$ and $r=2\ne3=s$, so that $\vTwo L(11,23)=1$. Column $12$ has depth zero, and each $11\times11$ block consists of concentric rings of depths $1$ and $0$ (Theorem~\ref{thm:depth}(c)). The two panels use separate gray scales.}\label{fig:depth}
\end{figure}

We call $\delta(i,j)=\vTwo(\den(w_{ij}))$ the \emph{denominator depth} of the vertex $(i,j)$; its maximum over the grid is $\vTwo L(m,n)$. Equivalently, $\delta(i,j)$ is the $2$-adic valuation of the order of $w_{ij}$ in $\Q/\Z$, and $w_{ij}$ represents the value of the monodromy pairing of $K_{m,n}$ at the classes of the vertex $(i,j)$ and of $\one$ \cite[Proposition~3.7]{shokrieh}. Akyar et al.\ display the depths on the $31\times31$ square \cite[Figure~1]{square}. They suggest that the nested pattern reflects a structure finer than the order, and they ask whether the monodromy pairing can explain it \cite[\S4]{square}. Theorem~\ref{thm:depth} explains this pattern on every rectangle (Figure~\ref{fig:depth}). For $0\le i,j\le g-1$ we write $\delta_{g-1}(i,j)$ for the depth on the square of side $g-1$, with the convention that $\delta_{g-1}(i,j)=0$ when $ij=0$.

\begin{theorem}[Denominator depth]\label{thm:depth}
Let $1\le i\le m$ and $1\le j\le n$, and let $i_0,j_0\in\{0,\dots,g-1\}$ be the residues of $i$ and $j$ modulo $g$.
\begin{enumerate}
\item[(a)] The corner has the largest depth: $\delta(1,1)=\vTwo L(m,n)$.
\item[(b)] The depth $\delta(i,j)$ depends only on $i_0$ and $j_0$, and $\delta(i,j)=0$ when $i_0j_0=0$.
\item[(c)] If a side is even, or if $m,n$ are odd with $r\ne s$, then $\delta(i,j)=1$ when $\min(i_0,j_0,g-i_0,g-j_0)$ is odd, and $\delta(i,j)=0$ when it is even.
\item[(d)] If $m,n$ are odd with $r=s$, then $\delta(i,j)=\delta_{g-1}(i_0,j_0)$. If moreover $g\ge4$, the depths on the square of side $g-1$ are as follows. For $1\le k\le l\le g/2$, which represent all vertices of this square up to its symmetries,
\[
\delta_{g-1}(k,l)=
\begin{cases}
s+2,&k=l<g/2,\\
s+1,&k=l=g/2,\\
\max\bigl(0,s+1-\vTwo(k)\bigr),&k<l\text{, and $l$ is even or }k\not\equiv g/2\ (\mathrm{mod}\ 2).
\end{cases}
\]
In the remaining case, where $k<l$, $l$ is odd, and $k\equiv g/2\pmod2$, suppose first that $4\nmid g$. Then $\delta_{g-1}(k,l)=0$ if $l\equiv g/2\pmod4$, and $\delta_{g-1}(k,l)=1$ otherwise. If $4\mid g$ and $8\nmid k$, then $\delta_{g-1}(k,l)=\max\bigl(0,s-2\vTwo(k)\bigr)$. If $8\mid k$, there are $2$-adic integers $z_{k,1}\equiv1$ and $z_{k,3}\equiv3\pmod{16}$, depending only on $k$, such that
\[
\delta_{g-1}(k,l)=\max\bigl(0,s-\vTwo(k)-\vTwo(l-z)\bigr),
\]
where $z$ is the one of the four numbers $\pm z_{k,1}$, $\pm z_{k,3}$ that is congruent to $l$ modulo $8$.
\end{enumerate}
\end{theorem}
By reflection, all four corners have the same depth. Part~(b) says that the depths on any rectangle are determined by a single $(g-1)\times(g-1)$ block, with copies of the block separated by lines of depth zero. The rectangles in~(c) are exactly those with $\vTwo L(m,n)\le1$. For them the block consists of concentric square rings of alternating depth one and zero, starting with depth one on the outer ring, so it depends only on $g$.

When $m,n$ are odd with $r=s$, part~(d) says that each block carries the depths of the square of side $g-1$. Up to the symmetries of this square, every vertex has the form $(k,l)$ with $1\le k\le l\le g/2$, where $k$ is the index of the square ring containing the vertex. If $g\ge4$, the deepest vertices are those on the two diagonals, except the center. Off the diagonals, the depth is determined by the valuation of $k$, apart from an exceptional family that contains about a quarter of the vertices. When $g\equiv2\pmod4$, the exceptional vertices have depth one or zero according to the residue of $l$ modulo four, and Proposition~\ref{prop:twomodfour} determines all entries of $w$ on the square modulo $\Z_2$, not only their denominators.

When $4\mid g$, the depths on the exceptional family form a second nested pattern: they are $\max(0,s-2)$ and $\max(0,s-4)$ on the rings with $\vTwo(k)=1$ and $\vTwo(k)=2$. For $8\mid k$ the depth is at most $\max(0,s-3-\vTwo(k))$, so it vanishes unless $128\mid g$, and if this bound is positive, it is attained exactly when $l\equiv5,7,9,11\pmod{16}$. Below the bound, the depth measures the $2$-adic distance from $l$ to the numbers $\pm z_{k,1}$ and $\pm z_{k,3}$. These are the zeros of explicit $2$-adic functions (Proposition~\ref{prop:stable}), and a finite lifting computes them to any precision; for instance, $z_{8,1}\equiv1409$ and $z_{8,3}\equiv1971\pmod{2^{11}}$. We know no closed form for them, but Corollary~\ref{cor:count} counts the exceptional pairs $(k,l)$ with $8\mid k$ of each positive depth without computing them. On the $127\times127$ square, for example, exactly $256$ vertices have depth one, all with $8\mid k$. Together with the rest of Theorem~\ref{thm:depth}, these counts give the number of vertices of each depth on every rectangle (Section~\ref{sec:computation}), including the $31\times31$ square of Akyar et al.~\cite[Figure~1]{square}.

On the square of side $g-1$ with $4\mid g$, the numbers $4g\,w_{kl}$ with $1\le k\le l\le g/2$ and $k<g/2$ agree modulo $2^{s+2}$, up to an explicit correction by $2^{s+1}$, with the entries of a single array of rational numbers that does not depend on $g$ and is harmonic on the quadrant, and the Poisson equation at the center gives the remaining entry (Proposition~\ref{prop:limit}). In particular, for fixed $k$ and $l$, the entry $4g\,w_{kl}$ of the square of side $g-1$ converges $2$-adically as $\vTwo(g)\to\infty$. Together with part~(c) and the reduction to the square in Proposition~\ref{prop:equal}, these results determine $w$ modulo $\Z_2$ at every vertex of every rectangle. For $g=2$ the square has a single vertex, of depth two. The denominators themselves can differ between the rectangle and the square (Example~\ref{ex:five-seventeen}), and the corner need not carry the odd part of the period: $L(17,17)/\den(w_{1,1})=37$.

\subsection{Domino tilings}
Florescu et al.~\cite{dominos} identified the orders of symmetric sandpile subgroups with numbers of domino tilings. For $p,q\ge1$ let $D(p,q)$ be the number of domino tilings of the board with $p$ rows and $q$ columns. Let $D_{\mathrm M}(2a,2b)$ be the number of tilings of the $2a\times2b$ board whose left and right edges are joined with a twist, so that row $i$ meets row $2a+1-i$ across the seam.
\begin{theorem}[Domino tilings]\label{thm:tilings}
For $a,b\ge1$,
\[
\begin{aligned}
\vTwo D(2a,2b)&=\tfrac12\bigl(\gcd(2a+1,2b+1)-1\bigr),\\
\vTwo D_{\mathrm M}(2a,2b)&=\tfrac12\bigl(\gcd(2a+1,2b)-1\bigr),\\
\vTwo D(2a,2b-1)&=\tfrac12\bigl(\gcd(2a+1,2b)-1\bigr)\bigl(\vTwo(b)+3\bigr).
\end{aligned}
\]
\end{theorem}
The first formula is equation~(12) of Pachter \cite{pachter}, who asks for a combinatorial proof and credits Saldanha with the observation that it follows from the methods that John, Sachs, and Zernitz \cite{jsz} used for squares; see also \cite[\S8.3.2, p.~128]{pachter-thesis}. The third formula is equation~(13) of \cite{pachter}, stated there for the transposed board as $\vTwo N(2n+1,2m)=\frac12(\gcd(n+1,2m+1)-1)(3+j)$ with $j=\vTwo(n+1)$; to compare, put $n+1=b$ and $m=a$. Pachter expected it to follow by similar methods, but reported that it had only been checked numerically and remained to be verified algebraically. Pachter's thesis \cite[\S8.3.2, p.~128]{pachter-thesis} adds that R.~J. Chapman had since established it algebraically, citing a personal communication. As we have not found a published proof, we give a $2$-adic one in Section~\ref{sec:even}. Barkley and Liu \cite[Corollary~4.11]{channels} showed that $2^{(\gcd(p+1,q+1)-1)/2}$ divides $D(p,q)$ when $pq$ is even. For the boards in the third formula the exact exponent is $\vTwo(b)+3$ times theirs, so it exceeds their bound exactly when $\gcd(2a+1,2b)>1$. We have not found the second formula in the literature; Remark~\ref{rem:sector} shows that it also follows from the third. Perkinson \cite{perkinson} recently gave a bijective proof that the number of tilings of the M\"obius board is a weighted count of the tilings of the ordinary board, which answers another question of Florescu et al.

For example, the ordinary and M\"obius $4\times4$ boards have $36$ and $71$ tilings \cite[Examples~16 and~21]{dominos}, of valuations $2$ and $0$, and the $2\times11$ board has $D(2,11)=144=2^4\cdot9$ tilings, as the third formula predicts with $a=1$ and $b=6$.

\subsection{Methods and organization}
Section~\ref{sec:fold} folds the grid. The symmetric subgroup is the cokernel of a folded Laplacian, which we identify with the additive group of $\Z[X]/(f_m(X),f_n(4-X))$ for explicit Chebyshev polynomials $f_\ell$ (Proposition~\ref{prop:presentation}). In this ring the additive order of $1$ is the exponent, so $L(m,n)$ becomes a ring-theoretic invariant. When both sides are odd, Section~\ref{sec:gcd} uses a Euclidean algorithm on Chebyshev indices to reduce the ideal over $\Z_2$ to that of the square of side $g-1$ when $r=s$, and to $(2,C_{g/2})$ when $r\ne s$ (Theorem~\ref{thm:ideals}). Section~\ref{sec:smith} treats the square by a finite difference. When a side is even, the corresponding folded polynomial splits over an unramified extension of the $2$-adic integers, with roots coming from odd-order roots of unity. Section~\ref{sec:even} evaluates the other polynomial at these roots and applies the same evaluation to Kasteleyn's product for domino tilings.

The full group has a similar presentation $\Z[X]/(P_m(X),P_n(4-X))$, which Section~\ref{sec:full} reduces to the square of side $g-1$: for $g\ge2$, the cyclic factors of $(K_{m,n})_{(2)}$ are those of $(K_{g-1,g-1})_{(2)}$, with orders multiplied by $2^{|r-s|}$ (equation~\eqref{eq:K-local}). A rational parametrization of the curve $z+z^{-1}+w+w^{-1}=4$ then expresses the Smith form of the square through Hankel matrices. Modulo $\Z_2$, these are rescalings of integral Hankel matrices whose leading minors are odd, because certain continued fractions of Laurent series over $\F_2$ have linear partial quotients. Section~\ref{sec:corner} writes every entry of $w$ in terms of spectral weights of coordinate functionals. When $\vTwo L(m,n)\le1$, we determine one row or column modulo two and propagate it across the grid by means of the Poisson equation; on odd squares, we evaluate the spectral formula with the same parametrization as in Section~\ref{sec:full}. On the exceptional vertices of squares with $4\mid g$, we show that the entries, scaled by $4g$, agree modulo $2^{s+2}$ with explicit $2$-adic numbers that do not depend on $g$. We write these numbers as convergent series of polynomials in $k$ and $l$. A finite computation with rational coefficients (Table~\ref{tab:certificate}), together with $2$-adic estimates for the remaining terms, determines their valuations when $8\nmid k$. When $8\mid k$, it shows that, as functions of $l$, they are isometries up to scaling on each class of odd numbers modulo eight, so that their valuations measure the distance from $l$ to a single $2$-adic zero (Proposition~\ref{prop:stable}). An involution of the index set then counts the pairs of each depth in this family without computing the zeros (Corollary~\ref{cor:count}). When $g\equiv2\pmod4$, we carry the evaluation one bit further and determine $w$ modulo $\Z_2$ on the whole square (Proposition~\ref{prop:twomodfour}). This proves Theorem~\ref{thm:depth}. When $4\mid g$, the same evaluation also expresses $w$ modulo $\Z_2$ through a rational harmonic array (Proposition~\ref{prop:limit}). Section~\ref{sec:computation} collects examples, computations, and open questions.

\subsection{Related work}
Bak, Tang, and Wiesenfeld \cite{btw} introduced the sandpile model, and Dhar \cite{dhar} discovered its abelian property. Dhar, Ruelle, Sen, and Verma \cite[\S4]{dhargrid} used elements of order dividing four to show that $K_{m,n}$ needs at least $g-1$ generators, and they proved that the square group $K_{m,m}$ needs exactly $m$. They also determined the invariant factors of $K_{2,n}$ \cite[Appendix~A]{dhargrid}, and they computed those of $K_{m,m}$ for $2\le m\le5$, in agreement with Theorem~\ref{thm:full}. By this theorem, the $2$-primary part alone needs exactly $g-1$ generators.

Akyar, Delchev, Lupercio, Serrano, and Shkolnikov \cite{rings} determine $(K_{m,n})_{(p)}$ for every prime $p$. They start from the same presentation $\Z[X]/(P_m(X),P_n(4-X))$ of the full group, written in the variable $2-X$, and they make $K_{m,n}$ a ring whose unit is the class of a corner. At odd primes $p\nmid m+1$ they prove a law of repetition \cite[Theorem~5.1]{rings}; at two, when $m+1$ is odd, Theorem~\ref{thm:full} shows that multiplying $n+1$ by $2^k$ multiplies the order of every cyclic factor of $(K_{m,n})_{(2)}$ by $2^k$. Their Theorem~7.1 is our Theorem~\ref{thm:full}. They also show that signed folding induces a surjective ring homomorphism from $(K_{m,n})_{(2)}$ onto the corresponding ring of the square of side $g-1$, whose kernel consists of the elements killed by $2^{|r-s|}$; additively, this is~\eqref{eq:K-local} below. Both proofs at two begin with the same reduction of the ideal (Lemma~\ref{lem:full-reduction}) and study a multiplication operator and its inverse through Hankel matrices that have odd leading minors after rescaling. Akyar et al.\ obtain the moments from the differential equation of the Chebyshev polynomials and evaluate the binary determinants by a recurrence over $\F_2$, whereas we use a rational parametrization of the curve $z+z^{-1}+w+w^{-1}=4$ and continued fractions of Laurent series over $\F_2$. They also observe that the all-ones class can have smaller order than the corner \cite[\S7.7]{rings}.

Lang and Shkolnikov \cite{lang-shkolnikov} construct monomorphisms between sandpile groups of grid domains from tilings, and Shkolnikov \cite[\S3]{shkolnikov} describes them for rectangles by folding and deduces divisibility relations between numbers of spanning trees. Florescu et al.~\cite{dominos} identified the symmetric subgroup with the cokernel of the orbit Laplacian and related its order to domino counts. For even squares, Novgorodtsev \cite{novgorodtsev}, who studies the odd part of the subgroup fixed by the dihedral group, also gives a cyclic basis and a presentation of this cokernel in which the constant class corresponds to~$1$ \cite[Lemma~2.3 and Proposition~3.1]{novgorodtsev}, shows that the order of this class is the exponent of the cokernel and that the all-ones class has twice the order of the all-twos class \cite[Proposition~2.4 and its proof]{novgorodtsev}, and finds that the $2$-primary part of this cokernel is elementary abelian \cite[\S3]{novgorodtsev}. Kuperberg \cite{kuperberg} studied how a cokernel refines a matching determinant, and Strehl \cite{strehl} expressed rectangular domino counts as resultants of Chebyshev polynomials; the orders of the two rings above are resultants of the same kind. Strehl also states the $2$-adic valuations of the resultants of the cyclotomic factors of these polynomials \cite[\S3.6, p.~617]{strehl}; added over the common divisors $d>1$ of $2a+1$ and $2b+1$, they give the first formula of Theorem~\ref{thm:tilings} as well. Noferini and Williams \cite{companion} treat Smith forms of polynomials in companion matrices, the type of presentation used here. Cohn \cite{cohn} studied the $2$-adic behavior of the odd part of the domino count of a square.

Tomei and Vieira \cite[Theorem~3]{tomei-vieira} determined the kernel of the adjacency matrix of a grid over an arbitrary field; its dimension is always $g-1$. Modulo two this matrix is the reduction of $A_{m,n}$, so this dimension is the number of cyclic factors of $(K_{m,n})_{(2)}$, and their work applies to the arrays modulo two in Section~\ref{sec:corner}: every such array vanishes on the rows and columns whose index is divisible by $g$, and it is determined by one $(g-1)\times(g-1)$ block through reflections. What remains is to identify the arrays that arise from the Poisson equation and, when $m,n$ are odd with $r=s$, to control the denominators beyond their reduction modulo two. Over $\F_2$, Hemmer gives another proof of the dimension formula \cite[Theorem~3.3]{hemmer} and shows that one more than this dimension is the number of billiard trajectories of slope $\pm1$ through the midpoints of the boundary edges of the $(m+1)\times(n+1)$ rectangle \cite[Corollary~2.15]{hemmer}.

\section{Reflection and the integral presentation}\label{sec:fold}
For a path on $\ell$ vertices, write $h=\lceil\ell/2\rceil$, and let $J_\ell\colon\Z^h\to\Z^\ell$ extend a vector on the first $h$ vertices to the whole path by reflection across the midline. Let $B_\ell$ be the matrix determined by $D_\ell J_\ell=J_\ell B_\ell$. For $h\ge2$ its first $h-1$ rows agree with those of the path adjacency $D_h$. In the last row an odd path counts the preceding vertex twice, while an even path has one neighbor with the same folded coordinate. For instance,
\[
B_5=\begin{pmatrix}0&1&0\\1&0&1\\0&2&0\end{pmatrix},
\qquad
B_6=\begin{pmatrix}0&1&0\\1&0&1\\0&1&1\end{pmatrix}.
\]
The one-dimensional cases are $B_1=(0)$ and $B_2=(1)$.

Put $J=J_m\otimes J_n$ and $Q_{m,n}=4I-B_m\otimes I-I\otimes B_n$, with each identity of the indicated size. Then $A_{m,n}J=JQ_{m,n}$.
\begin{proposition}\label{prop:embedding}
Unfolding identifies the integral cokernel of $Q_{m,n}$ with $H_{m,n}$ and preserves the all-ones class.
\end{proposition}
\begin{proof}
Write $A=A_{m,n}$. If $Ju=Az$ with $z$ integral, then $z=A^{-1}Ju$ is fixed by both reflections. Hence $z=Jv$ for an integral $v$, so $Ju=JQ_{m,n}v$, and $u=Q_{m,n}v$ because $J$ is injective. Conversely, suppose that $[x]$ is fixed, and set $y=A^{-1}x$. For each reflection $\sigma$ the vector $\sigma y-y=A^{-1}(\sigma x-x)$ is integral. Taking fractional parts coordinatewise therefore gives a fixed vector $y'$ with $y'-y$ integral. Then $Ay'$ is a fixed integral representative of $[x]$, so it lies in the image of $J$. Finally, $J$ takes the constant array to the constant array. This is the grid case of \cite[Proposition~10]{dominos}.
\end{proof}

Let $C_j,E_j,P_j$ satisfy the recurrence $q_{j+1}=Xq_j-q_{j-1}$ with initial pairs $(C_0,C_1)=(2,X)$, $(E_0,E_1)=(1,X-1)$, and $(P_{-1},P_0)=(0,1)$. In terms of the Chebyshev polynomials of the first, second, and third kinds,
\[
C_j(X)=2T_j(X/2),\qquad P_j(X)=U_j(X/2),\qquad E_j(X)=V_j(X/2)
\qquad(j\ge0),
\]
where $V_j(\cos\theta)=\cos((j+\tfrac12)\theta)/\cos(\theta/2)$. The recurrence and the initial values give the Laurent identities
\begin{equation}\label{eq:even-roots}
\begin{gathered}
C_h(z+z^{-1})=z^{-h}(z^{2h}+1),\qquad
E_h(z+z^{-1})=z^{-h}\frac{z^{2h+1}+1}{z+1},\\
P_{h-1}(z+z^{-1})=\frac{z^{h}-z^{-h}}{z-z^{-1}}.
\end{gathered}
\end{equation}
The two boundary conditions select the polynomials
\begin{equation}\label{eq:C}
f_{2h-1}=C_h,\qquad f_{2h}=E_h.
\end{equation}
\begin{proposition}\label{prop:presentation}
There is an additive isomorphism
\begin{equation}\label{eq:ring}
H_{m,n}\simeq\Z[X]/\bigl(f_m(X),f_n(4-X)\bigr)
\end{equation}
sending the all-ones class to the multiplicative identity. Consequently $L(m,n)$ equals the exponent of $H_{m,n}$.
\end{proposition}
\begin{proof}
Expanding $\det(XI-B_\ell)$ along the first row gives the path recurrence in the folded length. For odd paths the determinants at $h=1,2$ are $X$ and $X^2-2$. For even paths the initial determinants are the empty determinant $1$ and $X-1$. Thus the characteristic polynomials of the matrices $B_\ell$ are precisely the polynomials in \eqref{eq:C}.

For $h\ge2$ put $\Delta=2I-B_\ell$. Since $\Delta\one=e_1$ and $\Delta$ is tridiagonal, $\Delta^j\one$ is supported on its first $j$ coordinates for $1\le j<h$. For $1\le j<h-1$ the entry $\Delta_{j+1,j}$ equals $-1$ for both path parities, so
\[
(\Delta^{j+1}\one)_{j+1}=-(\Delta^j\one)_j .
\]
Starting from $(\Delta\one)_1=1$, we see that the $j$th entry of $\Delta^j\one$ is $(-1)^{j-1}$. Expansion along the last row now shows that $\one,\Delta\one,\dots,\Delta^{h-1}\one$ form an integral basis. The triangular change to powers of $B_\ell$ has diagonal entries $\pm1$, and for $h=1$ the vector $\one$ is already a basis. Thus $F\mapsto F(B_\ell)\one$ identifies $\Z[X]/(f_\ell)$ with the folded lattice. For odd squares, this cyclic basis and the presentation \eqref{eq:ring} are due to Akyar et al.~\cite[Lemma~3 and Proposition~5]{square}, and for even squares they also appear in \cite[Lemma~2.3 and Proposition~3.1]{novgorodtsev}.

Tensor the two bases. Under the resulting identification of the folded lattice with $\Z[X,Y]/(f_m(X),f_n(Y))$, the matrix $Q_{m,n}$ acts by multiplication by $4-X-Y$, and the constant array corresponds to $1$. The substitution $Y\mapsto 4-X$ identifies the quotient of $\Z[X,Y]/(f_m(X),f_n(Y))$ by $4-X-Y$ with the ring in~\eqref{eq:ring}, so Proposition~\ref{prop:embedding} proves~\eqref{eq:ring}. In this finite ring, any integer $k$ annihilating $1$ also annihilates each element $x$, since $kx=(k1)x$. Thus the additive order of $1$ is the exponent.
\end{proof}

\begin{example}\label{ex:three-five}
For the $3\times5$ rectangle, $f_3=X^2-2$ and $f_5=X^3-3X$. Modulo $X^2-2$ we find $f_5(4-X)\equiv76-47X$. Hence $H_{3,5}\simeq\Z[\sqrt2]/(76-47\sqrt2)$, a group of squarefree order $|76^2-2\cdot47^2|=1358=2\cdot7\cdot97$. It is therefore cyclic, and $L(3,5)=1358$.
\end{example}

For the parity criterion in Corollary~\ref{cor:twos}, it suffices to ask whether the two polynomials in~\eqref{eq:ring} have a common root modulo two.
\begin{proof}[Mod-two proof of Corollary~\ref{cor:twos}]
Put $H=H_{m,n}$. By Proposition~\ref{prop:presentation}, $2\mid L(m,n)$ precisely when $H/2H\ne0$. Since $4-X\equiv X\pmod2$, this quotient is $\F_2[X]/(\overline f_m,\overline f_n)$, where a bar denotes reduction modulo two. It is nonzero precisely when the polynomials have a common root in $\overline{\F}_2$.

Write $x=z+z^{-1}$, where $z$ and $z^{-1}$ are the roots of $Z^2-xZ+1$. By \eqref{eq:even-roots}, $\overline f_\ell(x)=0$ precisely when $z^{\ell+1}=1$, with $z=1$ excluded for even $\ell$. Indeed, in the even case the quotient by $z+1$ takes the value $1$ at $z=1$ after cancellation. If both sides are odd, then $x=0$ is a common root, and $g$ is even. If a side is even, a common root corresponds to a nontrivial $g$th root of unity; as $g$ is then odd, such a root exists exactly when $g>1$. Finally, doubling the all-ones class divides its order by $\gcd(2,L(m,n))$, which proves the claim.
\end{proof}

For example, $f_2=X-1$ gives $L(2,n)=f_n(3)$. If $\mathrm{Fib}_j$ and $\mathrm{Luc}_j$ denote the Fibonacci and Lucas numbers starting at $(0,1)$ and $(2,1)$, respectively, then
\[
L(2,n)=
\begin{cases}\mathrm{Fib}_{n+1},&n\ \text{even},\\
\mathrm{Luc}_{n+1},&n\ \text{odd}.
\end{cases}
\]
Indeed $E_b(3)=\mathrm{Fib}_{2b+1}$ and $C_b(3)=\mathrm{Luc}_{2b}$ by their initial values and the recurrence $u_{b+1}=3u_b-u_{b-1}$.

Write $\Z_p$ for the $p$-adic integers and $\Q_p$ for their fraction field, with $\nu_p(p)=1$. We will use the following lifting property repeatedly.
\begin{lemma}[Lifting units]\label{lem:unit-lift}
Let $\mathcal A$ be a commutative $\Z_2$-algebra that is finitely generated as a $\Z_2$-module. If the image of $u\in\mathcal A$ is a unit in $\mathcal A/2\mathcal A$, then $u$ is a unit in $\mathcal A$.
\end{lemma}
\begin{proof}
Lift an inverse to $v\in\mathcal A$ and write $uv=1-2y$. Since a finitely generated $\Z_2$-module is $2$-adically complete, the series $v\sum_{j\ge0}(2y)^j$ converges in $\mathcal A$, and it is an inverse of $u$.
\end{proof}

\section{Chebyshev ideals and the gcd reduction}\label{sec:gcd}
For $k\ge1$ let $\mathcal A_k=\Z_2[X]/(C_k)$, a free $\Z_2$-module of rank $k$. For $m=2a-1$ and $n=2b-1$, Proposition~\ref{prop:presentation} identifies $(H_{m,n})_{(2)}$ with the additive group of $\Z_2[X]/I_{a,b}$, where
\[
I_{a,b}=(C_a(X),C_b(4-X)).
\]
The substitution $X=z+z^{-1}$ is injective from $\Z[X]$ to $\Z[z,z^{-1}]$ and gives $C_k(X)=z^k+z^{-k}$. We use the resulting identities
\begin{equation}\label{eq:identities}
C_{uv}=C_u\circ C_v,\qquad
C_uC_v=C_{u+v}+C_{u-v},\qquad C_{-k}=C_k.
\end{equation}
Also $C_k(-X)=(-1)^kC_k(X)$. For odd $q$, write
\begin{equation}\label{eq:odd-factor}
C_q(X)=XG_q(X),\qquad G_q(0)=(-1)^{(q-1)/2}q.
\end{equation}
Indeed $G_q(0)=C'_q(0)$, and differentiating $C_q(z+z^{-1})=z^q+z^{-q}$ at $z=i$ gives the displayed value. Thus, if $q$ is odd,
\begin{equation}\label{eq:composition-factor}
C_{dq}(X)=C_d(X)G_q(C_d(X)).
\end{equation}
A bar denotes reduction modulo two.

\begin{lemma}\label{lem:index}
For positive integers $a,b$, with $d=\gcd(a,b)$,
\begin{equation}\label{eq:gcd-mod2}
\gcd(\overline C_a,\overline C_b)=\overline C_d\quad\text{in }\F_2[X].
\end{equation}
If $\vTwo(a)\ne\vTwo(b)$, then $2\in(C_a,C_b)\subset\Z[X]$.
\end{lemma}
\begin{proof}
The first assertion is immediate when $a=b$. Otherwise we may assume that $0<a<b$. The product identity implies
\[
C_{k+2a}\equiv-C_k\pmod{C_a},\qquad
C_{2a-k}\equiv-C_k\pmod{C_a}.
\]
Reduce $b$ modulo $2a$ and, if necessary, reflect the residue about $a$. Since a sign does not change the generated ideal, this yields $0\le u\le a$ with $(C_a,C_b)=(C_a,C_u)$ and $\gcd(a,b)=\gcd(a,u)$. If $0<u<a$, replace $(a,b)$ by $(u,a)$ and continue. The larger index strictly decreases, so the procedure ends with $u=0$ or $u=a$, and at that stage the surviving positive index is $d$. Since $\overline C_0=0$, this proves~\eqref{eq:gcd-mod2} in either case.

For the second assertion, suppose that $\vTwo(a)\ne\vTwo(b)$ at some stage. Then $u=a$ is impossible, as it would make $b$ an odd multiple of $a$. When $0<u<a$, write $u=|b-2qa|$ for some integer $q$. If $\vTwo(b)<\vTwo(a)$, then $\vTwo(u)=\vTwo(b)$. If $\vTwo(b)>\vTwo(a)$, both terms are divisible by $2^{\vTwo(a)+1}$, so $\vTwo(u)>\vTwo(a)$. Thus unequal valuations persist until the procedure ends with $u=0$, and then the ideal contains $C_0=2$.
\end{proof}

\begin{theorem}[Rectangular ideal reduction]\label{thm:ideals}
For $a,b\ge1$ and $d=\gcd(a,b)$, the following equalities hold in $\Z_2[X]$:
\begin{equation}\label{eq:ideal-cases}
I_{a,b}=\begin{cases}
(2,C_d(X)),&\vTwo(a)\ne\vTwo(b),\\
I_{d,d},&\vTwo(a)=\vTwo(b).
\end{cases}
\end{equation}
\end{theorem}
\begin{proof}
Suppose first that the valuations differ. Lemma~\ref{lem:index} and parity give a relation $2=\alpha C_a+\beta C_b(-X)$ over $\Z[X]$. The Taylor coefficients $C_b^{(k)}/k!$ have integer coefficients, so $C_b(4-X)-C_b(-X)\in4\Z[X]$. In $\mathcal A_a$ the relation therefore becomes
\[
\beta C_b(4-X)=2(1+2\eta)
\]
for some $\eta\in\mathcal A_a$. The factor $1+2\eta$ is a unit by Lemma~\ref{lem:unit-lift}, so $2\in I_{a,b}$. Ideals containing $2$ are determined by their reductions modulo two, and by~\eqref{eq:gcd-mod2} the reduction of $I_{a,b}$ is generated by $\overline C_d$. This proves the first equality.

Now suppose that $\vTwo(a)=\vTwo(b)$. Write $a=du$ and $b=dv$, so $u,v$ are odd. Put $\Phi=G_u\circ C_d$ and $\Psi=G_v\circ C_d$. Equation~\eqref{eq:composition-factor} gives
\[
C_a=C_d\Phi,\qquad C_b(4-X)=C_d(4-X)\Psi(4-X).
\]
Thus $I_{a,b}\subseteq I_{d,d}$.

For the reverse inclusion, let $\mathcal S=\Z_2[X]/I_{a,b}$, a finite $\Z_2$-algebra by Proposition~\ref{prop:presentation}. Lemma~\ref{lem:index} gives
\[
\mathcal S/2\mathcal S\simeq\F_2[X]/(\overline C_d).
\]
In this quotient, $\overline\Phi=\overline{G_u(0)}=1$. Likewise $\overline{\Psi(4-X)}=1$, since $4-X\equiv X\pmod2$. By Lemma~\ref{lem:unit-lift}, both cofactors are units of $\mathcal S$. The equalities $C_d\Phi=0$ and $C_d(4-X)\Psi(4-X)=0$ in $\mathcal S$ therefore imply $C_d=C_d(4-X)=0$. Hence $I_{d,d}\subseteq I_{a,b}$, which completes the proof.
\end{proof}
For odd sides we have $g=\gcd(m+1,n+1)=2d$. With unequal valuations, the quotient by $(2,C_d)$ is an $\F_2$-vector space of dimension $d=g/2$, which gives the second case of \eqref{eq:structure}. With equal valuations, the equality of ideals preserves the class of $1$ and reduces the calculation to the square of side $2d-1$, which we treat next.

\section{The symmetric subgroup of an odd square}\label{sec:smith}
The remainder method for squares is due to Akyar et al.~\cite[Lemma~8]{square}, who use it to find the additive order of $1$. Applied to the Smith form of multiplication by the second generator of their ideal, the two Euclidean relations that follow their Lemma~8 also give the whole group in Proposition~\ref{prop:square-smith}. We use an unshifted finite difference instead.

\begin{lemma}\label{lem:difference}
Let $h\ge2$, $P=P_{h-1}$, and set
\[
R=\frac{C_h(X)-C_h(X-4)}{4h},\qquad S=\frac{C_h(X)-XR(X)}{2}.
\]
Then $R,S\in\Z_2[X]$, $R$ is monic of degree $h-1$, and $S$ is a unit modulo $R$.
\end{lemma}
\begin{proof}
The path recurrences give $C_h=XP_{h-1}-2P_{h-2}$ and $C'_h=hP_{h-1}$. The derivative identity follows by differentiating $C_h(z+z^{-1})=z^h+z^{-h}$ and using~\eqref{eq:even-roots}. Taylor expansion yields
\[
R=\sum_{j=0}^{h-1}\frac{(-4)^j}{j+1}\cdot\frac{P^{(j)}}{j!}
 \equiv P-2P'\pmod{4\Z_2[X]}.
\]
Indeed $P^{(j)}/j!$ has integer coefficients, and $2j-\vTwo(j+1)\ge2$ for $j\ge2$. The term with $j=0$ shows that $R$ is monic of degree $h-1$. We obtain $S\in\Z_2[X]$ and $\overline S=X\overline P'-\overline P_{h-2}$. All monomials of $P$ have degree congruent to $h-1$ modulo two, so $X\overline P'=(h-1)\overline P$. Consecutive path polynomials are coprime by their recurrence. Thus $\overline S$ is a unit modulo $\overline R=\overline P$, and the claim follows from Lemma~\ref{lem:unit-lift} in $\Z_2[X]/(R)$.
\end{proof}

\begin{proposition}\label{prop:square-smith}
For $h\ge1$, the additive group of $\Z_2[X]/I_{h,h}$ is
\[
\Z/2^{\vTwo(h)+2}\Z\ \oplus\ (\Z/2^{\vTwo(h)+3}\Z)^{h-1}.
\]
\end{proposition}
\begin{proof}
For $h=1$, the ideal is $(X,4)$. For $h\ge2$ use $R,S$ from Lemma~\ref{lem:difference}. The cokernel of multiplication by $R$ on $\mathcal A_h$ is
\[
\Z_2[X]/(R,C_h)=\Z_2[X]/(R,2S)=\Z_2[X]/(R,2),
\]
because $C_h=XR+2S$ and $S$ is a unit modulo $R$. The last quotient is killed by $2$, and it has dimension $h-1$ over $\F_2$ since $R$ is monic of degree $h-1$. Hence multiplication by $R$ on the free module $\mathcal A_h$ of rank $h$ has one unit in its Smith form and $h-1$ entries of valuation one. In $\mathcal A_h$, parity and the definition of $R$ give
\[
C_h(4-X)=(-1)^hC_h(X-4)=(-1)^{h+1}4hR .
\]
Multiplication by this element adds $\vTwo(h)+2$ to each Smith valuation, as claimed.
\end{proof}
For odd sides with $r=s$, Theorem~\ref{thm:ideals} lets us take $h=d=g/2$ in Proposition~\ref{prop:square-smith}, and then $\vTwo(h)=s-1$. This proves the third case of \eqref{eq:structure}. In particular, $\vTwo|H_{2a-1,2b-1}|$ equals $d$ when $\vTwo(a)\ne\vTwo(b)$, and it equals $d(\vTwo(d)+3)-1$ when $\vTwo(a)=\vTwo(b)$.

\section{Rectangles with an even side, and domino tilings}\label{sec:even}
For an even side $\ell$, the nontrivial $(\ell+1)$st roots of unity in $\overline{\F}_2$ form $\ell/2$ inverse pairs. Their sums $z+z^{-1}$ are distinct roots of $\overline f_\ell$ by \eqref{eq:even-roots}, so this polynomial is squarefree. We first describe how such a factorization determines the local Smith factors at a prime $p$.

\begin{proposition}\label{prop:local}
For every prime $p$, use bars for reduction modulo $p$. The number of nontrivial $p$-primary invariant factors of $H_{m,n}$ equals
\[
\deg\gcd\bigl(\overline f_m(X),\overline f_n(4-X)\bigr)
\quad\text{in }\F_p[X].
\]
In particular, $p$ divides $L(m,n)$ exactly when this gcd has positive degree. Suppose that $\overline f_m$ is squarefree, and write its irreducible factors as $\phi_i$, of degrees $d_i$. In the unramified extension of $\Q_p$ of degree $d_i$, let $\alpha_i$ be the root of $f_m$ lifting any specified root of $\phi_i$. With $\kappa_i=\nu_p(f_n(4-\alpha_i))$,
\begin{equation}\label{eq:prime-factors}
(H_{m,n})_{(p)}\simeq\bigoplus_{i:\kappa_i>0}(\Z/p^{\kappa_i}\Z)^{d_i}.
\end{equation}
For odd $p\nmid g$ the squarefree hypothesis holds after interchanging the sides if necessary.
\end{proposition}
\begin{proof}
Write $H=H_{m,n}$. Each nontrivial $p$-primary cyclic factor contributes one dimension to $H/pH$. By \eqref{eq:ring} this vector space is the quotient of $\F_p[X]$ by the gcd in the statement. Proposition~\ref{prop:presentation} then gives the divisibility criterion. In the squarefree case, Hensel lifting and the Chinese remainder theorem split $\Z_p[X]/(f_m)$ into the unramified integer rings of degrees $d_i$: on each monic lifted factor, evaluation at $\alpha_i$ is a map of free modules of rank $d_i$ that is an isomorphism modulo $p$, hence also over $\Z_p$. In that factor $f_n(4-X)$ generates $(p^{\kappa_i})$. The valuations $\kappa_i$ are finite because the wired Laplacian is nonsingular, and they do not depend on the chosen conjugate root. This proves~\eqref{eq:prime-factors}.

For odd $p\nmid m+1$, the roots of $z^{m+1}=-1$ are simple modulo $p$. By~\eqref{eq:even-roots} the roots of $\overline f_m$ are the values $z+z^{-1}$ on their inverse pairs, omitting $z=-1$ when $m$ is even. A value determines the pair as the roots of $Z^2-(z+z^{-1})Z+1$. This gives $\deg(f_m)$ distinct roots.
\end{proof}
For instance, $f_4=X^2-X-1$ is irreducible modulo three. The recurrence gives $f_{14}(4-X)\equiv90(206-127X)\pmod{f_4}$. The linear factor is a unit at a root of $f_4$ modulo three, so $(H_{4,14})_{(3)}\simeq(\Z/9\Z)^2$. The analogous decomposition of $(K_{m,n})_{(p)}$ for odd $p\nmid(m+1)(n+1)$, by the same squarefreeness argument and Hensel lifting, is \cite[Lemma~3.3 and Theorem~3.1]{rings}.

To prove the even-side case of Theorem~\ref{thm:structure}, interchange the sides so that $m=2a$, and write $M=2a+1$ and $N=n+1$. Let $\mathcal O$ be the unramified $2$-adic integer ring with residue field $\F_{2^k}$ for any $k$ such that $M\mid 2^k-1$. Hensel's lemma lifts the $M$ distinct roots of $Z^M-1$ from its residue field. Reduction modulo $2$ is injective on these roots, so $1-\xi$ is a unit of $\mathcal O$ for every lifted root $\xi\ne1$. For each nontrivial lifted root $\zeta$ write $u_\zeta=\zeta+\zeta^{-1}$. By~\eqref{eq:even-roots} the roots of $E_a$ are $-u_\zeta$, one per inverse pair, and their reductions are distinct by the quadratic argument above. This use of odd-order roots of unity is related to Cohn's study of square domino counts \cite{cohn}.

The Chinese remainder theorem splits $\mathcal O[X]/(E_a)$ into one copy of $\mathcal O$ for each inverse pair, and on the copy for $\{\zeta,\zeta^{-1}\}$ the element $f_n(4-X)$ acts by $f_n(4+u_\zeta)$. Since $f_n(4+u_\zeta)\equiv f_n(u_\zeta)\pmod{4\mathcal O}$, it suffices to evaluate
\begin{equation}\label{eq:root-values}
f_n(u_\zeta)=
\begin{cases}
\zeta^{-b}(1+\zeta^N),&n=2b-1,\\
\zeta^{-b}(1+\zeta^N)/(1+\zeta),&n=2b .
\end{cases}
\end{equation}
Here $1+\zeta$ is a unit, and $1+\zeta^N$ is twice a unit if $\zeta^N=1$ and a unit otherwise. Among the $M$th roots exactly $g=\gcd(M,N)$ satisfy $\zeta^N=1$, leaving $(g-1)/2$ nontrivial inverse pairs. Thus $(H_{m,n})_{(2)}\otimes_{\Z_2}\mathcal O\simeq(\mathcal O/2\mathcal O)^{(g-1)/2}$. If $(H_{m,n})_{(2)}\simeq\bigoplus_i\Z/2^{e_i}\Z$, the left side is $\bigoplus_i\mathcal O/2^{e_i}\mathcal O$, and invariant factors over the discrete valuation ring $\mathcal O$, with uniformizer $2$, are unique. Hence $(H_{m,n})_{(2)}\simeq(\Z/2\Z)^{(g-1)/2}$, which completes the proof of Theorem~\ref{thm:structure}.

\subsection{Domino tilings}
The next lemma supplies the valuations needed for the odd-by-even boards in Theorem~\ref{thm:tilings}.
\begin{lemma}\label{lem:hensel}
Let $\zeta\in\mathcal O$ be a root of unity of odd order greater than one, put $u=\zeta+\zeta^{-1}$, and let $b\ge1$. If $\zeta^b\ne1$, then $P_{b-1}(4+u)$ is a unit. If $\zeta^b=1$, then $\vTwo(P_{b-1}(4+u))=\vTwo(b)+3$.
\end{lemma}
\begin{proof}
The element $\zeta-\zeta^{-1}=\zeta^{-1}(\zeta^2-1)$ is a unit. If $\zeta^b\ne1$, then also $\zeta^{2b}\ne1$, and \eqref{eq:even-roots} shows that $P_{b-1}(u)=\zeta^{-b}(\zeta^{2b}-1)/(\zeta-\zeta^{-1})$ is a unit. So is $P_{b-1}(4+u)\equiv P_{b-1}(u)\pmod{4\mathcal O}$.

Suppose that $\zeta^b=1$, and let $\eta(W)=W^2-(4+u)W+1$. Then $\eta(\zeta)=-4\zeta$, and $\eta'(\zeta)=\zeta-\zeta^{-1}-4$ is a unit. By Hensel's lemma, $\eta$ has a root $\omega\in\mathcal O$ with $\omega\equiv\zeta\pmod{4\mathcal O}$. Now
\[
4\zeta=\eta(\omega)-\eta(\zeta)=(\omega-\zeta)(\omega+\zeta-4-u),
\]
and the second factor is congruent to the unit $\zeta-\zeta^{-1}$ modulo $4\mathcal O$, so $\vTwo(\omega-\zeta)=2$. Write $\omega=\zeta v$ with $v=1+4\varepsilon$ and $\varepsilon$ a unit. Since $\omega+\omega^{-1}=4+u$ and $\omega-\omega^{-1}\equiv\zeta-\zeta^{-1}\pmod{4\mathcal O}$ is a unit, \eqref{eq:even-roots} and $\zeta^b=1$ give
\[
P_{b-1}(4+u)=\frac{\omega^b-\omega^{-b}}{\omega-\omega^{-1}}=\frac{v^{-b}(v^{2b}-1)}{\omega-\omega^{-1}}.
\]
Write $2b=2^lc$ with $c$ odd and $l=\vTwo(b)+1$. The factorization $v^c-1=(v-1)(1+v+\dots+v^{c-1})$ has second factor congruent to $c$ modulo $4$, so $\vTwo(v^c-1)=2$. If $x\equiv1\pmod4$, then $x+1\equiv2\pmod 4$, so $\vTwo(x^2-1)=\vTwo(x-1)+1$ and $x^2\equiv1\pmod4$. Applying this $l$ times gives $\vTwo(v^{2b}-1)=l+2=\vTwo(b)+3$.
\end{proof}

\begin{proof}[Proof of Theorem~\ref{thm:tilings}]
Florescu et al.~\cite[Theorems~15 and~18]{dominos} identify $D(2a,2b)$ and $D_{\mathrm M}(2a,2b)$ with $|H_{2a,2b}|$ and $|H_{2a,2b-1}|$, respectively. In the M\"obius case their identification, for every $b\ge1$, passes through the product formula of Lu and Wu \cite[Eq.~(2)]{lu-wu-2002}; see also \cite{lu-wu}. Taking group orders in the first case of \eqref{eq:structure} gives the first two valuations.

For the third, we use Kasteleyn's product formula \cite[Eq.~(13)]{kasteleyn}; Temperley and Fisher \cite{tf} solved the same problem independently. The formula holds for all $p,q\ge1$ in the form
\begin{equation}\label{eq:kasteleyn}
D(p,q)=\prod_{j=1}^{\lceil p/2\rceil}\prod_{k=1}^{\lceil q/2\rceil}\Bigl(4\cos^2\frac{j\pi}{p+1}+4\cos^2\frac{k\pi}{q+1}\Bigr);
\end{equation}
see also Strehl \cite[\S\S3.6 and~4.3.2]{strehl}. Kasteleyn states it, with weights, for even $p$, which by symmetry covers all boards with $pq$ even. For odd $q$ the product there omits the factors with $k=(q+1)/2$, which are $4\cos^2(j\pi/(p+1))$ for $1\le j\le p/2$ and have product $1$. If $p$ and $q$ are odd, both sides of~\eqref{eq:kasteleyn} vanish. Take $p=2a$ and $q=2b-1$, and let $\zeta$ run over one representative of each inverse pair of nontrivial complex $M$th roots of unity, $M=2a+1$. The values $4\cos^2(j\pi/M)=2+2\cos(2j\pi/M)$ for $1\le j\le a$ are the numbers $2+u_\zeta$. For $1\le k\le b$ we have $4\cos^2(k\pi/2b)=2+y_k$ with $y_k=2\cos(k\pi/b)$. By~\eqref{eq:even-roots}, the $y_k$ with $k<b$ are the roots of $P_{b-1}$, and $y_b=-2$. As these roots are symmetric under negation and $P_{b-1}$ is monic, $\prod_{k=1}^b(4+u_\zeta+y_k)=(2+u_\zeta)P_{b-1}(4+u_\zeta)$. Therefore
\begin{equation}\label{eq:odd-board}
D(2a,2b-1)=\prod_{\{\zeta,\zeta^{-1}\}}(2+u_\zeta)\,P_{b-1}(4+u_\zeta).
\end{equation}
By~\eqref{eq:even-roots} the numbers $u_\zeta$ are the roots of $E_a(-X)$, so the right side equals, up to sign, the resultant of $E_a(-X)$ and $(2+X)P_{b-1}(4+X)$. We may therefore evaluate it with the roots $u_\zeta\in\mathcal O$ introduced above. Each $2+u_\zeta=\zeta^{-1}(1+\zeta)^2$ is a unit. By Lemma~\ref{lem:hensel}, $P_{b-1}(4+u_\zeta)$ is a unit unless $\zeta^b=1$, in which case its valuation is $\vTwo(b)+3$. Exactly $\gcd(M,b)=\gcd(2a+1,2b)$ of the $M$th roots satisfy $\zeta^b=1$, and the nontrivial ones form $(\gcd(2a+1,2b)-1)/2$ inverse pairs.
\end{proof}

\begin{remark}\label{rem:sector}
Evaluating $(X^M-1)/(X-1)$ at $X=-1$ shows that the product of $1+\xi$ over the nontrivial $M$th roots $\xi$ is $1$, so $\prod(2+u_\zeta)=1$ in~\eqref{eq:odd-board}. The roots of $P_{b-1}$ are the eigenvalues of the path on $2b-1$ vertices on vectors that are odd under its reflection, and the roots of $E_a$ are those of the path on $2a$ vertices on even vectors. Hence $D(2a,2b-1)$ is the determinant of the wired Laplacian of the $2a\times(2b-1)$ grid restricted to arrays that are even across the horizontal midline and odd across the vertical one. Florescu et al.\ identify $D_{\mathrm M}(2a,2b)$ with the order of the fully symmetric part of the same grid, which is the product of $C_b(4+u_\zeta)$ over the inverse pairs. By Lemma~\ref{lem:hensel} and~\eqref{eq:root-values}, the same inverse pairs, those with $\zeta^b=1$, contribute to both counts, with valuations $\vTwo(b)+3$ and $1$, respectively. Since $P_{2b-1}=P_{b-1}C_b$ by~\eqref{eq:P-identities}, applying~\eqref{eq:odd-board} with $2b$ in place of $b$ gives
\[
D(2a,4b-1)=D(2a,2b-1)\,D_{\mathrm M}(2a,2b);
\]
for instance, $781=11\cdot71$ when $a=b=2$. Hence the second formula of Theorem~\ref{thm:tilings} also follows from the third, applied with $b$ and with $2b$: as $\gcd(2a+1,4b)=\gcd(2a+1,2b)$, the two valuations differ by $\frac12(\gcd(2a+1,2b)-1)$.
\end{remark}

\section{The full sandpile group}\label{sec:full}
In this section we prove Theorems~\ref{thm:full} and~\ref{thm:position}. Theorem~\ref{thm:full} is also \cite[Theorem~7.1]{rings}. We give our proof because the proof of Theorem~\ref{thm:position} uses the Smith valuations of Proposition~\ref{prop:full-square} together with the ideals attached to them, and Section~\ref{sec:corner} uses the change of variable of Lemma~\ref{lem:key}. Let $V$ and $V'$ be free $\Z_2$-modules of the same finite rank. For a $\Q_2$-linear isomorphism $V\otimes\Q_2\to V'\otimes\Q_2$, we call the exponents of two in the Smith normal form of its matrix with respect to bases of $V$ and $V'$ its \emph{Smith valuations}. They do not depend on the bases, and they are nonnegative exactly when the map takes $V$ into $V'$.

\subsection{Reduction to squares}
For $1\le i\le\ell$ we have $P_{i-1}(D_\ell)e_1=e_i$, and $P_\ell$ is the characteristic polynomial of $D_\ell$. So $F\mapsto F(D_\ell)e_1$ identifies $\Z[X]/(P_\ell)$ with $\Z^\ell$. As in the proof of Proposition~\ref{prop:presentation}, we obtain an additive isomorphism
\begin{equation}\label{eq:full-ring}
K_{m,n}\simeq\Z[X]/\bigl(P_m(X),P_n(4-X)\bigr)
\end{equation}
that sends the class of the vertex $(i,j)$ to $P_{i-1}(X)P_{j-1}(4-X)$. With $x=2-X$ and $A_\ell(x)=(-1)^\ell P_\ell(2-x)$, this is the presentation $\Z[x]/(A_m(x),A_n(-x))$ of \cite[Corollary~2.4]{rings}. We use the identities
\begin{equation}\label{eq:P-identities}
P_{ab-1}=P_{b-1}\cdot(P_{a-1}\circ C_b),\qquad P_{2a-1}=P_{a-1}C_a,\qquad P_{a+b-1}=P_{a-1}P_b-P_{a-2}P_{b-1},
\end{equation}
which follow from~\eqref{eq:even-roots}.
By the first identity, multiplication by $P_{a-1}\circ C_b$ embeds $\Z[X]/(P_{b-1})$ in $\Z[X]/(P_{ab-1})$ as a $\Z[X]$-module. It sends the vertex $i$ of the shorter path to a signed sum of $a$ vertices of the longer one, which unfolds the shorter path along the longer one with a change of sign at each fold, ending with the shorter path itself on the last $b-1$ vertices. For even $a$ it therefore begins with the reversed shorter path and a minus sign, so it differs from the unfolding that begins with the shorter path itself by an automorphism of the source, and the two maps have the same image. On rectangles, such foldings give the monomorphisms $K_{u-1,v-1}\to K_{ku-1,lv-1}$ of Lang and Shkolnikov \cite{lang-shkolnikov} and Shkolnikov \cite[\S3]{shkolnikov}, whose composite with the dual epimorphism is multiplication by $kl$. When $g\ge2$ and $(m+1)/g$ and $(n+1)/g$ are odd, this realizes $(K_{g-1,g-1})_{(2)}$ as a direct summand of $(K_{m,n})_{(2)}$; then $r=s$, and Theorem~\ref{thm:full} shows that the summand is the whole group. For every rectangle, Akyar et al.\ show that signed folding in both coordinates induces a ring isomorphism from the quotient of $(K_{m,n})_{(2)}$ by its elements killed by $2^{|r-s|}$ onto the ring of the square of side $g-1$ at two \cite[Theorem~7.1]{rings}. The reduction below treats every rectangle additively. It is also carried out in \cite[\S7.1]{rings}, with $-X$ as the variable; we include the proof because the proof of Theorem~\ref{thm:position} uses it again.

\begin{lemma}\label{lem:full-reduction}
If $r\le s$, then the following ideals of $\Z_2[X]$ coincide:
\[
\bigl(P_m(X),P_n(4-X)\bigr)=\bigl(P_{g-1}(X),\,2^{s-r}P_{g-1}(4-X)\bigr).
\]
\end{lemma}
\begin{proof}
Put $k=s-r$ and write $m+1=gM'$ and $n+1=2^kgN'$, so that $M'$ and $N'$ are odd. Let $\mathcal S=\Z_2[X]/(P_m(X),P_n(4-X))$, a finite $\Z_2$-algebra by~\eqref{eq:full-ring}. Consecutive polynomials $P_j$ are coprime over every field, so the last identity in~\eqref{eq:P-identities} and Euclid's algorithm give $\gcd(\overline P_m,\overline P_n)=\overline P_{g-1}$. Hence $\mathcal S/2\mathcal S\simeq\F_2[X]/(\overline P_{g-1})$. In this quotient $\overline C_g=X\overline P_{g-1}=0$, so the cofactor $P_{M'-1}(C_g)$ of $P_{g-1}$ in $P_m$ reduces to $\overline{P_{M'-1}(0)}=1$. By Lemma~\ref{lem:unit-lift} it is a unit of $\mathcal S$, and therefore $P_{g-1}=0$ in $\mathcal S$.

If $g=1$, both ideals contain $P_{g-1}=1$, so we may assume that $g\ge2$. It remains to compute $P_n(4-X)$ in $\mathcal B=\Z_2[X]/(P_{g-1})$. There we have $C_g=XP_{g-1}-2P_{g-2}=-2P_{g-2}$ and $P_{g-2}^2=1+P_{g-1}P_{g-3}=1$. Since $C_g(4-X)\equiv(-1)^gC_g(X)\pmod4$, Lemma~\ref{lem:unit-lift} shows that the element $c=C_g(4-X)$ of $\mathcal B$ is twice a unit. By~\eqref{eq:P-identities},
\[
P_n(4-X)=P_{g-1}(4-X)\,P_{2^kN'-1}(c),\qquad
P_{2^kN'-1}=P_{N'-1}\,C_{N'}C_{2N'}\cdots C_{2^{k-1}N'}.
\]
The element $P_{N'-1}(c)$ is a unit because $P_{N'-1}(0)=\pm1$. By~\eqref{eq:odd-factor}, $C_{N'}(c)=cG_{N'}(c)$ is twice a unit, and the identity $C_{2j}=C_j^2-2$ shows successively that each remaining factor is twice a unit at $c$. So $P_n(4-X)$ equals $2^kP_{g-1}(4-X)$ times a unit of $\mathcal B$.
\end{proof}

From now on let $\mathcal B=\Z_2[X]/(P_{g-1})$, a free $\Z_2$-module of rank $g-1$, and let $\Pi\in\mathcal B$ be the class of $P_{g-1}(4-X)$. By Lemma~\ref{lem:full-reduction} and symmetry,
\begin{equation}\label{eq:K-local}
(K_{m,n})_{(2)}\simeq\mathcal B/2^{|r-s|}\Pi\mathcal B,
\end{equation}
so Theorem~\ref{thm:full} follows from the next proposition.
\begin{proposition}\label{prop:full-square}
Let $t=\vTwo(g)$. The Smith valuations of multiplication by $\Pi$ on $\mathcal B$ are $2,4,\dots,2t$, together with $g-1-t$ further valuations equal to $t+3$.
\end{proposition}

\subsection{A change of variable}
Put $x=\tfrac12(X-2)$. Every root of $P_{g-1}$ has the form $X=Z+Z^{-1}$ with $Z^{2g}=1$ and $Z\ne\pm1$, so $2x=(Z-1)^2/Z$. Extend $\vTwo$ to an algebraic closure of $\Q_2$. The number $1-Z$ has valuation $2^{1-a}$ if $Z$ has order $2^a$ with $a\ge1$, and it is a unit otherwise. Therefore $\vTwo(x)<0$ unless $Z^2=-1$, in which case $X=0$ and $x=-1$. The root $X=0$ occurs exactly when $g$ is even.

Let $y=x-x^{-1}-x^{-3}-2x^{-5}-\cdots$ be the series in $\Z((x^{-1}))$ with $y+y^{-1}=x$. It converges at every root $X\ne0$ of $P_{g-1}$, and $\vTwo(y)=\vTwo(x)<0$ there. The element $\kappa=(-1)^{g-1}P_{g-2}$ of $\mathcal B$ satisfies $\kappa^2=1$, and its value at the root $Z+Z^{-1}$ is $(-1)^gZ^g$. Finally, put $\varphi=\kappa\Pi/(2g)\in\mathcal B\otimes_{\Z_2}\Q_2$.

\begin{lemma}\label{lem:key}
At every root $X\ne0$ of $P_{g-1}$,
\[
\varphi=\frac{\vartheta}{y(y-1)},\qquad \vartheta=\frac{P_{g-1}(2+4y^{-2})}{g}\in1+2\Z_2[y^{-2}].
\]
If $g$ is even, then $\varphi$ is a $2$-adic unit at $X=0$. Moreover, as polynomials in $\xi$,
\begin{equation}\label{eq:U-mod2}
P_{g-1}(2\xi)/g\equiv\xi\pmod{2}\ \ (g\text{ even}),\qquad P_{g-1}(2\xi)/g\equiv1\pmod 2\ \ (g\text{ odd}).
\end{equation}
\end{lemma}
\begin{proof}
Choose $q$ in an extension field with $q-q^{-1}=2/y$. Since $X=2+2x=2+2y+2y^{-1}$ and $y=2q/(q^2-1)$, one checks directly that
\[
X=Z+Z^{-1},\quad X-4=W+W^{-1}\qquad\text{for}\quad Z=\frac{q(q+1)}{q-1},\quad W=Zq^{-2}.
\]
So $Z^{2g}=1$ and $W^g=Z^gq^{-2g}$. As $P_{g-1}$ has parity $g-1$,
\[
\Pi=(-1)^{g-1}\,\frac{W^g-W^{-g}}{W-W^{-1}}
=\kappa\,\frac{q^{2g}-q^{-2g}}{W-W^{-1}}
=\kappa\,P_{g-1}(q^2+q^{-2})\,\frac{q^2-q^{-2}}{W-W^{-1}}.
\]
Here $q^2+q^{-2}=2+4y^{-2}$, and another direct computation gives $(q^2-q^{-2})/(W-W^{-1})=2/(y(y-1))$. This proves the formula for $\varphi$.

To prove~\eqref{eq:U-mod2}, recall that $P_j(2\xi)=U_j(\xi)$ and $C_j(2\xi)=2T_j(\xi)$ with $U_j,T_j\in\Z[\xi]$. Their recurrences show that, modulo two, $U_j\equiv1$ for even $j$, while $T_j\equiv\xi$ for odd $j$ and $T_j\equiv1$ for even $j$. Write $g=2^tg'$ with $g'$ odd. Then \eqref{eq:P-identities} gives
\[
P_{g-1}(2\xi)=2^t\,U_{g'-1}(\xi)\prod_{l=0}^{t-1}T_{2^lg'}(\xi),
\]
and~\eqref{eq:U-mod2} follows. Taking $\xi=1+2y^{-2}$ shows that $\vartheta\in1+2\Z_2[y^{-2}]$. If $g$ is even, the value of $\Pi$ at $X=0$ is $P_{g-1}(4)$, which the same product evaluates at $\xi=2$. There $U_{g'-1}(2)$ and $T_{2^lg'}(2)$ with $l\ge1$ are odd, and $T_{g'}(2)=\frac12C_{g'}(4)=2G_{g'}(4)$ is twice an odd number. So $\vTwo(P_{g-1}(4))=t+1=\vTwo(2g)$, as claimed.
\end{proof}

\begin{proof}[Proof of Proposition~\ref{prop:full-square} for odd $g$]
Here $P_{g-1}(0)=\pm1$, so $X$ and $X-2$ are units of $\mathcal B$ by Lemma~\ref{lem:unit-lift}, and $x^{-1}=2(X-2)^{-1}\in2\mathcal B$. The series for $y$ shows that $y$ and $y-1$ are units of $\mathcal B$ times $x$. By Lemma~\ref{lem:key}, applied at all roots of $P_{g-1}$, the element $\varphi$ is a unit times $x^{-2}$, hence four times a unit. So $\Pi=2g\kappa\varphi$ is eight times a unit.
\end{proof}

\subsection{Hankel matrices}
From now on let $g$ be even. For $b\in\mathcal B\otimes\Q_2$ let $\tau(b)$ be the coefficient of $X^{g-2}$ in the representative of $b$ of degree less than $g-1$. By Euler's formula,
\[
\tau(b)=\sum_{P_{g-1}(\alpha)=0}\frac{b(\alpha)}{P'_{g-1}(\alpha)},
\]
and the pairing $(a,b)\mapsto\tau(ab)$ is unimodular on $\mathcal B$. If multiplication by $b$ is invertible and has Smith valuations $v_1,\dots,v_{g-1}$, then $(\mathcal B+b\mathcal B)/\mathcal B\simeq\bigoplus_{v_i<0}\Z/2^{-v_i}\Z$. By unimodularity, this group is also isomorphic to the image of the matrix
\begin{equation}\label{eq:hankel}
\bigl(\tau(b\,(X-2)^{i+j})\bigr)_{0\le i,j\le g-2}\colon\ \Z_2^{g-1}\longrightarrow(\Q_2/\Z_2)^{g-1}.
\end{equation}
Since $\Pi=2g\kappa\varphi$, multiplication by $\Pi$ is $2^{t+3}$ times multiplication by $\frac14\varphi$, up to a unit of $\mathcal B$. We determine the negative Smith valuations of $\frac14\varphi$ and of its inverse $4\varphi^{-1}$ from the matrices~\eqref{eq:hankel}. Together they give all Smith valuations of $\frac14\varphi$, and hence those of $\Pi$.

\begin{lemma}\label{lem:moments}
Let $(f,\epsilon)=(\varphi,-1)$ or $(f,\epsilon)=(\varphi^{-1},1)$, let $\Phi=\bigl(\vartheta/(y(y-1))\bigr)^{-\epsilon}\in\Z_2((x^{-1}))$, with the series $y$ and $\vartheta$ of Lemma~\ref{lem:key}, so that $\Phi$ converges to $f$ at every root $X\ne0$, and put $c=t-1-2\epsilon$. There are $\xi_l\in\Z_2$ such that
\[
\tau\bigl(4^\epsilon f\,(X-2)^l\bigr)\equiv2^{l-c}\xi_l\pmod{\Z_2}\qquad(0\le l\le2g-4),
\]
and, modulo two, $\xi_l$ is the coefficient of $x^{-l-1}$ in $(\Phi+1)/(x+1)\in\F_2((x^{-1}))$.
\end{lemma}
\begin{proof}
By Lemma~\ref{lem:key} we can write $\Phi=\sum_{j\le2\epsilon}\Phi_jx^j$. For large $B$ let $\Phi^{(B)}$ be the truncation of $\Phi$ to the terms with $j\ge-B$. At the roots $X\ne0$ the difference $f-\Phi^{(B)}(x)$ tends to zero as $B\to\infty$. At $X=0$ we have $x=-1$ and $f$ is a unit, so there the difference is some $\beta_B\in\Z_2$ with $\beta_B\equiv1+\sum_{j\ge-B}\Phi_j\pmod2$. Hence for large $B$ we may replace $f$ by $\Phi^{(B)}(x)+\beta_B1_0$, where $1_0\in\mathcal B\otimes\Q_2$ is the idempotent that is $1$ at $X=0$ and $0$ at the other roots: this does not change the left side modulo $\Z_2$.

If $j\ge-l$, the term $4^\epsilon x^j(X-2)^l=2^{2\epsilon-j}(X-2)^{l+j}$ is integral, because $j\le2\epsilon$. If $j=-b$ with $b>l$, then the residue theorem gives
\[
\tau\bigl((X-2)^{l-b}\bigr)=-\bigl[(X-2)^{b-l-1}\bigr]\frac1{P_{g-1}(X)}=-g^{-1}2^{-(b-l-1)}\omega_{b-l-1},
\]
where $\sum_i\omega_ix^i$ is the inverse of the power series $P_{g-1}(2+2x)/g$. By~\eqref{eq:U-mod2} the latter is congruent to $1+x$ modulo two, so every $\omega_i$ is odd. The contribution of this term is therefore $-g^{-1}2^{2\epsilon+l+1}\Phi_{-b}\,\omega_{b-l-1}$, which is $2^{l-c}\Phi_{-b}$ times a unit. Finally $P_{g-1}'(0)=\pm g/2$, so $\beta_B1_0$ contributes $\pm g^{-1}2^{2\epsilon+l+1}\beta_B$, which is $2^{l-c}\beta_B$ times a unit. Altogether
\[
\xi_l\equiv\sum_{b=l+1}^B\Phi_{-b}+\beta_B\equiv1+\sum_{j=-l}^{2\epsilon}\Phi_j\pmod2,
\]
and this is the coefficient of $x^{-l-1}$ in $(\Phi+1)(x^{-1}+x^{-2}+\cdots)=(\Phi+1)/(x+1)$.
\end{proof}

Modulo two we have $y^2+xy+1=0$, so $y^2+y+1=(x+1)y$. By Lemma~\ref{lem:key}, $\Phi\equiv1/(y^2+y)$ for $f=\varphi$ and $\Phi\equiv y^2+y$ for $f=\varphi^{-1}$. Hence, in the two cases,
\begin{equation}\label{eq:continued-fractions}
\frac{\Phi+1}{x+1}=\frac1{y+1}=\cfrac1{x+1+\cfrac1{x+\cfrac1{x+\cdots}}}\,,\qquad
\frac{\Phi+1}{x+1}=y=x+\cfrac1{x+\cfrac1{x+\cdots}}\,,
\end{equation}
because $y=x+1/y$ over $\F_2$. The reductions modulo two of the numbers $\xi_l$ of Lemma~\ref{lem:moments} are the coefficients of the terms with negative powers of $x$. These terms form $1/(y+1)=[0;x+1,x,x,\dots]$ and $y-x=1/y=[0;x,x,\dots]$, respectively, so in both cases all noninitial partial quotients have degree one.

\begin{lemma}\label{lem:hankel-form}
Let $\xi_l\in\Z_2$ for $0\le l\le2g-4$. Suppose that, modulo two, they are the first coefficients of a series $\sum_{l\ge0}\xi_lx^{-l-1}\in\F_2((x^{-1}))$ whose continued fraction is infinite, with all noninitial partial quotients of degree one. Let $c\ge1$ with $\lceil c/2\rceil\le g-1$. Then the matrix $(2^{i+j-c}\xi_{i+j})_{0\le i,j\le g-2}$ from $\Z_2^{g-1}$ to $(\Q_2/\Z_2)^{g-1}$ has image isomorphic to $\Z/2^c\Z\oplus\Z/2^{c-2}\Z\oplus\Z/2^{c-4}\Z\oplus\cdots$, where only positive exponents occur.
\end{lemma}
\begin{proof}
Let $\mathcal L\colon\F_2[x]\to\F_2$ be the linear map with $x^l\mapsto\xi_l$, and write $f=\sum_l\xi_lx^{-l-1}$. Let $U_k/V_k$ be the $k$th convergent of $f$, so that $\deg V_k=k$, and let $\alpha_{k+1}$ be its $(k+1)$st complete quotient. Then $V_kf-U_k=1/(V_k\alpha_{k+1}+V_{k-1})$ over $\F_2$, with $V_{-1}=0$, and this denominator has degree $k+1$ because $\deg\alpha_{k+1}=1$. So the fractional part of $V_kf$ begins with $x^{-k-1}$. That is, $\mathcal L(x^iV_k)=0$ for $i<k$ and $\mathcal L(x^kV_k)=1$. So $V_0,\dots,V_{k-1}$ are orthonormal for the bilinear form $(F,G)\mapsto\mathcal L(FG)$, and $\det(\xi_{i+j})_{0\le i,j<k}$ is odd for every $k\le g-1$.

Put $k=\lceil c/2\rceil$, let $\Xi$ be the leading $k\times k$ block of $(\xi_{i+j})$, and let $\Delta=\diag(1,2,\dots,2^{k-1})$. Since all leading minors of $\Xi$ are odd, $\Xi=\Lambda U\Lambda^T$ with $\Lambda$ lower unitriangular over $\Z_2$ and $U$ diagonal with unit entries. The matrix $\Delta\Lambda\Delta^{-1}$ is again integral and unitriangular, so the leading block $2^{-c}\Delta\Xi\Delta$ of the given matrix is equivalent to $2^{-c}\Delta U\Delta$, whose entries have valuations $2i-c$ for $0\le i<k$. For $j\ge k$, the first $k$ entries of the $j$th column are the product of the leading block with the vector $2^j\Delta^{-1}\Xi^{-1}(\xi_{i+j})_{0\le i<k}$, which is integral. Integral column operations, and by symmetry integral row operations, therefore clear the off-diagonal blocks. The $(i,j)$ entry of the remaining block stays divisible by $2^{i+j-c}$, and $i+j\ge2k\ge c$, so this block vanishes modulo $\Z_2$.
\end{proof}

\begin{proof}[Proof of Proposition~\ref{prop:full-square} for even $g$]
The matrices~\eqref{eq:hankel} for $\frac14\varphi$ and $4\varphi^{-1}$ are described by Lemma~\ref{lem:moments} and~\eqref{eq:continued-fractions}, so we can apply Lemma~\ref{lem:hankel-form} whenever $c\ge1$. Its upper bound on $c$ holds because $c\le t+1$ and $g\ge2^t$. For $\frac14\varphi$ we have $c=t+1$, so its negative Smith valuations are the negative numbers among $-(t+1),-(t-1),-(t-3),\dots$. For $4\varphi^{-1}$ we have $c=t-3$, so its negative Smith valuations are the negative numbers among $-(t-3),-(t-5),\dots$; there are none if $c\le0$, since the matrix is then integral. So the nonzero Smith valuations of $\frac14\varphi$ are the nonzero numbers among $2j-t-3$ with $1\le j\le t$. As $\Pi$ is $2^{t+3}\cdot\frac14\varphi$ times a unit of $\mathcal B$, its Smith valuations are obtained by adding $t+3$.
\end{proof}

\subsection{The position of the all-ones class}
We turn to Theorem~\ref{thm:position}. We may assume that $r\le s$; put $k=s-r$. The \emph{height} of an element $a$ of a finite abelian $2$-group $G$ is the largest $e$ with $a\in2^eG$, or infinity if $a=0$. We use the following standard fact: a subgroup $U$ of $G$ is a direct summand if each element of order two in $U$ has the same height in $U$ as in $G$. For completeness we recall the argument. Let $z\in U\cap2^aG$ have order $2^b>1$. Then $2^{b-1}z$ has height at least $a+b-1$ in $G$, hence in $U$, so $2^{b-1}z=2^{a+b-1}u$ for some $u\in U$. As $z-2^au$ lies in $U\cap2^aG$ and has smaller order, induction on $b$ shows that $U\cap2^aG=2^aU$ for every $a\ge0$. Now write $G/U$ as a direct sum of cyclic groups generated by the classes of elements $z_i\in G$, of orders $2^{a_i}$. Then $2^{a_i}z_i\in U\cap2^{a_i}G$, so $2^{a_i}z_i=2^{a_i}u_i$ for some $u_i\in U$. Sending the class of $z_i$ to $z_i-u_i$ therefore defines a homomorphism $G/U\to G$ that splits the projection $G\to G/U$. In particular, an element of order two and height $e$ equals $2^ef$ for some $f\in G$, and $\langle f\rangle$ is a direct summand of order $2^{e+1}$, as $2^ef$ is its only element of order two.

Suppose first that $t=0$. By Theorem~\ref{thm:full}, $(K_{m,n})_{(2)}$ is a direct sum of cyclic groups of order $2^{s+3}$, and by Corollary~\ref{cor:valuation} the all-ones class has order two there. Its height is therefore $s+2$, which proves this case of~(b).

From now on let $t\ge1$, so that $m$ and $n$ are odd, and write $g=2h$. Put $S_\ell=\sum_{i=0}^{\ell-1}P_i$. By~\eqref{eq:full-ring} the all-ones class corresponds to $S_m(X)S_n(4-X)$. Telescoping and~\eqref{eq:even-roots} give
\begin{equation}\label{eq:S-identities}
(X-2)S_\ell=P_\ell-P_{\ell-1}-1,\qquad S_{2a-1}=P_{a-1}(P_{a-1}+P_{a-2}).
\end{equation}
If $(\ell+1)/g$ is odd, then $P_\ell=0$ and $P_{\ell-1}=P_{g-2}$ in $\mathcal B$, as one sees at the roots of $P_{g-1}$. Since $X-2$ is not a zero divisor, the first identity then shows that $S_\ell=S_{g-1}$ in $\mathcal B$. In particular $S_m=S_{g-1}$. Write $P=P_{h-1}$, so that $P_{g-1}=PC_h$, $\overline C_h=X\overline P$, and $\overline P_{g-1}=X\overline P^2$.

\begin{proof}[Proof of Theorem~\ref{thm:position} when $r\ne s$]
Here $k\ge1$. Put $a=(n+1)/2$, so that $a/g$ is $2^{k-1}$ times an odd number. As in the proof of Lemma~\ref{lem:full-reduction}, $P_{a-1}(4-X)$ is $2^{k-1}\Pi$ times a unit of $\mathcal B$. By Proposition~\ref{prop:full-square} this element lies in $4\mathcal B$, so $P_{a-2}(4-X)^2\equiv1\pmod 4$, and $P_{a-1}(4-X)+P_{a-2}(4-X)$ is a unit. By~\eqref{eq:S-identities}, the all-ones class is therefore represented by $2^{k-1}\Pi S_{g-1}$ times a unit of $\mathcal B$.

Choose $\Z_2$-bases $(\alpha_i)$ and $(\beta_i)$ of $\mathcal B$ with $\Pi\alpha_i=2^{v_i}\beta_i$, where the $v_i$ are the numbers in Proposition~\ref{prop:full-square}, and write this representative as $2^{k-1}\Pi\sum_ic_i\alpha_i=\sum_i2^{k-1+v_i}c_i\beta_i$, so that $\sum_ic_i\alpha_i$ is $S_{g-1}$ times a unit. In $\mathcal B/2^k\Pi\mathcal B=\bigoplus_i\Z/2^{k+v_i}\Z\,\beta_i$ its height is $k-1+v$, where $v$ is the least $v_i$ with $c_i$ odd. For every integer $u\ge0$ let $I_u$ be the set of classes in $\mathcal B/2\mathcal B=\F_2[X]/(X\overline P^2)$ of those $\sum_i c_i\alpha_i$ for which $c_i$ is even whenever $v_i\le u$. These classes are the reductions of the elements $b$ with $\Pi b\in2^{u+1}\mathcal B+2\Pi\mathcal B$, so $I_u$ is an ideal, and $v$ is the least value $u=v_i$ for which $\overline S_{g-1}\notin I_u$.

By~\eqref{eq:S-identities}, $\overline S_{g-1}=\overline P(\overline P+\overline P_{h-2})$, and the second factor is a unit modulo $X\overline P^2$, since $\overline P$ and $\overline P_{h-2}$ are coprime and exactly one of them is nonzero at $X=0$. So $\overline S_{g-1}$ generates the ideal $(\overline P)$, which has dimension $h$. The exponent of $X$ in $\overline P$ is $2^{t-1}-1$: write $h=2^{t-1}h'$ with $h'$ odd, note that $X\nmid\overline P_{h'-1}$ because $P_{h'-1}(0)=\pm1$, and apply $\overline P_{2a-1}=\overline P_{a-1}\overline C_a=X\overline P_{a-1}^2$ repeatedly, $t-1$ times. Let $u<t+3$. Write $\overline P_{g-1}=X\overline P^2=X^{2^t-1}\overline G$ with $\overline G(0)\ne0$. By Hensel's lemma this factorization lifts to a factorization of $P_{g-1}$ in $\Z_2[X]$, and the Chinese remainder theorem splits $\mathcal B$ into a factor $\mathcal B_0$ with $\mathcal B_0/2\mathcal B_0\simeq\F_2[X]/(X^{2^t-1})$ and a factor $\mathcal B_1$ on which $X$ is invertible. On $\mathcal B_1$, the argument for odd $g$ above shows that $\varphi$ is four times a unit. Hence $\Pi=2g\kappa\varphi$ is $2^{t+3}$ times a unit there, and $I_u$ contains the reduction of $\mathcal B_1$. So $I_u$ is the product of this reduction with an ideal of $\F_2[X]/(X^{2^t-1})$, that is, with $(X^j)$ for some $j<2^t$, and $j$ is the codimension of $I_u$. By Proposition~\ref{prop:full-square} this codimension is the number of $v_i\le u$, which is $\lfloor u/2\rfloor$. Hence $I_u=(X^{\lfloor u/2\rfloor})$, and $\overline S_{g-1}\in I_u$ if and only if $\lfloor u/2\rfloor\le2^{t-1}-1$. For $t=1$ and $t=2$ this first fails at $u=2t<t+3$, so $v=2t$. For $t\ge3$ it holds for all $u<t+3$, and $I_{t+3}$ has dimension $t-\lfloor(t+3)/2\rfloor$, the number of $v_i>t+3$. This is less than $h$, the dimension of $(\overline P)$, so $\overline S_{g-1}\notin I_{t+3}$ and $v=t+3$. In all cases $v=\min(2t,t+3)$, and the all-ones class has order two by Corollary~\ref{cor:valuation}. This proves~(b).
\end{proof}

\begin{proof}[Proof of Theorem~\ref{thm:position} when $r=s$]
Now $\Pi=0$ in $\mathcal B/\Pi\mathcal B\simeq(K_{m,n})_{(2)}$. If $g=2$, this group is $\Z/4\Z$, and the all-ones class generates it because it has order four. Let $g>2$, so $h\ge2$. Applying the remark after~\eqref{eq:S-identities} in the variable $4-X$, we see that the all-ones class is represented by $S_{g-1}(X)S_{g-1}(4-X)$. Modulo $4$ this is congruent to $S_{g-1}(X)S_{g-1}(-X)=P^2(P^2-P_{h-2}^2)$. Since $P^2+P_{h-2}^2-XPP_{h-2}=1$, we have $P^2-P_{h-2}^2-1=P_{h-2}(XP-2P_{h-2})=P_{h-2}C_h$, and $PC_h=0$ in $\mathcal B$. Hence the all-ones class is congruent to $P^2$ modulo $4\mathcal B$.

On the other hand, $P_{g-1}$ is an odd polynomial, and Taylor expansion gives $\Pi=-P_{g-1}(X-4)\equiv4P'_{g-1}\pmod{16\mathcal B}$. So $e=\Pi/4$ is an element of $\mathcal B$ with $e\equiv P'_{g-1}\pmod4$. Its class satisfies $4e=0$. Moreover $\overline e=(X\overline P^2)'=\overline P^2$, which is nonzero in $\mathcal B/2\mathcal B$. It follows that $2e\notin4\mathcal B+\Pi\mathcal B$, since otherwise dividing by two would give $e\in2\mathcal B+2e\mathcal B\subseteq2\mathcal B$. So the class of $e$ has order four, and $2e$ has height one. Both $P^2$ and $P'_{g-1}$ reduce to $\overline P^2$, so there is $f\in\mathcal B$ such that the all-ones class equals $e+2f$ and
\[
\overline f=\overline{\tfrac12(P^2-P'_{g-1})} .
\]
By Corollary~\ref{cor:valuation}, $2^{t+3}f=2^{t+2}(e+2f)=0$ in $(K_{m,n})_{(2)}$.

We claim that $2^{t+2}f$ has height $t+2$. The classes $\overline b$ of the elements $b\in\mathcal B$ with $2^{t+2}b\in2^{t+3}\mathcal B+\Pi\mathcal B$ form an ideal $J$ of $\F_2[X]/(X\overline P^2)$, whose dimension is the number $\lfloor(t+2)/2\rfloor$ of Smith valuations of $\Pi$ that are at most $t+2$. From $(X^2-4)P_{j-1}'=jC_j-XP_{j-1}$, $(X^2-4)P^2=C_h^2-4$, $C_{2h}=C_h^2-2$, and $C_h^2=(XP-2P_{h-2})C_h=-2P_{h-2}C_h$ in $\mathcal B$ we obtain
\[
(X^2-4)\cdot\tfrac12(P^2-P'_{g-1})=\tfrac12\bigl((1-2h)C_h^2-4+4h\bigr)=(2h-1)P_{h-2}C_h-2+2h ,
\]
so $X^2\overline f=X\overline P\,\overline P_{h-2}$. Since $\overline P_{h-2}$ is prime to $\overline P$, the annihilator of $X^2\overline f$ in $\F_2[X]$ is generated by $\overline P$, and the module $\F_2[X]\overline f$ has dimension at least $h-1$. If $h$ is even, then $X$ divides $\overline P$, while $\overline P_{h-2}(0)=1$. So $X^2\overline P$ annihilates $\overline f$, but $X\overline P\,\overline f=(\overline P/X)X^2\overline f=\overline P^2\,\overline P_{h-2}$ is nonzero. The annihilator of $\overline f$, which lies in $(\overline P)$, is therefore generated by $X^2\overline P$, and the dimension is $h+1$. In both cases the dimension exceeds $\lfloor(t+2)/2\rfloor$: for odd $h\ge3$ we have $t=1$ and $h-1\ge2$, and for even $h$ we have $h+1\ge2^{t-1}+1>(t+2)/2$. So $\overline f\notin J$, which proves the claim.

Therefore $2e$, $2^{t+2}f$, and $2e+2^{t+2}f$ have heights $1$, $t+2$, and $1$ in $(K_{m,n})_{(2)}$. As $2e\ne2^{t+2}f$, the sum of $\langle e\rangle$ and $\langle f\rangle$ is direct, so it is isomorphic to $\Z/4\Z\oplus\Z/2^{t+3}\Z$, and these three elements of order two have the same heights in it. This subgroup is therefore a direct summand. Since $t=s$, this proves~(a).
\end{proof}

\begin{proof}[Proof of Theorem~\ref{thm:position}(c)]
In case~(b), the quotient of $\langle f\rangle\oplus C$ by $\langle2^{E-1}f\rangle$ is $\langle f\rangle/\langle2^{E-1}f\rangle\oplus C\simeq\Z/2^{E-1}\Z\oplus C$. If $r=s=1$ and $g=2$, the image of the all-ones class generates the group, so $Q=0$. In case~(a) with $g>2$, the quotient of $\langle e\rangle\oplus\langle f\rangle$ by $\langle e+2f\rangle$ is generated by the class of $f$, since $e\equiv-2f$ there. By Corollary~\ref{cor:valuation}, $e+2f$ has order $2^{s+2}$, so this quotient has order $4\cdot2^{s+3}/2^{s+2}=8$. Hence it is cyclic of order eight, and $Q\simeq\Z/8\Z\oplus C$.
\end{proof}

At odd primes the analogue of Theorem~\ref{thm:position} follows directly from Theorem~\ref{thm:structure}.
\begin{corollary}[The group of orbits]\label{cor:orbits}
Let $x$ be the all-ones class of $K_{m,n}$, and let $p$ be an odd prime. Then the image of $x$ in $(K_{m,n})_{(p)}$ generates a direct summand of order $p^{\nu_pL(m,n)}$. Hence the $p$-primary part of $K_{m,n}/\langle x\rangle$ is obtained from $(K_{m,n})_{(p)}$ by deleting one cyclic factor of order $p^{\nu_pL(m,n)}$ when $\nu_pL(m,n)>0$, and it equals $(K_{m,n})_{(p)}$ otherwise. Moreover, $\langle x\rangle$ is a direct summand of $K_{m,n}$ if and only if $g=1$, or $g=2$ and $r=s$.
\end{corollary}
\begin{proof}
Let $G=(K_{m,n})_{(p)}$, let $x_p$ be the image of $x$ in $G$, and put $a=\nu_pL(m,n)$. The two reflections act on $G$ as commuting involutions $\sigma,\sigma'$. As $p$ is odd, $\varepsilon=(1+\sigma)(1+\sigma')/4$ is an idempotent endomorphism of $G$ whose image is $(H_{m,n})_{(p)}$, and $\varepsilon(x_p)=x_p$. By Theorem~\ref{thm:structure}, $x_p$ has order $p^a=\exp(H_{m,n})_{(p)}$. If $a=0$, then $x_p=0$, and there is nothing to prove; so let $a>0$. Write $(H_{m,n})_{(p)}=\bigoplus_i\langle c_i\rangle$ and $x_p=\sum_i\lambda_ic_i$. Some term $\lambda_ic_i$ has order $p^a$, so $c_i$ has order $p^a$ and $p\nmid\lambda_i$. The projection onto $\langle c_i\rangle$, followed by the isomorphism $\langle c_i\rangle\to\langle x_p\rangle$ that sends $\lambda_ic_i$ to $x_p$, is therefore a retraction of $(H_{m,n})_{(p)}$ onto $\langle x_p\rangle$, and composing it with $\varepsilon$ gives a retraction of $G$ onto $\langle x_p\rangle$. So $G\simeq\langle x_p\rangle\oplus G/\langle x_p\rangle$, and the description of $(K_{m,n}/\langle x\rangle)_{(p)}$ follows from the uniqueness of the decomposition of a finite abelian $p$-group into cyclic groups.

The subgroup $\langle x\rangle$ is a direct summand of $K_{m,n}$ exactly when each of its primary components is a direct summand of the corresponding component of $K_{m,n}$. By the first part this holds at every odd prime, so it remains to consider the image $x_2$ of $x$ in $(K_{m,n})_{(2)}$, using Theorem~\ref{thm:position}. If $g=1$, then $x_2=0$. If $g=2$ and $r=s$, then $x_2$ generates $(K_{m,n})_{(2)}$. In case~(b) with $g>1$, $x_2=2^{E-1}f$ has order two, and $E\ge3$. An element of order two that lies in $2(K_{m,n})_{(2)}$ does not generate a direct summand, since a retraction $\rho$ onto $\langle x_2\rangle$ would give $x_2=2\rho(f')=0$ for any $f'$ with $x_2=2f'$. In case~(a) with $g>2$ we have $x_2=e+2f$ with $s\ge1$, so $2^{s+1}x_2=2^{s+2}f$, which is nonzero and lies in $2^{s+2}(K_{m,n})_{(2)}$. A retraction $\rho$ onto $\langle x_2\rangle$ would give $2^{s+1}x_2=2^{s+2}\rho(f)$, which vanishes because $x_2$ has order $2^{s+2}$ by Corollary~\ref{cor:valuation}. This contradiction completes the proof.
\end{proof}

\section{Denominators across the grid}\label{sec:corner}
For $1\le i\le\ell$ define on the ring $\Z[X]/(f_\ell)$ the coordinate functional $\lambda_\ell^{(i)}$ and its resolvent $\rho_\ell^{(i)}$ by
\[
\lambda_\ell^{(i)}(F)=e_i^T F(D_\ell)\one,\qquad
\rho_\ell^{(i)}(\xi)=\lambda_\ell^{(i)}\bigl((\xi-X)^{-1}\bigr)=e_i^T(\xi I-D_\ell)^{-1}\one,
\]
the second over $\Q(\xi)$. Since $\one=J_\ell\one$ and $f_\ell(D_\ell)J_\ell=J_\ell f_\ell(B_\ell)=0$, the functional is well defined, and it takes integral values on integral polynomials. Let $\Theta$ be the map from the rational tensor product $\Q[X,Y]/(f_m(X),f_n(Y))$ to arrays given by $F\mapsto F(D_m\otimes I,I\otimes D_n)(\one\otimes\one)$. It satisfies $\Theta((4-X-Y)F)=A_{m,n}\Theta(F)$, and $4-X-Y$ is invertible, since its values at the root pairs are eigenvalues of the positive definite matrix $A_{m,n}$. Hence $w=\Theta((4-X-Y)^{-1})$, and taking the $(i,j)$ coordinate gives
\begin{equation}\label{eq:entry}
w_{ij}=\bigl(\lambda_m^{(i)}\otimes\lambda_n^{(j)}\bigr)\bigl((4-X-Y)^{-1}\bigr)=\lambda_m^{(i)}\bigl(\rho_n^{(j)}(4-X)\bigr).
\end{equation}

\begin{lemma}\label{lem:corner-functional}
For $1\le i\le\ell$ the spectral weights of $\lambda_\ell^{(i)}$ are
\begin{equation}\label{eq:weights}
\lambda_\ell^{(i)}(F)=\frac{1}{\ell+1}\sum_{f_\ell(x)=0}(2+x)P_{i-1}(x)F(x).
\end{equation}
For $1\le j\le\ell$ and $\xi=z+z^{-1}$, the resolvent is
\begin{equation}\label{eq:resolvent-general}
\rho_\ell^{(j)}(\xi)=\frac{1}{\xi-2}\left(1-\frac{z^j+z^{\ell+1-j}}{1+z^{\ell+1}}\right).
\end{equation}
\end{lemma}
\begin{proof}
The Dirichlet path eigenvectors have entries $v_k(j)=\sin(j\theta)$ with $\theta=k\pi/(\ell+1)$, $1\le k\le\ell$. Reflection sends $v_k$ to $(-1)^{k+1}v_k$, so for even $k$ the coordinate sum of $v_k$ is zero. For odd $k$ the finite sine sum gives $\sum_j v_k(j)=\cot(\theta/2)$, and $\sum_j v_k(j)^2=(\ell+1)/2$. Put $x=2\cos\theta$. Since $\sin(i\theta)=P_{i-1}(x)\sin\theta$ and $\sin\theta\cot(\theta/2)=1+\cos\theta$, the spectral projection of $\one$ onto this mode has $i$th coordinate
\[
\frac{\sin(i\theta)\cot(\theta/2)}{(\ell+1)/2}
=\frac{(2+x)P_{i-1}(x)}{\ell+1}.
\]
The vectors $v_k$ with odd $k$ span the reflection-fixed subspace, and their eigenvalues are the roots of $f_\ell$. This proves~\eqref{eq:weights}, which extends by scalars to any splitting field of characteristic zero.

Working over $\Q(z)$, put $\xi=z+z^{-1}$. The solution of $\xi v_j-v_{j-1}-v_{j+1}=1$ with $v_0=v_{\ell+1}=0$ is given by the right side of~\eqref{eq:resolvent-general}, as substitution confirms.
\end{proof}

For odd sides with $r=s$, the next proposition reduces the entries of $w$ modulo $\Z_2$ to the square of side $g-1$; for an even side, Proposition~\ref{prop:even-entry} computes them. Odd sides with $r\ne s$ are treated in the proof of Theorem~\ref{thm:depth}.
\begin{proposition}[Odd sides with $r=s$]\label{prop:equal}
Let $m=2a-1$ and $n=2b-1$ with $\vTwo(a)=\vTwo(b)$, and put $d=\gcd(a,b)$, so that $g=2d$. Write $i=qg+i_0$ and $j=q'g+j_0$ with $0\le i_0,j_0<g$, and let $w^{(g-1)}$ be the Poisson solution on the square of side $g-1$, extended by $w^{(g-1)}_{i_0j_0}=0$ when $i_0j_0=0$. Then
\begin{equation}\label{eq:equal-congruence}
w_{ij}-(-1)^{q+q'}\frac{d^2}{ab}\,w^{(g-1)}_{i_0j_0}\in\Z_2 .
\end{equation}
\end{proposition}
\begin{proof}
Factor $C_a=C_d\Phi$ and $C_b=C_d\Psi$ as in the proof of Theorem~\ref{thm:ideals}. Both cofactors reduce to $1$ modulo $(2,C_d)$, so each is a unit in $\mathcal A_d$ by Lemma~\ref{lem:unit-lift}. Hence $\alpha C_d+\beta\Phi=1$ for some $\alpha,\beta\in\Z_2[X]$, and $e=\beta\Phi$ is an idempotent of $\mathcal A_a$ with $e\equiv1\pmod{C_d}$ and $e\equiv0\pmod{\Phi}$. It splits $\mathcal A_a$ into its $C_d$ factor and, when $a>d$, a complementary factor $\Z_2[X]/(\Phi)$. Define $e'$ for $\mathcal A_b$ in the same way. The orthogonal idempotents $e\otimes e'$, $e\otimes(1-e')$, $(1-e)\otimes e'$, $(1-e)\otimes(1-e')$ split the integral tensor product $\mathcal A_a\otimes\mathcal A_b$ into components.

Consider any component with at least one complementary factor. If $4-X-Y$ were a nonunit modulo two there, some maximal ideal of that component would give a root pair $x,y$ in $\overline{\F}_2$ with $x=y$. This common root of $\overline C_a$ and $\overline C_b$ would be a zero of $\overline C_d$ by Lemma~\ref{lem:index}, whereas the complementary cofactor takes the value $1$ there. Thus $4-X-Y$ has an integral inverse on that component by Lemma~\ref{lem:unit-lift}. Since $\lambda_m^{(i)}\otimes\lambda_n^{(j)}$ is integral on the integral tensor product, the component's contribution to~\eqref{eq:entry} lies in $\Z_2$.

On the $e\otimes e'$ component the root pairs are the pairs of roots of $C_d$. For such a root write $x=z+z^{-1}$ with $z^{2d}=-1$, that is, $z^g=-1$. By~\eqref{eq:even-roots}, $P_{i-1}(x)=(z^i-z^{-i})/(z-z^{-1})=(-1)^qP_{i_0-1}(x)$, with $P_{-1}=0$. By~\eqref{eq:weights} the weight of $x$ in $\lambda_m^{(i)}$ is therefore $(-1)^q(d/a)$ times its weight in $\lambda_{2d-1}^{(i_0)}$ when $i_0\ge1$, and zero when $i_0=0$. The same holds in the second variable with $q',j_0$ and $d/b$. Every root pair of the square lies in its $C_d\otimes C_d$ component, so summing over the root pairs identifies the contribution of $e\otimes e'$ with $(-1)^{q+q'}(d^2/ab)\,w^{(g-1)}_{i_0j_0}$.
\end{proof}

Proposition~\ref{prop:equal} also follows from the folding maps of Section~\ref{sec:full}. The numbers $k=a/d$ and $l=b/d$ are odd. Let $F$ be the matrix that unfolds arrays on the square of side $g-1$ to the $m\times n$ grid, with a change of sign at each fold and zeros in the rows and columns whose index is divisible by $g$. Then $A_{m,n}F=FA_{g-1,g-1}$, $F^TF=kl\,I$, and $F^T\one=\one$, so $F^Tw=w^{(g-1)}$. The arrays with entries in $\Q_2/\Z_2$ that $A_{m,n}$ annihilates form a group isomorphic to $(K_{m,n})_{(2)}$. As noted in Section~\ref{sec:full}, $F$ maps the corresponding group of the square onto it, so $FF^T$ acts on it as multiplication by $kl$. Applied to $w$ modulo $\Z_2$, this gives $w\equiv(kl)^{-1}Fw^{(g-1)}$, which is~\eqref{eq:equal-congruence}, since $w^{(g-1)}$ is symmetric and $(kl)^{-1}=d^2/(ab)$.

\begin{proposition}[An even side]\label{prop:even-entry}
Let $m=2a$, and let $M,N,u_\zeta,\mathcal O$ be as in Section~\ref{sec:even}. Then $2w_{ij}\in\Z_2$ and
\begin{equation}\label{eq:even-residue}
2w_{ij}\equiv-\frac1M\sum_{\{\zeta,\zeta^{-1}\}}P_{i-1}(-u_\zeta)\bigl(2-\zeta^j-\zeta^{-j}\bigr)\pmod{2\mathcal O},
\end{equation}
where the sum runs over the inverse pairs of nontrivial $g$th roots of unity.
\end{proposition}
\begin{proof}
Substituting the roots $x=-u_\zeta$ of $E_a$ into~\eqref{eq:weights} and~\eqref{eq:entry} gives
\[
w_{ij}=\frac1M\sum_{\{\zeta,\zeta^{-1}\}}(2-u_\zeta)P_{i-1}(-u_\zeta)\,\rho_n^{(j)}(4+u_\zeta),
\]
the sum running over the inverse pairs of nontrivial $M$th roots. Since $(\xi I-D_n)J_n=J_n(\xi I-B_n)$, we have $\rho_n^{(j)}(\xi)=e_j^TJ_n(\xi I-B_n)^{-1}\one$, and as $f_n(\xi)=\det(\xi I-B_n)$, the adjugate formula gives $f_n\rho_n^{(j)}\in\Z[\xi]$. Both $f_n\rho_n^{(j)}$ and $f_n$ take congruent values modulo $4\mathcal O$ at $u_\zeta$ and $4+u_\zeta$. By~\eqref{eq:root-values}, $f_n(u_\zeta)$ is a unit if $\zeta^N\ne1$ and has valuation one if $\zeta^N=1$. In the first case $\rho_n^{(j)}(4+u_\zeta)\in\mathcal O$, so the term lies in $2\mathcal O$ after doubling. In the second case, dividing the denominators by two gives units with the same residue, so $2\rho_n^{(j)}(4+u_\zeta)\equiv2\rho_n^{(j)}(u_\zeta)\pmod{2\mathcal O}$. Here~\eqref{eq:resolvent-general} at $z=\zeta$, with $\zeta^{N-j}=\zeta^{-j}$ and $1+\zeta^N=2$, gives
\[
2\rho_n^{(j)}(u_\zeta)=\frac{2-\zeta^j-\zeta^{-j}}{u_\zeta-2},
\]
and the factor $2-u_\zeta$ cancels the denominator up to sign. The $M$th roots with $\zeta^N=1$ are the $g$th roots. Finally, $2w_{ij}$ is rational and lies in $\mathcal O$, hence in $\Z_2$.
\end{proof}

For the rectangles in Theorem~\ref{thm:depth}(c) it suffices to work modulo two. Suppose that $\vTwo L(m,n)=1$. Then $2w$ has entries in $\Z_2$, and $\delta(i,j)=1$ exactly when $2w_{ij}$ is a unit. Reducing $A_{m,n}(2w)=2\cdot\one$ modulo two shows that the array $\omega=2w\bmod2$ satisfies
\begin{equation}\label{eq:mod-two}
\omega_{i-1,j}+\omega_{i+1,j}+\omega_{i,j-1}+\omega_{i,j+1}=0
\end{equation}
at every vertex, where $\omega$ is set to zero outside the grid. Such arrays form the kernel over $\F_2$ of the adjacency matrix of the grid, which Tomei and Vieira \cite[Theorem~3]{tomei-vieira} described for every rectangle. The equations at the vertices of column $j$ express column $j+1$ in terms of columns $j-1$ and $j$, so $\omega$ is determined by its first column, and likewise by its first row. It therefore suffices to find the first column. The next lemma treats the case in which it consists of ones.
\begin{lemma}[Rings]\label{lem:rings}
Let $g\ge2$, and let $V$ be an $\F_2$-valued function on $\{0,\dots,g\}^2$ that vanishes when $i$ or $j$ equals $0$ or $g$ and satisfies $V_{i-1,j}+V_{i+1,j}+V_{i,j-1}+V_{i,j+1}=0$ for $0<i,j<g$. If $V_{i,1}=1$ for $0<i<g$, then $V_{ij}=1$ exactly when $\min(i,j,g-i,g-j)$ is odd.
\end{lemma}
\begin{proof}
As noted above, $V$ is determined by its first column, so it suffices to show that $\Omega_{ij}=\min(i,j,g-i,g-j)\bmod2$ satisfies the hypotheses. Clearly $\Omega$ vanishes on the boundary, and $\Omega_{i,1}=1$ for $0<i<g$. For $0\le k\le g/2$ let $S_k$ be the square $\{k\le i,j\le g-k\}$. Since $(i,j)\in S_k$ exactly when $k\le\min(i,j,g-i,g-j)$, the function $\Omega$ is the sum modulo two of the indicator functions of $S_1,\dots,S_{\lfloor g/2\rfloor}$. A vertex has an odd number of neighbors in $S_k$ exactly when it lies on the boundary of $S_k$ or of $S_{k-1}$ but is not a corner of that square; here every vertex of a square with at most two vertices on a side counts as a corner. Summing over $k$, the noncorner boundary of each of $S_1,\dots,S_{\lfloor g/2\rfloor-1}$ is counted twice, the innermost square has only corners, and the boundary of $S_0$ contains no vertex with $0<i,j<g$. Hence every vertex with $0<i,j<g$ has an even number of neighbors at which $\Omega=1$.
\end{proof}

Odd squares require a finer argument. We evaluate the spectral formula with the change of variable of Section~\ref{sec:full}, and we use the Chebyshev polynomials $T_j(\xi)=\frac12C_j(2\xi)$ and $U_j(\xi)=P_j(2\xi)$ as there.
\begin{proposition}[Odd squares]\label{prop:odd-square}
Let $g=2h\ge4$ and $t=\vTwo(g)$, and put $\widehat w=8hw$ on the square of side $g-1$. Let $1\le k<l\le h$ and $\mu=\min(\vTwo(k),t)$. Then $\widehat w_{kl}\in\Z_2$, and modulo $2^{\mu+2}$ this number is congruent to $0$ if $l$ is odd and $k\equiv h\pmod2$, and to $2k$ otherwise.
\end{proposition}
\begin{proof}
By Corollary~\ref{cor:valuation}, $\vTwo L(g-1,g-1)=t+2=\vTwo(8h)$, so $\widehat w$ has entries in $\Z_2$. Let $X$ run over the roots of $C_h$, and write $X=Z+Z^{-1}$ with $Z^g=-1$. They are also roots of $P_{g-1}=P_{h-1}C_h$, and $X=0$ is among them exactly when $h$ is odd. Let $x,y,q$ be as in Lemma~\ref{lem:key} and its proof. By~\eqref{eq:entry}, \eqref{eq:weights}, and~\eqref{eq:resolvent-general},
\[
\widehat w_{kl}=4\sum_X\frac{2+X}{2-X}\,P_{k-1}(X)\bigl(1-\psi(X)\bigr),\qquad
\psi(X)=\frac{z^l+z^{g-l}}{1+z^g},\quad z+z^{-1}=4-X.
\]
Write $\mathrm{CT}$ for the constant term of a Laurent series in $Z^{-1}$. The powers $Z^e$ with $0<|e|<g$ sum to zero over the roots of $Z^g=-1$, so $\sum_XF(X)=h\,\mathrm{CT}(F(Z+Z^{-1}))$ for every polynomial $F$ of degree less than $g$.

\emph{The summand without $\psi$.} We have $P_{k-1}(2)=k$ and $\sum_X1/(2-X)=C_h'(2)/C_h(2)=h^2/2$. With $F(X)=(P_{k-1}(2)-P_{k-1}(X))/(2-X)$ this gives
\[
4\sum_X\frac{2+X}{2-X}P_{k-1}(X)=-4\sum_XP_{k-1}(X)+8kh^2-16\sum_XF(X).
\]
Here $\sum_XF(X)$ is a multiple of $h$, and $\sum_XP_{k-1}(X)$ is $h$ for odd $k$ and $0$ for even $k$. So the right side is divisible by $2^{\mu+2}$.

\emph{Expansion of $\psi$.} Let $X\ne0$. Since $X-4=W+W^{-1}$ with $W=Zq^{-2}$, we may take $z=-Zq^{-2}$, and then
\begin{equation}\label{eq:psi}
\psi(X)=(-1)^l\,\frac{Z^lq^{g-2l}-Z^{-l}q^{2l-g}}{q^g-q^{-g}} .
\end{equation}
Put $\xi=\frac12(q^2+q^{-2})=1+2y^{-2}$. Splitting the numerator into parts that are even and odd under $q\mapsto q^{-1}$, and using $(Z-Z^{-1})/(q^2-q^{-2})=y(y+1)/2$, we obtain
\[
2h\,\psi(X)\cdot\frac{U_{h-1}(\xi)}h=(-1)^l\bigl(y(y+1)\,U_{l-1}(1+x)\,T_{h-l}(\xi)+2\,T_l(1+x)\,U_{h-l-1}(\xi)\bigr).
\]
By~\eqref{eq:U-mod2} and the residues of $T_j$ and $U_j$ modulo two, $U_{h-1}(\xi)/h$ and $T_{h-l}(\xi)$ are congruent to $1$, and $U_{l-1}(1+x)$ is congruent to $1$ for odd $l$ and to $0$ for even $l$. Moreover $P_{k-1}(X)=k\,u(x)$ with $u\in\Z_2[x]$, where $u\equiv1$ for odd $k$ and $u\equiv1+x$ for even $k$. Since $(2+X)/(2-X)=-1-2x^{-1}$, we conclude that
\begin{equation}\label{eq:f-series}
\frac{2+X}{2-X}\,P_{k-1}(X)\,\psi(X)=\frac k{2h}\,\chi(x),\qquad \chi(x)=\sum_{p\le k+l}\chi_px^p\in\Z_2((x^{-1})),
\end{equation}
where, modulo two, $\chi\equiv0$ if $l$ is even and $\chi\equiv u(x)\,y(y+1)$ if $l$ is odd. Note that $k+l<g$.

\emph{Summation over the roots $X\ne0$.} At these roots $\vTwo(x)<0$ (Section~\ref{sec:full}), so the series $\chi(x)$ converges there, and we may sum it over the roots term by term. Let $c=0$ if $h$ is even and $c=1$ if $h$ is odd. For $0\le p<g$ we have $\sum_{X\ne0}x^p=h\,\mathrm{CT}(x^p)-c(-1)^p$. For $b\ge1$ the residue theorem gives $\sum_Xx^{-b}=-h\,[x^{b-1}]\,U_{h-1}(1+x)/T_h(1+x)$. If $h$ is even, this number lies in $h^2\Z_2$; if $h$ is odd, it is odd, and subtracting the contribution $(-1)^b$ of $X=0$ leaves an even number. In both cases the negative powers of $x$ contribute a multiple of $4k$ to the following sum, so
\[
-4\sum_{X\ne0}\frac k{2h}\chi(x)\equiv-2k\,\mathrm{CT}(\chi)+c\,\frac{2k}h\sum_{p\ge0}(-1)^p\chi_p\pmod{4k\Z_2}.
\]

\emph{The correction for odd $h$.} Let $h$ be odd. If $l$ is even, the last sum is even. If $l$ is odd, then modulo two $y=x+x^{-1}+x^{-3}+\cdots$ and $y(y+1)=(x+1)y+1$, so the terms of $\chi$ with $p\ge0$ are $x^2+x$ for odd $k$ and $x^3+x+1$ for even $k$, and the last sum has the parity of $k+1$. The root $X=0$ contributes $-4P_{k-1}(0)\psi(0)$, where $\psi(0)=C_{h-l}(4)/C_h(4)$. This is zero for even $k$. For odd $k$ we have $P_{k-1}(0)=\pm1$, and as $C_j(4)$ is four times an odd number for odd $j$ and twice an odd number for even $j$, the contribution is $0$ modulo $4$ for even $l$ and $2$ modulo $4$ for odd $l$. Altogether, for odd $h$ these terms add $0$ if $l$ is even and $2k$ if $l$ is odd. We have shown that
\begin{equation}\label{eq:w-E}
\widehat w_{kl}\equiv\mathcal E+\begin{cases}2k,&h\text{ and }l\text{ odd},\\0,&\text{otherwise},\end{cases}\pmod{2^{\mu+2}},\qquad \mathcal E=-2k\,\mathrm{CT}(\chi).
\end{equation}

\emph{The constant term.} The derivation of~\eqref{eq:f-series} from~\eqref{eq:psi} is also valid for Laurent series in $Z^{-1}$, with $\psi$ denoting the right side of~\eqref{eq:psi}. So $\mathcal E$ is $-4h$ times the constant term of $\frac{2+X}{2-X}P_{k-1}\psi$. Here $q$ is the branch with $q=1+O(Z^{-1})$, as $y$ has leading term $x$. Put $v=(q-1)/(q+1)$, so that $q=(1+v)/(1-v)$ and $Z=q/v$. Then $v=Z^{-1}+O(Z^{-2})$ is a local parameter at $Z=\infty$, and $\mathrm{CT}(G)=[v^0]\bigl(G\cdot(1-2v-v^2)/(1-v^2)\bigr)$ because $-dZ/Z=(1-2v-v^2)\,dv/(v(1-v^2))$. We also have
\[
X-2=\frac{(1+v^2)^2}{v(1-v^2)},\quad X+2=\frac{(1+2v-v^2)^2}{v(1-v^2)},\quad Z-Z^{-1}=\frac{(1+v^2)(1+2v-v^2)}{v(1-v^2)} .
\]
The term with $Z^{-l}$ in~\eqref{eq:psi} does not contribute, because $k<l$. Write $\gamma=v/(1-v)^2$, so that $q^2=1+4\gamma$. The formulas above give
\[
\frac{2+X}{2-X}\cdot\frac{1-2v-v^2}{(1-v^2)(Z-Z^{-1})}=-\frac{\gamma\,(1+4\gamma-4\gamma^2)}{(1+2\gamma)^3},
\]
and inserting this, $P_{k-1}(X)=(Z^k-Z^{-k})/(Z-Z^{-1})$, and the rest of~\eqref{eq:psi}, we find
\begin{equation}\label{eq:E-formula}
\mathcal E=\tfrac12(-1)^l\bigl([v^{l+k}]\,q^{k-l}\,\Gamma-[v^{l-k}]\,q^{-k-l}\,\Gamma\bigr),\qquad
\Gamma=\frac{(1+4\gamma)^g\,(1+4\gamma-4\gamma^2)}{(1+2\gamma)^3\,\Lambda},
\end{equation}
with $\Lambda=((1+4\gamma)^g-1)/(4g\gamma)=\sum_{j\ge0}\frac{4^j}{j+1}\binom{g-1}j\gamma^j$. As a power series in $2\gamma$, $\Gamma$ has coefficients in $\Z_2$, and modulo two it equals $(1+(2\gamma)^2)/((1+2\gamma)^3(1+2\gamma))=1+(2\gamma)^2+(2\gamma)^4+\cdots$.

\emph{Evaluation modulo $4k$.} Put $a=l-k$ and $b=l+k$. These numbers have the same parity. Write $(1+4\gamma)^{-\lceil a/2\rceil}\,\Gamma=\sum_j\alpha_j\gamma^j$ and $(1+4\gamma)^{-\lceil b/2\rceil}\,\Gamma=\sum_j\beta_j\gamma^j$. The properties of $\Gamma$ give $\alpha_j,\beta_j\in2^j\Z_2$, $\alpha_0=\beta_0=1$, $\alpha_1\in4\Z_2$, $\alpha_2\equiv4\pmod8$, and $\alpha_3\in16\Z_2$. Since $(1+4\gamma)^k\equiv1+4k\gamma\pmod{8k}$, we also have $\alpha_1-\beta_1\equiv4k$ and $\alpha_j\equiv\beta_j$ for $j\ne1$ modulo $8k$. For $n\ge1$ let
\[
Q_j(n)=\begin{cases}
[v^n]\,\gamma^j=\dbinom{n+j-1}{2j-1},&a\text{ even},\\[8pt]
[v^n]\,q\,\gamma^j=\dbinom{n+j}{2j}+\dbinom{n+j-1}{2j},&a\text{ odd},
\end{cases}
\]
where $Q_0$ is the constant $0$ or $2$, respectively. Then
\[
2(-1)^l\mathcal E=\sum_{j\ge0}\bigl(\alpha_jQ_j(b)-\beta_jQ_j(a)\bigr)\equiv4k\,Q_1(a)+\sum_{j\ge1}\alpha_j\bigl(Q_j(b)-Q_j(a)\bigr)\pmod{8k}.
\]
By Vandermonde's identity and $b-a=2k$, the difference $Q_j(b)-Q_j(a)$ is a combination of binomial coefficients $\binom{2k}i$ with $1\le i\le2j$, where $\binom{2k}{2j}$ has coefficient $0$ or $2$. Since $\vTwo\binom{2k}i\ge\vTwo(2k)-\vTwo(i)$, the valuation of this difference is at least $\vTwo(2k)-\lfloor\log_2(2j-1)\rfloor$, and the terms with $j\ge3$ vanish modulo $8k$: for $j=3$ because $\alpha_3\in16\Z_2$, and for $j\ge4$ because $\alpha_j\in2^j\Z_2$ and $\lfloor\log_2(2j-1)\rfloor\le j-2$. The term $\alpha_1\bigl(Q_1(b)-Q_1(a)\bigr)$ of the sum vanishes as well, because $\alpha_1\in4\Z_2$ and $Q_1(b)-Q_1(a)$ is $2k$ for even $a$ and $4kl$ for odd $a$. If $a$ is even, then $Q_1(a)=a$ is even and $Q_2(b)-Q_2(a)=\frac k3(a^2+ab+b^2-1)$ is $k$ times an odd number, so the right side is congruent to $4k$. If $a$ is odd, then $Q_1(a)=a^2$ is odd and $Q_2(b)-Q_2(a)=\frac{kl}3(a^2+b^2-1)$ is $kl$ times an odd number, so the right side is congruent to $4k+4kl$. Hence, modulo $4k$, $\mathcal E\equiv0$ if $k$ is even and $l$ is odd, and $\mathcal E\equiv2k$ otherwise. Together with~\eqref{eq:w-E} this proves the proposition.
\end{proof}

For the exceptional vertices of squares with $4\mid g$, the next proposition replaces $2^{\mu+2}$ by $2^{s+2}$. We keep the notation of the proof of Proposition~\ref{prop:odd-square}, in particular $q=(1+v)/(1-v)$, $\gamma=v/(1-v)^2$, the series $\Gamma$, and $\Lambda=((1+4\gamma)^g-1)/(4g\gamma)$. Put
\[
\Lambda_\infty=\frac{\log(1+4\gamma)}{4\gamma}=\sum_{j\ge0}\frac{(-4\gamma)^j}{j+1},\qquad
\Gamma_\infty=\frac{1+4\gamma-4\gamma^2}{(1+2\gamma)^3\Lambda_\infty},
\]
and let $\mathcal E_\infty(k,l)$ be the right side of~\eqref{eq:E-formula} with $\Gamma_\infty$ in place of $\Gamma$. It does not depend on $g$.

\begin{proposition}[Exceptional vertices when $4\mid g$]\label{prop:stable}
Let $g=2h$ with $4\mid g$, put $t=\vTwo(g)$ and $\widehat w=8hw$ on the square of side $g-1$, and let $1\le k<l\le h$ with $k$ even. Then
\[
\widehat w_{kl}\equiv\mathcal E_\infty(k,l)\pmod{2^{t+2}}.
\]
Suppose that $l$ is odd. Then $\vTwo\mathcal E_\infty(k,l)$ is $4$ if $\vTwo(k)=1$, and $6$ if $\vTwo(k)=2$. If $8\mid k$, there are $2$-adic integers $z_{k,1}\equiv1$ and $z_{k,3}\equiv3\pmod{16}$, depending only on $k$, such that
\[
\vTwo\mathcal E_\infty(k,l)=\vTwo(k)+2+\vTwo(l-z),
\]
where $z$ is the one of $\pm z_{k,1}$, $\pm z_{k,3}$ that is congruent to $l$ modulo $8$.
\end{proposition}
Consequently the depth of the vertex $(k,l)$ is $\max(0,t+2-\vTwo\mathcal E_\infty(k,l))$, which depends on $g$ only through $t$. For odd $l$ it is $\max(0,t-2)$ if $\vTwo(k)=1$, $\max(0,t-4)$ if $\vTwo(k)=2$, and $\max(0,t-\vTwo(k)-\vTwo(l-z))$ if $8\mid k$; here $\vTwo(l-z)\ge3$, with equality exactly when $l\equiv5,7,9,11\pmod{16}$.
\begin{proof}
Since $h$ is even, $X=0$ is not a root of $C_h$, so $c=0$ in the proof of Proposition~\ref{prop:odd-square}.

\emph{The error terms.} That proof writes $\widehat w_{kl}$ as the summand without $\psi$ plus $-(2k/h)\sum_X\chi(x)$. As $k$ is even, the former equals $8kh^2-16\sum_XF(X)$, which lies in $2^{t+2}\Z_2$, because $\vTwo(8kh^2)\ge2t+2$ and $\sum_XF(X)\in h\Z_2$. Write $U_{h-1}(1+x)/T_h(1+x)=\sum_{i\ge0}\varpi_ix^i$. The terms of $\chi$ with $p\ge0$ contribute $\mathcal E=-2k\,\mathrm{CT}(\chi)$, and the formula for $\sum_Xx^{-b}$ in that proof shows that
\[
\widehat w_{kl}\equiv\mathcal E+2k\sum_{b\ge1}\chi_{-b}\,\varpi_{b-1}\pmod{2^{t+2}}.
\]
By~\eqref{eq:U-mod2} with $h$ in place of $g$, $U_{h-1}(1+x)/h\equiv1+x\pmod2$, and $T_h(1+x)\equiv1\pmod2$ since $h$ is even. Hence $\varpi_0,\varpi_1\in h+2h\Z_2$ and $\varpi_i\in2h\Z_2$ for $i\ge2$, so the last sum is congruent to $2kh(\chi_{-1}+\chi_{-2})$ modulo $4kh\Z_2\subseteq2^{t+2}\Z_2$. If $l$ is even, then $\chi\equiv0\pmod2$. If $l$ is odd, then modulo two $\chi\equiv(1+x)(y^2+y)=(1+x^2)y+1+x$, as $y^2+y\equiv(x+1)y+1$. Modulo two, $y$ contains only odd powers of $x$, and its coefficients of $x^{-1}$ and $x^{-3}$ are $1$; so $(1+x^2)y$ has vanishing coefficients of $x^{-1}$ and $x^{-2}$. In both cases $\chi_{-1}+\chi_{-2}$ is even, and therefore $\widehat w_{kl}\equiv\mathcal E\pmod{2^{t+2}}$.

\emph{Removing $g$.} For $G\in\Z_2[[v]]$ put $\mathcal T(G)=[v^{l+k}]\,q^{k-l}G-[v^{l-k}]\,q^{-k-l}G\in\Z_2$, so that $\mathcal E=\frac12(-1)^l\mathcal T(\Gamma)$ and $\mathcal E_\infty=\frac12(-1)^l\mathcal T(\Gamma_\infty)$. Put $\eta=g\log(1+4\gamma)=4g\gamma\Lambda_\infty$. Then $(1+4\gamma)^g=\exp(\eta)$ and $\Lambda=\Lambda_\infty(\exp(\eta)-1)/\eta$, so
\[
\Gamma=\Gamma_\infty\frac{\eta}{1-\exp(-\eta)}=\Gamma_\infty\Bigl(1+\frac\eta2+\sum_{n\ge2}\varepsilon_n\eta^n\Bigr),
\]
where $n!\,\varepsilon_n$ is the $n$th Bernoulli number, so that $\vTwo(\varepsilon_n)\ge-1-\vTwo(n!)\ge-n$ by the theorem of von Staudt and Clausen. The coefficient of $(2\gamma)^j$ in $\Lambda_\infty$ is $(-2)^j/(j+1)$, so $\Lambda_\infty$, and with it $\Gamma_\infty$, lies in $\Z_2[[2\gamma]]$. Thus $\eta\in2^{t+2}\gamma\Z_2[[\gamma]]$, and the terms with $n\ge2$ lie in $2^{2t+2}\Z_2[[\gamma]]$. Moreover $\Gamma_\infty\eta/2=2g\gamma\Psi$, where $\Psi=\Lambda_\infty\Gamma_\infty=(1+4\gamma-4\gamma^2)/(1+2\gamma)^3=1-2\gamma+\cdots$ lies in $\Z_2[[2\gamma]]$. Applying $\mathcal T$, we obtain
\[
2(-1)^l\bigl(\mathcal E-\mathcal E_\infty(k,l)\bigr)=\mathcal T(\Gamma-\Gamma_\infty)\equiv2g\,\mathcal T(\gamma\Psi)\pmod{2^{2t+2}}.
\]
Since $2g\in2^{t+1}\Z_2$ and $2t+2\ge t+3$, it suffices that $\mathcal T(\gamma\Psi)\equiv0\pmod4$. As $\Psi\equiv1+2\gamma\pmod4$ coefficientwise, this holds if $\mathcal T(\gamma)\equiv0\pmod4$ and $\mathcal T(\gamma^2)\equiv0\pmod2$. Put $a=l-k$ and $b=l+k$; they have the parity of $l$. Since $q^2=1+4\gamma$, we have $q^{-e}\equiv q$ or $q^{-e}\equiv1$ modulo four, coefficientwise, according as $e\ge1$ is odd or even. For $N\ge1$,
\[
[v^N]\,q\gamma^i=\binom{N+i}{2i}+\binom{N+i-1}{2i},\qquad [v^N]\,\gamma^i=\binom{N+i-1}{2i-1}.
\]
If $l$ is odd, it follows that $\mathcal T(\gamma)\equiv b^2-a^2=4kl$ and $\mathcal T(\gamma^2)\equiv(b^2-a^2)(a^2+b^2-1)/12=kl(a^2+b^2-1)/3$ modulo four. If $l$ is even, then $\mathcal T(\gamma)\equiv b-a=2k$ and $\mathcal T(\gamma^2)\equiv\binom{b+1}3-\binom{a+1}3=k(a^2+ab+b^2-1)/3$. As $k$ is even, this proves the first assertion.

\emph{A series for $\mathcal E_\infty$.} Let $l$ be odd, put $a_0=\vTwo(k)$, and write $\Gamma_\infty=\sum_nG_n\gamma^n$, so that $G_n\in2^n\Z_2$. For $n\ge0$ define polynomials with rational coefficients by
\[
A_n(x)=\sum_{i=0}^nG_{n-i}\,4^i\binom{-(x+1)/2}{i},\qquad Q_n(x)=\binom{x+n}{2n}+\binom{x+n-1}{2n},
\]
and put $\mathcal D_n(k,l)=A_n(a)Q_n(b)-A_n(b)Q_n(a)$, a polynomial in $k$ and $l$ that is odd in $k$, as $k\mapsto-k$ interchanges $a=l-k$ and $b=l+k$. Since $q^{-a}=q(1+4\gamma)^{-(a+1)/2}$, we have $q^{-a}\Gamma_\infty=q\sum_nA_n(a)\gamma^n$, and likewise for $b$. With $[v^N]\,q\gamma^n=Q_n(N)$ for $N\ge1$, this gives
\begin{equation}\label{eq:T-series}
\mathcal T(\Gamma_\infty)=\sum_{n\ge1}\mathcal D_n(k,l)\qquad(l>k),
\end{equation}
a finite sum; the term with $n=0$ vanishes because $A_0=1$ and $Q_0=2$.

\emph{Estimates.} For a function $f$ on $\Z_2$ and $\sigma\in\Z_2$ write $\Delta_\sigma f(x)=f(x+\sigma)-f(x)$. Let $n\ge1$ and $d=\lfloor\log_2n\rfloor$. As $Q_n$ is an integer-valued polynomial of degree $2n$, Newton's formula writes $\Delta_\sigma Q_n(x)$ as $\sum_{i=1}^{2n}\binom\sigma i\Delta_1^iQ_n(x)$, and $\Delta_{\sigma'}\Delta_\sigma Q_n(x)$ as the sum of $\binom{\sigma'}i\binom\sigma j\Delta_1^{i+j}Q_n(x)$ over $i,j\ge1$ with $i+j\le2n$, where the values $\Delta_1^iQ_n(x)$ lie in $\Z_2$ for $x\in\Z_2$. Here $\vTwo\binom\sigma i\ge\vTwo(\sigma)-\vTwo(i)$, and in the double sum one of $i,j$ is at most $n$, so $\vTwo(i)+\vTwo(j)\le2d+1$. At odd $x$, the $i$th term of $A_n(x)$ lies in $2^{n+i}\Z_2$. Its differences are controlled by Vandermonde's identity $\binom{y+\rho}i-\binom yi=\sum_{j=1}^i\binom\rho j\binom y{i-j}$, applied once or twice, since $i-\vTwo(j)\ge1$ for $1\le j\le i$ and $i-\vTwo(j)-\vTwo(j')\ge2$ for $j,j'\ge1$ with $j+j'\le i$. Hence, at every odd $x\in\Z_2$ and for all even $\sigma,\sigma'\in\Z_2$,
\begin{equation}\label{eq:difference-bounds}
\begin{aligned}
&Q_n(x)\in\Z_2,&\quad&\vTwo\Delta_\sigma Q_n(x)\ge\vTwo(\sigma)-d-1,&\quad&\vTwo\Delta_{\sigma'}\Delta_\sigma Q_n(x)\ge\vTwo(\sigma\sigma')-2d-1,\\
&A_n(x)\in2^n\Z_2,&&\vTwo\Delta_\sigma A_n(x)\ge n+\vTwo(\sigma),&&\vTwo\Delta_{\sigma'}\Delta_\sigma A_n(x)\ge n+\vTwo(\sigma\sigma').
\end{aligned}
\end{equation}
Now $b=a+2k$, so $\mathcal D_n(k,l)=A_n(a)\Delta_{2k}Q_n(a)-Q_n(a)\Delta_{2k}A_n(a)$, and the product rule $\Delta_\sigma(fg)=f(\cdot+\sigma)\Delta_\sigma g+g\Delta_\sigma f$ gives, for odd $l\in\Z_2$ and even $\sigma\in\Z_2$,
\begin{equation}\label{eq:Dn-bounds}
\vTwo \mathcal D_n(k,l)\ge a_0+n-d,\qquad\vTwo\bigl(\mathcal D_n(k,l+\sigma)-\mathcal D_n(k,l)\bigr)\ge a_0+\vTwo(\sigma)+n-2d.
\end{equation}
So the series $\mathcal T_k(l)=\sum_{n\ge1}\mathcal D_n(k,l)$ converges uniformly on the odd $l\in\Z_2$ to a continuous function, and $\mathcal T_k(l)=\mathcal T(\Gamma_\infty)=-2\mathcal E_\infty(k,l)$ for odd integers $l>k$.

\emph{A finite computation.} Let $\mathcal R=\sum_{n=1}^9\mathcal D_n/k$, a polynomial in $k$ and $l$ with rational coefficients, since each $\mathcal D_n$ is odd in $k$. We computed it exactly (program \texttt{exceptional\_depths.py} in Supplementary material~S1) and found that, for $l_0\in\{1,3\}$,
\begin{equation}\label{eq:certificate}
\begin{aligned}
\mathcal R(2+4u,\,l_0+4v)&\in16+32\,\Z_2[u,v],\\
\mathcal R(4u,\,l_0+4v)&\in32(u^2-v-v^2)+128\,\Z_2[u,v]
\end{aligned}
\end{equation}
as polynomials in $u$ and $v$. Table~\ref{tab:certificate} lists the contributions of the individual terms $\mathcal D_n/k$. For $n\ge10$ we have $n-d\ge7$ and $n-2d\ge4$, so by~\eqref{eq:Dn-bounds} the tail $\mathcal H_k(l)=\sum_{n\ge10}\mathcal D_n(k,l)/(32k)$ lies in $4\Z_2$, and $\vTwo(\mathcal H_k(l+\sigma)-\mathcal H_k(l))\ge\vTwo(\sigma)-1$.

\emph{The valuations.} If $a_0=1$, then $\mathcal T_k(l)/k\equiv\mathcal R(k,l)\equiv16\pmod{32}$ by~\eqref{eq:certificate}, so $\vTwo\mathcal E_\infty(k,l)=\vTwo\mathcal T_k(l)-1=4$. Now let $4\mid k$, write $k=4u$, fix $l_0\in\{1,3\}$, and put $F(v)=\mathcal T_k(l_0+4v)/(32k)$ for $v\in\Z_2$. By~\eqref{eq:certificate},
\[
F(v)=u^2-v-v^2+4\mathcal P(v)+\mathcal H_k(l_0+4v)\qquad\text{with }\mathcal P\in\Z_2[v].
\]
If $u$ is odd, then every value of $F$ is odd, and $\vTwo\mathcal E_\infty(k,l)=\vTwo(32k)-1=6$. Let $u$ be even, so that $8\mid k$. Then every value of $F$ is even, and for $v\in\Z_2$ and $0\ne\delta\in2\Z_2$ the difference
\[
F(v+\delta)-F(v)=-\delta(1+2v+\delta)+4\bigl(\mathcal P(v+\delta)-\mathcal P(v)\bigr)+\mathcal H_k(l_0+4v+4\delta)-\mathcal H_k(l_0+4v)
\]
has valuation exactly $\vTwo(\delta)$, because its three parts have valuations $\vTwo(\delta)$, at least $\vTwo(\delta)+2$, and at least $\vTwo(\delta)+1$. Fix a class $v_0+2\Z_2$. If $F(v)\in2^j\Z_2$ for some $v$ in this class and $j\ge1$, then exactly one of $v$ and $v+2^j$ satisfies $F\in2^{j+1}\Z_2$. Starting from $v_0$, completeness and continuity give a zero $v_*$ of $F$ in the class, and then $\vTwo F(v)=\vTwo(F(v)-F(v_*))=\vTwo(v-v_*)$ for all $v$ in the class. Modulo four, $F(v)\equiv-v(v+1)$, so $v_*\equiv0$ or $3\pmod4$ according as $v_0$ is even or odd. Put $z=l_0+4v_*$. For every odd integer $l>k$ with $l\equiv z\pmod8$ we obtain
\[
\vTwo\mathcal E_\infty(k,l)=\vTwo\mathcal T_k(l)-1=\vTwo(32k)-1+\vTwo\Bigl(\frac{l-l_0}4-v_*\Bigr)=\vTwo(k)+2+\vTwo(l-z).
\]
The four choices of $l_0$ and of the parity of $v_0$ give four numbers $z$, one in each class of odd numbers modulo $8$, and they are congruent to $1,3,13,15$ modulo $16$ in the classes of $1,3,5,7$.

\emph{Symmetry.} In terms of $v$ we have $1+2\gamma=(1+v^2)/(1-v)^2$, $1+4\gamma-4\gamma^2=(1-6v^2+v^4)/(1-v)^4$, and $4\gamma\Lambda_\infty=\log(1+4\gamma)=2\log q$, so
\[
\Gamma_\infty=\frac{v\,(1-6v^2+v^4)}{(1+v^2)^3\operatorname{artanh}v}
\]
is an even power series in $v$. For odd integers $x$ and $N\ge1$ put $S(x,N)=[v^N]\,q^{-x}\Gamma_\infty=\sum_nA_n(x)Q_n(N)$, a finite sum. Since $v\mapsto-v$ replaces $q$ by $q^{-1}$ and fixes $\Gamma_\infty$, we have $S(-x,N)=-S(x,N)$ for odd $N$. Moreover $Q_n(-x)=Q_n(x)$, as the two binomial coefficients in its definition are exchanged. For odd $l>k$ we have $\mathcal T_k(l)=S(a,b)-S(b,a)$, and, as $l\mapsto-l$ replaces $(a,b)$ by $(-b,-a)$,
\[
\mathcal T_k(-l)=\sum_{n\ge1}\bigl(A_n(-b)Q_n(a)-A_n(-a)Q_n(b)\bigr)=S(-b,a)-S(-a,b)=\mathcal T_k(l).
\]
By continuity $\mathcal T_k(-l)=\mathcal T_k(l)$ for all odd $l\in\Z_2$, so the zero in the class of $-l$ is the negative of the zero in the class of $l$. Taking for $z_{k,1}$ and $z_{k,3}$ the numbers $z$ in the classes of $1$ and $3$ completes the proof.
\end{proof}

\begin{table}[htbp]
\centering
\setlength{\belowcaptionskip}{5pt}
\caption{The finite computation~\eqref{eq:certificate}. For $k=4u$ and $l=l_0+4v$, each entry lists the coefficients of $1,v,v^2,u^2$ in $\mathcal D_n/k$ modulo $128$; for $k=2+4u$, those of $1,v$ modulo $32$. All other monomials $u^iv^j$ have coefficients in $128\Z_2$, respectively $32\Z_2$, and a dash denotes the zero polynomial. The last row is $32(u^2-v-v^2)$ modulo $128$, respectively $16$.}\label{tab:certificate}
\begin{tabular}{rcccc}
\toprule
&\multicolumn{2}{c}{$k=4u$, modulo $128$}&\multicolumn{2}{c}{$k=2+4u$, modulo $32$}\\
\cmidrule(lr){2-3}\cmidrule(lr){4-5}
$n$&$l_0=1$&$l_0=3$&$l_0=1$&$l_0=3$\\
\midrule
$1$&$(116,64,64,64)$&$(68,0,64,64)$&$(4,0)$&$(20,0)$\\
$2$&$(116,16,64,64)$&$(76,80,64,64)$&$(4,16)$&$(28,16)$\\
$3$&$(48,64,96,32)$&$(24,96,96,32)$&$(8,0)$&$(16,0)$\\
$4$&$(88,48,0,0)$&$(24,48,0,0)$&$(0,16)$&$(16,16)$\\
$5$&$(112,96,96,32)$&$(64,0,96,32)$&--&--\\
$6$&$(96,0,96,32)$&$(64,64,32,96)$&--&--\\
$7$&--&$(0,0,64,64)$&--&--\\
$8$&$(64,64,64,64)$&$(64,64,64,64)$&--&--\\
$9$&--&--&--&--\\
\midrule
sum&$(0,96,96,32)$&$(0,96,96,32)$&$(16,0)$&$(16,0)$\\
\bottomrule
\end{tabular}
\end{table}

The proof also computes $z_{k,1}$ and $z_{k,3}$. Let $8\mid k$, let $j\ge3$, and suppose that $x\equiv z\pmod{2^j}$ for one of these numbers $z$. For an odd integer $l'>k$ with $l'\equiv x\pmod{2^{j+1}}$, we have $x\equiv z\pmod{2^{j+1}}$ exactly when $\vTwo\mathcal E_\infty(k,l')\ge\vTwo(k)+3+j$; otherwise $x+2^j\equiv z\pmod{2^{j+1}}$. Starting from $x=1$ or $x=3$, the formula~\eqref{eq:E-formula} with $\Gamma_\infty$ in place of $\Gamma$ thus gives $z$ modulo any power of two. For $k=8$, for instance, $z_{8,1}\equiv1409$ and $z_{8,3}\equiv1971\pmod{2^{11}}$; this accounts for the values $\vTwo\mathcal E_\infty(8,l)$ listed in Section~\ref{sec:computation}.

When $g\equiv2\pmod4$, the exceptional vertices have odd $k$. Carrying the proof of Proposition~\ref{prop:odd-square} one bit further, we determine $\widehat w$ modulo eight on the whole square. As $8h$ is eight times a unit, this determines $w$ modulo $\Z_2$.

\vspace{0pt plus 6\baselineskip}\pagebreak[3]\vspace{0pt plus -6\baselineskip}
\begin{proposition}[Squares with $g\equiv2\pmod4$]\label{prop:twomodfour}
Let $g=2h$ with $h\ge3$ odd, and put $\widehat w=8hw$ on the square of side $g-1$. For $1\le k<l\le h$,
\[
\widehat w_{kl}\equiv\begin{cases}
2k,&k\text{ even},\\
2k+4,&k\text{ odd},\ l\text{ even},\\
4,&k,l\text{ odd},\ l\not\equiv h\pmod4,\\
0,&k,l\text{ odd},\ l\equiv h\pmod4,
\end{cases}\pmod 8.
\]
Moreover, $\widehat w_{kk}\equiv(-1)^{(h-1)/2}\,2k-1\pmod8$ for $1\le k<h$, and $\widehat w_{hh}\equiv2\pmod8$.
\end{proposition}
\begin{proof}
For even $k<l$ this is Proposition~\ref{prop:odd-square}, in which now $\mu=1$. At the center, $\widehat w_{hh}=\widehat w_{h-1,h}+2h\equiv2(h-1)+2h\equiv2\pmod8$, as in the proof of Theorem~\ref{thm:depth} below. Let $k$ be odd, and let $k\le l\le h$ with $k<h$, so that $k+l<g$. We keep the notation of the proof of Proposition~\ref{prop:odd-square}, in which now $c=1$, and we follow its steps modulo eight.

\emph{The summand without $\psi$ and the root $X=0$.} As $k$ is odd, $\sum_XP_{k-1}(X)=h$, so the summand without $\psi$ is $-4h+8kh^2-16\sum_XF(X)\equiv4\pmod8$. The root $X=0$ contributes $-4P_{k-1}(0)\psi(0)$, where $P_{k-1}(0)=(-1)^{(k-1)/2}$ and $\psi(0)=C_{h-l}(4)/C_h(4)$. The identity $C_2C_j=C_{j+2}+C_{j-2}$ gives $C_{j+2}(4)=14\,C_j(4)-C_{j-2}(4)$, and $C_{-j}=C_j$. Starting from $C_0(4)=2$, $C_1(4)=4$, and $C_2(4)=14$, induction shows that $C_j(4)\equiv4\pmod{16}$ for odd $j$ and $C_j(4)\equiv2(-1)^{j/2}\pmod8$ for even $j$. As $2(-1)^{(k-1)/2}\equiv2k\pmod8$, the root $X=0$ contributes $4$ if $l$ is even and $-2k(-1)^{(h-l)/2}$ if $l$ is odd, modulo $8$.

\emph{The other roots.} For $b\ge1$ put $S_b=\sum_{X\ne0}x^{-b}$. Since $\vTwo(x)=-1$ at these roots, $S_b\in2^b\Z_2$, and the formula for $\sum_Xx^{-b}$ in that proof gives $S_1=1-h^2\in8\Z_2$. As $\chi$ has coefficients in $\Z_2$, the negative powers of $x$ therefore contribute a multiple of $8$ to $-(2k/h)\sum_{X\ne0}\chi(x)$, and we obtain
\[
\widehat w_{kl}\equiv4-4P_{k-1}(0)\psi(0)+\mathcal E+\frac{2k}h\sum_{p\ge0}(-1)^p\chi_p\pmod8 .
\]

\emph{The polynomial part of $\chi$.} We have
\[
U_{j-1}(1+x)=\sum_{i\ge0}\binom{j+i}{2i+1}(2x)^i,\qquad \binom{j+i}{2i+1}=\frac{j}{(2i+1)!}\prod_{e=1}^{i}\bigl(j^2-e^2\bigr).
\]
Here $\vTwo((2i+1)!)\le2i-1$ for $i\ge1$, and $j^2-e^2\in8\Z$ if $j$ and $e$ are odd. Hence $U_{j-1}(1+x)\equiv j\pmod4$ for odd $j$; in particular $u\equiv1\pmod4$. For even $j\ge2$, \eqref{eq:U-mod2} with $j$ in place of $g$ gives $U_{j-1}(1+x)\equiv j(1+x)$ modulo $2j$, and hence modulo $4$. As polynomials in $\xi$, $T_i$ is congruent to $\xi$ or $1$ modulo two according as $i$ is odd or even, so the identities $T_{2i+1}=2T_iT_{i+1}-\xi$ and $T_{2i}=2T_i^2-1$ show that, modulo $4$, $T_j\equiv\xi$ for odd $j$, $T_j\equiv2\xi^2-1$ for $j\equiv2\pmod4$, and $T_j\equiv1$ for $4\mid j$. At $\xi=1+2y^{-2}$ this gives $T_j(\xi)\equiv1+2j^2y^{-2}\pmod4$, while the displayed expansion, with $2y^{-2}$ in place of $x$, gives $U_{j-1}(\xi)\equiv j\pmod4$, and in particular $U_{h-1}(\xi)/h\equiv1\pmod4$. The identity for $\psi$ in the proof of Proposition~\ref{prop:odd-square} and $(2+X)/(2-X)=-1-2x^{-1}$ give
\[
\chi\equiv-(-1)^l\bigl(1+2x^{-1}\bigr)\Bigl(y(y+1)\,U_{l-1}(1+x)\bigl(1+2(h-l)^2y^{-2}\bigr)+2(h-l)\,T_l(1+x)\Bigr)\pmod4.
\]
If $l$ is odd, then $h-l$ is even and $U_{l-1}(1+x)\equiv l$, so $\chi\equiv l(1+2x^{-1})(y^2+y)$. Since $y^2=xy-1$, this equals $l\bigl((x+3)y+2x^{-1}y-1-2x^{-1}\bigr)$, and as $y=x-x^{-1}-\cdots$, its terms with $p\ge0$ form $l(x^2+3x)$. If $4\mid l$, then $U_{l-1}(1+x)\equiv l(1+x)\equiv0\pmod4$ and $T_l(1+x)\equiv1\pmod2$, so $\chi\equiv-2(1+2x^{-1})\equiv-2$. If $l\equiv2\pmod4$, then $\chi\equiv-2\bigl((1+x)(y^2+y)+1\bigr)=-2\bigl((1+x)^2y-x\bigr)$, and modulo two the terms with $p\ge0$ of $(1+x)^2y-x\equiv(1+x^2)y+x$ form $x^3+x$. Hence $\sum_{p\ge0}(-1)^p\chi_p$ is congruent to $0$ modulo $4$ if $l\equiv2\pmod4$, and to $2$ otherwise.

\emph{The constant term.} If $k=l$, the term with $Z^{-l}$ in~\eqref{eq:psi} contributes to $\mathcal E$ as well. In the computation leading to~\eqref{eq:E-formula}, it adds $-[v^{k-l}]\,q^{k+l}(1+4\gamma)^{-g}\,\Gamma$ inside the parentheses, which is $-1$ for $k=l$. Hence $\mathcal E=\frac12(-1)^k\bigl([v^{2k}]\Gamma-2\bigr)$ if $k=l$.

The step of the proof of Proposition~\ref{prop:stable} that removes $g$ does not use $4\mid g$. With $t=1$, it shows that $\Gamma\equiv\Gamma_\infty+4h\gamma\Psi\pmod{16}$ coefficientwise, and $\Psi=(1+4\gamma-4\gamma^2)/(1+2\gamma)^3\equiv1+2\gamma\pmod4$. Let $\mathcal E_\infty$ be given by the same formulas as $\mathcal E$, with $\Gamma_\infty$ in place of $\Gamma$. If $k<l$, then $2(-1)^l(\mathcal E-\mathcal E_\infty)\equiv4h\bigl(\mathcal T(\gamma)+2\mathcal T(\gamma^2)\bigr)\pmod{16}$. The computation of $\mathcal T(\gamma)$ and $\mathcal T(\gamma^2)$ modulo four in that proof distinguishes cases by the parity of $a=l-k$ and $b=l+k$, which is now opposite to that of $l$. If $a$ and $b$ are even, then $\mathcal T(\gamma)\equiv2k$, and $\mathcal T(\gamma^2)\equiv k(a^2+ab+b^2-1)/3$ is odd. If $a$ and $b$ are odd, then $\mathcal T(\gamma)\equiv4kl$, and $\mathcal T(\gamma^2)\equiv kl(a^2+b^2-1)/3$ is even. In both cases $\mathcal T(\gamma)+2\mathcal T(\gamma^2)\equiv0\pmod4$. If $k=l$, the same holds for $[v^{2k}](\gamma+2\gamma^2)=2k+2\binom{2k+1}3$. Hence $\mathcal E\equiv\mathcal E_\infty\pmod8$.

\emph{Evaluation of $\mathcal E_\infty$.} We have $\Gamma_\infty=1-\frac{28}3\gamma^2+\frac{112}3\gamma^3+\cdots$, and the coefficient of $\gamma^n$ lies in $2^n\Z_2$. Let $k<l$, put $c_a=\lceil a/2\rceil$ and $c_b=c_a+k$, and define $\alpha_n$ and $\beta_n$ from $\Gamma_\infty$ as in the proof of Proposition~\ref{prop:odd-square}. Then $\alpha_n,\beta_n\in2^n\Z_2$, $\alpha_1=-4c_a$, $\beta_1=-4c_b$, $\alpha_2\equiv\beta_2\equiv-28/3\equiv12$, and $\alpha_3\equiv\beta_3\equiv0$ modulo $16$. With $Q_n(N)=[v^N]\gamma^n$ if $a$ is even and $Q_n(N)=[v^N]\,q\gamma^n$ if $a$ is odd, we have $2(-1)^l\mathcal E_\infty=\sum_{n\ge0}(\alpha_nQ_n(b)-\beta_nQ_n(a))$, and hence
\[
2(-1)^l\mathcal E_\infty\equiv\sum_{n\le1}\bigl(\alpha_nQ_n(b)-\beta_nQ_n(a)\bigr)+12\bigl(Q_2(b)-Q_2(a)\bigr)\pmod{16}.
\]
If $l$ is odd, then $a\ge2$ is even, $Q_0(N)=0$, $Q_1(N)=N$, and $Q_2(N)=\binom{N+1}3$. The terms with $n\le1$ cancel, and $Q_2(b)-Q_2(a)=k(a^2+ab+b^2-1)/3\equiv k\pmod4$, because $a/2$ and $b/2=a/2+k$ have opposite parity. Thus $2(-1)^l\mathcal E_\infty\equiv-4k$, and $\mathcal E_\infty\equiv2k\pmod8$. If $l$ is even, then $a$ is odd, $Q_0(N)=2$, $Q_1(N)=N^2$, and $Q_2(N)=N^2(N^2-1)/12$. The terms with $n\le1$ give $2(a-b)(ab+a+b)=-4k\bigl((a+1)(b+1)-1\bigr)\equiv4k$, and $12(Q_2(b)-Q_2(a))=4kl(a^2+b^2-1)\equiv4kl\pmod{16}$. Thus $\mathcal E_\infty\equiv2k+4\pmod8$ if $l\equiv2\pmod4$, and $\mathcal E_\infty\equiv2k\pmod8$ if $4\mid l$. Finally, if $k=l$, then $[v^{2k}]\Gamma_\infty\equiv12\binom{2k+1}3\equiv12k\pmod{16}$, so $\mathcal E_\infty\equiv\frac12(-1)^k(12k-2)\equiv2k+1\pmod8$.

\emph{Conclusion.} Inserting these values into the congruence for $\widehat w_{kl}$ above, we find $\widehat w_{kl}\equiv2k+4$ if $l$ is even. If $l>k$ is odd, then $\widehat w_{kl}\equiv2k-2k(-1)^{(h-l)/2}$, which is $0$ if $l\equiv h\pmod4$ and $4k\equiv4$ otherwise. If $l=k$, then $2k(-1)^{(h-k)/2}\equiv2(-1)^{(h-1)/2}$, so $\widehat w_{kk}\equiv2k+1-2(-1)^{(h-1)/2}\equiv(-1)^{(h-1)/2}\,2k-1$, as $k+1$ is even.

Now let $k<h$ be even. The equation $A_{g-1,g-1}\widehat w=8h\one$ at the vertex $(k-1,k)$ reads
\[
4\widehat w_{k-1,k}-\widehat w_{k-2,k}-\widehat w_{kk}-\widehat w_{k-1,k-1}-\widehat w_{k-1,k+1}=8h,
\]
where $\widehat w_{0,k}=0$ and $\widehat w_{k-1,k}$ is even. By the cases already proved, $\widehat w_{k-2,k}\equiv2k-4$, $\widehat w_{k-1,k-1}\equiv(-1)^{(h-1)/2}(2k-2)-1$, and $\widehat w_{k-1,k+1}\equiv4$ or $0$ according as $k+1\not\equiv h$ or $k+1\equiv h\pmod4$. Checking the residues of $k$ and $h$ modulo four, we obtain $\widehat w_{kk}\equiv(-1)^{(h-1)/2}\,2k-1\pmod8$.
\end{proof}

When $4\mid g$, all residues are governed by a single array of rational numbers that does not depend on $g$. We extend $\mathcal E_\infty$ to all $k,l\ge0$ by
\[
\mathcal E_\infty(k,k)=\tfrac12(-1)^k\bigl([v^{2k}]\,\Gamma_\infty-2\bigr)\quad(k\ge1),\qquad \mathcal E_\infty(l,k)=\mathcal E_\infty(k,l),
\]
and by $\mathcal E_\infty(k,l)=0$ when $kl=0$. Only finitely many coefficients of $\Gamma_\infty$ enter each value, so the values are rational; for instance, $\mathcal E_\infty(1,1)=17/3$, $\mathcal E_\infty(1,2)=34/3$, and $\mathcal E_\infty(2,2)=583/45$.

\begin{proposition}[Squares with $4\mid g$]\label{prop:limit}
Let $g=2h$ with $4\mid g$, put $t=\vTwo(g)$ and $\widehat w=8hw$ on the square of side $g-1$, and let $1\le k\le l\le h$ with $k<h$. Then
\[
\widehat w_{kl}\equiv\begin{cases}\mathcal E_\infty(k,l)+2^{t+1},&k\text{ odd},\ l\text{ even},\\ \mathcal E_\infty(k,l),&\text{otherwise},\end{cases}\pmod{2^{t+2}},
\]
and at the center $\widehat w_{hh}=\widehat w_{h-1,h}+2h$. Moreover, $\mathcal E_\infty$ is harmonic: $4\mathcal E_\infty(k,l)=\mathcal E_\infty(k-1,l)+\mathcal E_\infty(k+1,l)+\mathcal E_\infty(k,l-1)+\mathcal E_\infty(k,l+1)$ for all $k,l\ge1$.
\end{proposition}
\begin{proof}
The four neighbors of the center carry $\widehat w_{h-1,h}$ by symmetry, so the Poisson equation $A_{g-1,g-1}\widehat w=8h\one$ at the center gives $\widehat w_{hh}=\widehat w_{h-1,h}+2h$. Since $h$ is even, $X=0$ is not a root of $C_h$. In the proof of Proposition~\ref{prop:odd-square}, the formulas for $\sum_Xx^p$ with $0\le p<g$ and for $\sum_Xx^{-b}$ with $b\ge1$ therefore give the exact identity
\[
\widehat w_{kl}=S+\mathcal E+2k\sum_{b\ge1}\chi_{-b}\,\varpi_{b-1},
\]
where $S$ is the summand without $\psi$ and $\sum_i\varpi_ix^i=U_{h-1}(1+x)/T_h(1+x)$, as in the proof of Proposition~\ref{prop:stable}. If $k=l$, then $\mathcal E=\frac12(-1)^k([v^{2k}]\Gamma-2)$ by the proof of Proposition~\ref{prop:twomodfour}.

\emph{The constant term.} We show that $\mathcal E\equiv\mathcal E_\infty(k,l)\pmod{2^{t+2}}$. The congruence displayed in the step of the proof of Proposition~\ref{prop:stable} that removes $g$ does not use the parity of $k$, and the same argument applies to $[v^{2k}]$ in place of $\mathcal T$. Hence
\[
2(-1)^l\bigl(\mathcal E-\mathcal E_\infty(k,l)\bigr)\equiv2g\begin{cases}\mathcal T(\gamma\Psi),&k<l,\\ [v^{2k}](\gamma\Psi),&k=l,\end{cases}\pmod{2^{2t+2}}.
\]
As $\Psi\equiv1+2\gamma\pmod4$, it suffices that $\mathcal T(\gamma)+2\mathcal T(\gamma^2)$ and $[v^{2k}](\gamma+2\gamma^2)=2k+2\binom{2k+1}3$ are divisible by four. For odd $k$ this was shown in the proof of Proposition~\ref{prop:twomodfour}. For even $k$, the proof of Proposition~\ref{prop:stable} gives $\mathcal T(\gamma)\equiv0\pmod4$ and $\mathcal T(\gamma^2)\equiv0\pmod2$, and $\binom{2k+1}3=k(4k^2-1)/3$ is even.

\emph{Even $k$.} Then $S=8kh^2-16\sum_XF(X)\in2^{t+2}\Z_2$, and the proof of Proposition~\ref{prop:stable} shows that the last term of the identity lies in $2^{t+2}\Z_2$. That argument also applies when $k=l$, because then $\chi\equiv0\pmod2$. Hence $\widehat w_{kl}\equiv\mathcal E_\infty(k,l)$.

\emph{Odd $k$.} Now $S=-4h+8kh^2-16\sum_XF(X)\equiv2^{t+1}\pmod{2^{t+2}}$. Put $\varpi_i=h\,\omega_i$, and write $h=2^{t-1}h'$ with $h'$ odd. By~\eqref{eq:P-identities}, as in the proof of Lemma~\ref{lem:key},
\[
\frac{U_{h-1}(\xi)}h=\frac{U_{h'-1}(\xi)}{h'}\prod_{i=0}^{t-2}T_{2^ih'}(\xi).
\]
Modulo $4$, the proof of Proposition~\ref{prop:twomodfour} gives $U_{h'-1}(1+x)/h'\equiv1$, and, as polynomials in $\xi$, $T_j\equiv\xi$, $2\xi^2-1$, or $1$ according as $j$ is odd, twice an odd number, or divisible by four. So, modulo $4$, $T_{h'}(1+x)\equiv1+x$, $T_{2m}(1+x)\equiv1+2x^2$ for odd $m$, and $T_{2m}(1+x)\equiv1$ for even $m$. Hence, both for $t=2$ and for $t\ge3$,
\[
\sum_i\omega_ix^i=\frac{U_{h-1}(1+x)}{h\,T_h(1+x)}\equiv(1+x)(1+2x^2)\pmod4 .
\]
In the same way, $U_{h-1}(\xi)/h\equiv1+2y^{-2}\pmod4$ at $\xi=1+2y^{-2}$. So the argument in the proof of Proposition~\ref{prop:twomodfour} shows that $\chi$ is congruent modulo $4$ to $1+2y^{-2}$ times the right side of the congruence for $\chi$ displayed there.
If $l$ is odd, then $h-l$ is odd, and $\chi\equiv l(1+2x^{-1})(y^2+y)+2T_l(1+x)$. Here $(1+2x^{-1})(y^2+y)=(x+3)y+2x^{-1}y-1-2x^{-1}$, whose coefficients of $x^{-1},x^{-2},x^{-3},x^{-4}$ are $-5,-3,-3,-4$, since $y=x-x^{-1}-x^{-3}-2x^{-5}-\cdots$. Therefore $\sum_{b\ge1}\chi_{-b}\,\omega_{b-1}\equiv l\,(-5-3-6-8)\equiv2\pmod4$. If $l$ is even, then $h-l$ is even, and $\chi\equiv-l(1+x)(y^2+y)\pmod4$. Modulo two, $(1+x)(y^2+y)\equiv(1+x^2)y+1+x$ has vanishing coefficients of $x^{-1}$ and $x^{-2}$, and $\omega_i$ is even for $i\ge2$, so $\sum_{b\ge1}\chi_{-b}\,\omega_{b-1}\equiv0\pmod4$. In both cases the last term of the identity, $2kh\sum_b\chi_{-b}\,\omega_{b-1}$, is congruent to $2^{t+1}$ if $l$ is odd and to $0$ if $l$ is even, modulo $2^{t+2}$. Adding $S\equiv2^{t+1}$ and $\mathcal E\equiv\mathcal E_\infty(k,l)$ proves the congruence.

\emph{Harmonicity.} Let $k,l\ge1$, and let $g=2^t$ with $g/2\ge k+l+2$. By the symmetry of $\widehat w$ and of $\mathcal E_\infty$, the congruences hold at $(k,l)$ and at its four neighbors up to multiples of $2^{t+1}$; at a neighbor on an axis both sides vanish. The equation $A_{g-1,g-1}\widehat w=2^{t+2}\one$ at $(k,l)$ then shows that $4\mathcal E_\infty(k,l)-\mathcal E_\infty(k-1,l)-\mathcal E_\infty(k+1,l)-\mathcal E_\infty(k,l-1)-\mathcal E_\infty(k,l+1)\in2^{t+1}\Z_2$. As $t$ can be arbitrarily large, this number is zero.
\end{proof}

Thus, for fixed $k$ and $l$, the entry $4g\,w_{kl}$ of the square of side $g-1$ converges $2$-adically to $\mathcal E_\infty(k,l)$ as $\vTwo(g)\to\infty$, and the limit is a rational harmonic function on the quadrant that vanishes on its boundary. Proposition~\ref{prop:stable} is the case of even $k<l$, together with the valuations stated after it. Together with Theorem~\ref{thm:depth}(c), proved below, Propositions~\ref{prop:equal}, \ref{prop:twomodfour}, and~\ref{prop:limit} determine $w$ modulo $\Z_2$ at every vertex of every rectangle, the center of the square included. Indeed, if $\vTwo L(m,n)\le1$, then $w\equiv\frac12\omega$ with $\omega$ as in~\eqref{eq:mod-two}, and otherwise $m,n$ are odd with $r=s$, and Proposition~\ref{prop:equal} reduces the question to the square of side $g-1$, where $g=2$ gives $w=1/4$.

\begin{proof}[Proof of Theorem~\ref{thm:depth}]
\emph{Odd squares.} Let the side be $g-1$ with $g=2h$, so $s=\vTwo(g)$. If $g=2$, the single entry of $w$ is $1/4$. Let $g\ge4$, and let $\widehat w=8hw$ as in Proposition~\ref{prop:odd-square}. As $\vTwo(8h)=s+2$, the depth of a vertex is $\max(0,s+2-\vTwo(\widehat w_{kl}))$. For $1\le k<l\le h$, Proposition~\ref{prop:odd-square} gives the statements in~(d) outside the exceptional family and an upper bound on it; Propositions~\ref{prop:twomodfour} and~\ref{prop:stable} give the exceptional family. Indeed, suppose that $\widehat w_{kl}\equiv2k\pmod{2^{\mu+2}}$ with $\mu=\min(\vTwo(k),s)$. Then $\vTwo(\widehat w_{kl})=\vTwo(k)+1$ if $\vTwo(k)\le s$, and $\widehat w_{kl}\in2^{s+2}\Z_2$ otherwise. In the remaining case $\widehat w_{kl}\in2^{\mu+2}\Z_2$, so the depth is at most $s-\mu$. If $4\nmid g$, then $s=1$ and $k$ is odd in this case, and Proposition~\ref{prop:twomodfour} gives $\widehat w_{kl}\equiv0$ or $4\pmod8$ according as $l\equiv g/2$ or $l\not\equiv g/2\pmod4$; so the depth is $0$ or $1$, respectively. If $4\mid g$, then $k$ is even, and the remaining assertions of~(d) follow from Proposition~\ref{prop:stable} and the valuations stated after it.

By the symmetries of the square, every entry of $\widehat w$ off the two diagonals is therefore even. The Poisson equation at the vertices $(k,k+1)$ with $1\le k\le h-2$ shows that $\widehat w_{kk}+\widehat w_{k+1,k+1}$ is even. At the center it reads $4\widehat w_{hh}-4\widehat w_{h-1,h}=8h$, so that $\widehat w_{hh}=\widehat w_{h-1,h}+2h$. Proposition~\ref{prop:odd-square} with $(k,l)=(h-1,h)$ gives $\widehat w_{h-1,h}\equiv2(h-1)\pmod4$, and hence $\widehat w_{hh}\equiv2\pmod4$, which is the depth $s+1$. By Corollary~\ref{cor:valuation} the largest depth is $s+2$, so some entry of $\widehat w$ is odd. It must be a diagonal entry other than the center, and then all entries $\widehat w_{kk}$ with $1\le k<h$ are odd. This proves~(d) for squares, and~(a) follows because the corner is such an entry.

\emph{Odd sides with $r=s$.} In Proposition~\ref{prop:equal} the numbers $a/d$ and $b/d$ are odd, so $d^2/(ab)$ is a $2$-adic unit. Hence $w_{ij}\in\Z_2$ when $i_0j_0=0$; otherwise $w_{ij}$ and $w^{(g-1)}_{i_0j_0}$ have the same depth. This proves~(b) and the first assertion of~(d) in this case, and the rest of~(d) follows from the case of odd squares. As $\vTwo L(m,n)=\vTwo L(g-1,g-1)$ by Corollary~\ref{cor:valuation}, part~(a) follows as well.

\emph{An even side.} After interchanging the sides if necessary, we may assume that $m$ is even. Then $\vTwo L(m,n)\le1$, and by Proposition~\ref{prop:even-entry}, $\delta(i,j)=1$ exactly when the right side of~\eqref{eq:even-residue} is nonzero modulo $2\mathcal O$. By~\eqref{eq:even-roots}, $P_{i-1}(-u_\zeta)\equiv(\zeta^i-\zeta^{-i})/(\zeta-\zeta^{-1})$ modulo two. For $\zeta^g=1$, this residue and $2-\zeta^j-\zeta^{-j}$ depend only on $i$ and $j$ modulo $g$, and they vanish when $g\mid i$ and $g\mid j$, respectively. This proves~(b). If $g=1$, the order is odd and all depths vanish, so let $g>1$ and take $i=1$. Since $P_0=1$ and $M$ is odd, the right side of~\eqref{eq:even-residue} is then congruent modulo $2\mathcal O$ to the sum of $\zeta^j$ over all nontrivial $g$th roots of unity $\zeta$. This sum is $-1$ when $g\nmid j$, so $\delta(1,j)=1$ for $0<j<g$; in particular~(a) holds. By~(b), the restriction of $\omega$ to $\{0,\dots,g\}^2$ satisfies the hypotheses of Lemma~\ref{lem:rings} with the roles of rows and columns interchanged. As the pattern in that lemma is symmetric in $i$ and $j$, this proves~(c).

\emph{Odd sides with $r\ne s$.} Write $m=2a-1$ and $n=2b-1$ with $\vTwo(a)\ne\vTwo(b)$, let $d=\gcd(a,b)$, so $g=2d$, and put $\mathcal A_{a,b}=\mathcal A_a\otimes\mathcal A_b$. Setting $Y=-X$ identifies $\mathcal A_{a,b}/(X+Y)\mathcal A_{a,b}$ with $\Z_2[X]/(C_a(X),C_b(-X))$, in which $2$ vanishes by Lemma~\ref{lem:index} and parity. Thus $(X+Y)\Upsilon=2$ for some $\Upsilon\in\mathcal A_{a,b}$; in particular $X+Y$ is invertible over $\Q_2$. Since $4-X-Y=-(X+Y)(1-2\Upsilon)$ and $1-2\Upsilon$ is a unit by Lemma~\ref{lem:unit-lift}, we obtain the integral congruence
\[
2(4-X-Y)^{-1}\equiv-\Upsilon\pmod{2\mathcal A_{a,b}}.
\]
Applying the integral functional $\lambda_m^{(i)}\otimes\lambda_n^{(j)}$ gives
\begin{equation}\label{eq:unequal-residue}
2w_{ij}\equiv-\bigl(\lambda_m^{(i)}\otimes\lambda_n^{(j)}\bigr)(\Upsilon)\pmod{2\Z_2}.
\end{equation}
In this case $\vTwo L(m,n)=1$, so $\omega=2w\bmod2$ satisfies~\eqref{eq:mod-two}.

We first prove (b) by a translation argument. Extend $\omega$ by zero to the rows with $i\equiv0\pmod{2a}$ and the columns with $j\equiv0\pmod{2b}$, and regard it as a function on the torus $\Z/2a\Z\times\Z/2b\Z$, with unit shifts $\sigma_1$ in $i$ and $\sigma_2$ in $j$. At each vertex of the grid, \eqref{eq:mod-two} reads $(\sigma_1+\sigma_1^{-1})\omega=(\sigma_2+\sigma_2^{-1})\omega$. This identity also holds on the added row, where the left side is $\omega_{1,j}+\omega_{m,j}$, which vanishes by the reflection symmetry of $w$, and the right side vanishes as well. The same applies to the added column, so the identity holds on the whole torus. Since $\sigma_1$ and $\sigma_2$ commute, it follows that $F(\sigma_1+\sigma_1^{-1})\omega=F(\sigma_2+\sigma_2^{-1})\omega$ for every $F\in\F_2[X]$. For $F=\overline C_a$, the identity $C_a(z+z^{-1})=z^a+z^{-a}$ and $\sigma_1^{2a}=1$ give $F(\sigma_1+\sigma_1^{-1})=\sigma_1^{-a}(\sigma_1^{2a}+1)=0$, and hence $\sigma_2^{-a}(\sigma_2^{2a}+1)\omega=0$. Thus $\omega$ is invariant under $\sigma_2^{2a}$ as well as $\sigma_2^{2b}$, and therefore under $\sigma_2^{g}$. By symmetry, $\omega$ is also invariant under $\sigma_1^g$, and it vanishes on the rows and columns whose index is divisible by $g$. This proves~(b).

Next we show that $\omega_{i,1}=1$ for $0<i<g$. By~\eqref{eq:weights},
\[
\bigl(\lambda_m^{(i)}\otimes\lambda_n^{(1)}\bigr)(\Upsilon)=\frac1{2ab}\sum_{(x,y)}\frac{(2+x)(2+y)P_{i-1}(x)}{x+y},
\]
where $(x,y)$ runs over all pairs of a root $x$ of $C_a$ and a root $y$ of $C_b$; here $x+y\ne0$ because $X+Y$ is invertible. The involution $(x,y)\mapsto(-x,-y)$ permutes these pairs without fixed points, since a fixed pair would have $x=y=0$. We average the summand over each orbit. Using $P_{i-1}(-x)=(-1)^{i-1}P_{i-1}(x)$ and the identities
\[
(2+x)(2+y)-(2-x)(2-y)=4(x+y),\qquad(2+x)(2+y)+(2-x)(2-y)=2(4+xy),
\]
we obtain
\[
\bigl(\lambda_m^{(i)}\otimes\lambda_n^{(1)}\bigr)(\Upsilon)=
\begin{cases}
\dfrac1{ab}\displaystyle\sum_{(x,y)}P_{i-1}(x),& i\text{ odd},\\[12pt]
\dfrac1{2ab}\displaystyle\sum_{(x,y)}\frac{P_{i-1}(x)(4+xy)}{x+y},& i\text{ even}.
\end{cases}
\]
By~\eqref{eq:even-roots}, each root of $C_a$ is $z+z^{-1}$ for exactly two roots $z$ of $z^{2a}=-1$, and $P_k(z+z^{-1})=\sum_{l=0}^{k}z^{k-2l}$. The sum of $z^e$ over these $2a$ roots vanishes unless $2a$ divides $e$, and it equals $2a$ if $e=0$. For odd $i$, the exponents $i-1-2l$ have absolute value less than $2a$, since $i<g\le2a$, and exactly one of them is zero. Hence $\sum_xP_{i-1}(x)=a$, and the value is $1$.

For even $i$ we first sum over $y$. The roots of $C_b$ are symmetric under negation, so $\sum_y1/(x+y)=C_b'(x)/C_b(x)=bP_{b-1}(x)/C_b(x)$. Write $4+xy=x(x+y)+4-x^2$ and $x=z+z^{-1}$, so that $4-x^2=-(z-z^{-1})^2$. Then~\eqref{eq:even-roots} gives
\[
\sum_y\frac{4+xy}{x+y}=b\Bigl(x-(z-z^{-1})\frac{z^{2b}-1}{z^{2b}+1}\Bigr),
\]
where $z^{2b}\ne-1$ because $x$ is not a root of $C_b$. Using $xP_{i-1}=P_i+P_{i-2}$ and $(z-z^{-1})P_{i-1}(x)=z^i-z^{-i}$, and summing over the $2a$ roots $z$, we find
\[
\bigl(\lambda_m^{(i)}\otimes\lambda_n^{(1)}\bigr)(\Upsilon)=\frac1{4a}\sum_z\Bigl(P_i(x)+P_{i-2}(x)-(z^i-z^{-i})+\frac{2(z^i-z^{-i})}{1+z^{2b}}\Bigr)=1+\frac1{2a}\sum_z\frac{z^i-z^{-i}}{1+z^{2b}}.
\]
Since exactly one of $a/d$ and $b/d$ is even and $z^{2ab/d}=(-1)^{b/d}$, we have
\[
(1+z^{2b})\sum_{l=0}^{a/d-1}(-z^{2b})^l=1-(-1)^{a/d+b/d}=2 .
\]
Expanding $1/(1+z^{2b})$ accordingly turns the last sum into a combination of sums of $z^{\pm i+2bl}$, each of which vanishes unless $2a$ divides $\pm i+2bl$. As $d$ divides both $a$ and $b$, that would force $g=2d$ to divide $i$, which is not the case. So the value is again $1$.

In both cases~\eqref{eq:unequal-residue} gives $2w_{i,1}\equiv-1\pmod2$, that is, $\omega_{i,1}=1$ for $0<i<g$. By~(b), the restriction of $\omega$ to $\{0,\dots,g\}^2$ satisfies the hypotheses of Lemma~\ref{lem:rings}, which proves~(c); part~(a) is the case $i=j=1$.
\end{proof}

Although we know no closed form for the numbers $z_{k,1}$ and $z_{k,3}$, the depths they govern can be counted exactly.
\begin{corollary}[Counting the exceptional depths]\label{cor:count}
Let $g=2h$ with $4\mid g$ and $t=\vTwo(g)$. For $d\ge1$ let $N_d$ be the number of pairs $(k,l)$ with $1\le k<l\le h$, $8\mid k$, and $l$ odd, for which $\delta_{g-1}(k,l)=d$. Then
\[
N_d=(t-5-d)\,\frac{h^2}{2^{t+1-d}}\quad(1\le d\le t-6),\qquad N_d=0\quad(d>t-6).
\]
\end{corollary}
Since $k<l<h$, each such pair gives eight vertices of the square of side $g-1$.
\begin{proof}
Fix $d\ge1$. For $a_0\ge3$ put $q_0=t-a_0$. By Theorem~\ref{thm:depth}(d), the pairs with $\vTwo(k)=a_0$ have depth $\max(0,q_0-\vTwo(l-z))$, where $\vTwo(l-z)\ge3$, so they can have depth $d$ only if $q_0\ge d+3$, that is, $a_0\le t-3-d$. If $t-3-d<3$, it follows that $N_d=0$. Otherwise fix $a_0$ with $3\le a_0\le t-3-d$. Let $\mathcal K$ be the set of $k$ with $1\le k<h$ and $\vTwo(k)=a_0$, and $\mathcal L$ the set of odd $l$ with $1\le l<h$. As $\vTwo(h)=t-1>a_0$, the involution $\iota(k,l)=(h-k,h-l)$ preserves $\mathcal K\times\mathcal L$, and it exchanges the pairs with $k<l$ and those with $k>l$; no pair has $k=l$. For $(k,l)\in\mathcal K\times\mathcal L$ let $F_k(l)=\mathcal T_k(l)/(32k)$, with $\mathcal T_k$ as in the proof of Proposition~\ref{prop:stable}, and put $\widetilde\delta(k,l)=\max(0,q_0-2-\vTwo F_k(l))$. That proof shows $\vTwo F_k(l)=\vTwo(l-z)-2$ for every odd $l\in\Z_2$, with $z$ as in Proposition~\ref{prop:stable}. So $\widetilde\delta(k,l)=\max(0,q_0-\vTwo(l-z))$, which is the depth of $(k,l)$ when $k<l$.

We claim that $\widetilde\delta\circ\iota=\widetilde\delta$, and for this it suffices that $F_{h-k}(h-l)\equiv F_k(l)\pmod{2^{q_0-2}}$. The series $\mathcal T_{k'}$ and the estimates~\eqref{eq:Dn-bounds} make sense for every $k'\in\Z_2$ with $\vTwo(k')=a_0$. As each $\mathcal D_n$ is odd in $k$ and $\mathcal T_{h-k}$ is even in $l$, we have $F_{h-k}(h-l)=F_{k-h}(l-h)$. By the isometry property in the proof of Proposition~\ref{prop:stable}, $F_k(l-h)-F_k(l)$ has valuation $\vTwo(h/4)=t-3\ge q_0-2$. It remains to compare $F_{k-h}$ and $F_k$ at $l'=l-h$, which is congruent to $l$ modulo $4$. By~\eqref{eq:certificate}, the part $\mathcal R(k,l')/32$ of $F_k(l')$ is a polynomial in $k/4$ and $(l'-l_0)/4$ with coefficients in $\Z_2$, where $l_0\in\{1,3\}$ is the residue of $l'$ modulo $4$, so replacing $k$ by $k-h$ changes it by an element of $2^{t-3}\Z_2$. For $n\ge10$, replacing $k$ by $k-h$ changes $a$ and $b$ by $\pm h$, and~\eqref{eq:difference-bounds} gives $\vTwo(\mathcal D_n(k-h,l')-\mathcal D_n(k,l'))\ge t-2+n-\lfloor\log_2n\rfloor\ge t+5$. Since $\mathcal D_n(k,l')/(32k)\in4\Z_2$ and $\vTwo(h/(k-h))=t-1-a_0$, the difference between $\mathcal D_n(k-h,l')/(32(k-h))$ and $\mathcal D_n(k,l')/(32k)$ lies in $2^{q_0}\Z_2$. This proves the claim.

Hence the number of pairs with $k<l$ and depth $d$ is half the number of $(k,l)\in\mathcal K\times\mathcal L$ with $\widetilde\delta(k,l)=d$. Since $1\le d\le q_0-3$, this condition reads $\vTwo(l-z)=q_0-d$. For fixed $k$ it selects one residue class modulo $2^{q_0-d+1}$ in each of the four classes of odd numbers modulo $8$. As $2^{q_0-d+1}$ divides $h$, it is satisfied by $4h/2^{q_0-d+1}$ elements of $\mathcal L$, and $\mathcal K$ has $h/2^{a_0+1}$ elements. So these pairs number $h^2/2^{t+1-d}$, independently of $a_0$. Summing over $3\le a_0\le t-3-d$ proves the corollary.
\end{proof}

\section{Examples, computations, and open questions}\label{sec:computation}
\begin{example}[The $5\times17$ rectangle]\label{ex:five-seventeen}
The folded lengths are $a=3$ and $b=9$. Put $Y=4-X$ in $\mathcal A_3$. Since $C_3(T)=T^3-3T$, composition gives
\[
C_9(Y)=C_3\bigl(C_3(Y)\bigr)=C_3(Y)\bigl(C_3(Y)^2-3\bigr).
\]
Modulo two we have $Y=X$ and $C_3(Y)=0$. The second factor therefore reduces to $1$, and it is a unit by Lemma~\ref{lem:unit-lift}. Thus $I_{3,9}=I_{3,3}$. Proposition~\ref{prop:square-smith} with $h=3$ gives the same $2$-primary group on the rectangle and the square,
\[
(H_{5,17})_{(2)}\simeq(H_{5,5})_{(2)}
\simeq\Z/4\Z\oplus(\Z/8\Z)^2 .
\]
The exponent gives $\vTwo L(5,17)=3$. By Theorem~\ref{thm:full}, the $2$-primary parts of the full groups $K_{5,17}$ and $K_{5,5}$ also agree: both are $\Z/4\Z\oplus(\Z/16\Z)^4$.

For the corner entry, Proposition~\ref{prop:equal} with $d=3$ and $(i,j)=(1,1)$ gives
\[
w^{(5,17)}_{1,1}-\tfrac13 w^{(5,5)}_{1,1}\in\Z_2 .
\]
Solving the folded $5\times5$ system gives $w^{(5,5)}_{1,1}=99/104$, hence $8w^{(5,17)}_{1,1}\equiv33/13\pmod{8\Z_2}$. This is a $2$-adic unit, so the corner denominator has valuation three. In fact $w^{(5,17)}_{1,1}=180238434557/169749444488$: the two corner denominators differ, but their $2$-adic valuations agree. More generally, the depths on the $5\times17$ grid are three copies of those on the $5\times5$ square, separated by columns $6$ and $12$ of depth zero. By Theorem~\ref{thm:depth}(d) the depth three occurs exactly on the diagonals of the three blocks, except at their centers $(3,3)$, $(3,9)$, and $(3,15)$.
\end{example}

Table~\ref{tab:values} illustrates every case of Theorem~\ref{thm:full} and Corollary~\ref{cor:valuation}. To compute $L(m,n)$ and $w$ exactly, we use reflection and the column recurrence to reduce the Poisson equation to a rational linear system of dimension $\lceil\min(m,n)/2\rceil$, solve it by fraction-free elimination \cite[\S II, Eq.~(9)]{bareiss}, and check the result by substitution at every vertex of the original grid. For the $5\times17$ grid, the supplement provides an integer array $u$ and $L=169749444488$. The equation $A_{5,17}u=L\one$ certifies that $u=Lw$, and $\gcd(L,\{u_{ij}\})=1$ certifies that $L$ is minimal.

\begin{table}[htbp]
\centering
\setlength{\belowcaptionskip}{5pt}
\caption{The $2$-primary parts of the full group and of its symmetric subgroup, and the all-ones orders. Here $[q]$ denotes a cyclic group of order $q$. In every row $\vTwo(\den(w_{1,1}))=\vTwo L(m,n)$, as Theorem~\ref{thm:depth}(a) asserts.}\label{tab:values}
\begin{tabular}{rrrrrcllr}
\toprule
$m$&$n$&$g$&$r$&$s$&$\nu_2L$&$(H_{m,n})_{(2)}$&$(K_{m,n})_{(2)}$&$L(m,n)$\\
\midrule
$3$&$5$&$2$&$2$&$1$&$1$&$[2]$&$[8]$&$1358$\\
$5$&$9$&$2$&$1$&$1$&$2$&$[4]$&$[4]$&$49704772$\\
$3$&$11$&$4$&$2$&$2$&$4$&$[8]\oplus[16]$&$[4]\oplus[16]\oplus[32]$&$225424$\\
$5$&$17$&$6$&$1$&$1$&$3$&$[4]\oplus[8]^2$&$[4]\oplus[16]^4$&$169749444488$\\
$7$&$7$&$8$&$3$&$3$&$5$&$[16]\oplus[32]^3$&$[4]\oplus[16]\oplus[64]^5$&$544$\\
$4$&$8$&$1$&$0$&$0$&$0$&trivial&trivial&$2245$\\
$4$&$9$&$5$&$0$&$1$&$1$&$[2]^2$&$[16]^4$&$17138$\\
$4$&$14$&$5$&$0$&$0$&$1$&$[2]^2$&$[8]^4$&$13050$\\
\bottomrule
\end{tabular}
\end{table}

Supplementary material~S1 checks our results in exact rational and modular arithmetic: Theorem~\ref{thm:full} on $549$ rectangles, Theorem~\ref{thm:position} on $833$, Theorem~\ref{thm:depth} on all $1{,}275$ rectangles with sides at most $50$, and Theorem~\ref{thm:tilings} on $182$ boards. Its README lists the range of every check. One of these computations, that of Table~\ref{tab:certificate}, is part of the proof of Proposition~\ref{prop:stable}; it uses exact rational arithmetic.

The programs in S1, including the one that draws Figure~\ref{fig:depth}, were drafted with the assistance of ChatGPT (GPT-6.2, OpenAI) and Claude (Opus~5.5, Anthropic) and then reviewed and run by the author; the exact Poisson solutions are checked by substitution into the original grid equations, and each program stops at the first failed check.

The numbers of vertices of each depth follow from Theorem~\ref{thm:depth} and Corollary~\ref{cor:count}. Write $[P]$ for $1$ if the condition $P$ holds and $0$ otherwise. By Theorem~\ref{thm:depth}(b), the number of vertices of depth $d\ge1$ on the $m\times n$ grid is $(m+1)(n+1)/g^2$ times the number $C_d$ of vertices of depth $d$ in the block $\{1,\dots,g-1\}^2$ of residues, and all other vertices have depth zero. In case~(c), $C_1=4b(g-2b)+[g\equiv2\ (\mathrm{mod}\ 4)]$ with $b=\lfloor(g+1)/4\rfloor$, and $C_d=0$ for $d\ge2$. In case~(d) the block carries the depths of the square of side $g-1$; for $g=2$ it is a single vertex of depth two. Let $g=2h\ge4$ and $t=\vTwo(g)$. A representative $(k,l)$ with $1\le k\le l\le h$ in Theorem~\ref{thm:depth}(d) stands for one vertex if $k=l=h$, for four if $k=l<h$ or $k<l=h$, and for eight if $k<l<h$. In row $k<h$, the pairs with $k<l\le h$ outside the exceptional family stand for $\rho_k=8(h-k)-4$ vertices if $k\not\equiv h\pmod2$, and for $\rho_k=4(h-k)-4[h\text{ even}]$ vertices if $k\equiv h\pmod2$. For $d\ge1$, Theorem~\ref{thm:depth}(d) and Corollary~\ref{cor:count} therefore give
\[
C_d=4(h-1)[d=t+2]+[d=t+1]+\sum_{k=1}^{h-1}\rho_k\,[d=t+1-\vTwo(k)]+C'_d,
\]
where the exceptional family contributes
\[
C'_d=\begin{cases}
8\,[d=1]\displaystyle\sum_{1\le k<h,\ k\text{ odd}}\Bigl\lfloor\frac{h-k}4\Bigr\rfloor,&h\text{ odd},\\[14pt]
8N_d+\displaystyle\sum_{1\le k<h,\ \vTwo(k)\in\{1,2\}}4(h-k)\,[d=t-2\vTwo(k)],&h\text{ even}.
\end{cases}
\]
The first square with exceptional vertices of positive depth and $8\mid k$ is the square of side $127$. There Corollary~\ref{cor:count} gives $N_1=32$, and the numbers of vertices of depths $0,1,\dots,9$ are
\[
640,\ 256,\ 0,\ 1148,\ 248,\ 2544,\ 992,\ 1984,\ 8065,\ 252;
\]
the $256$ vertices of depth one are the eight images of each of these $32$ pairs.

\subsection{Open questions}
Theorem~\ref{thm:depth} determines every depth. The only ingredients that we cannot write in closed form are the $2$-adic numbers $z_{k,1}$ and $z_{k,3}$ for $8\mid k$, which determine the valuations $c(k,l)=\vTwo\mathcal E_\infty(k,l)$ for odd $l>k$. These valuations vary irregularly with $l$; for $k=8$ and $l=9,11,\dots,39$ they are $8,8,11,9,9,10,8,8,8,8,9,10,10,9,8,8$, in accordance with $z_{8,1}\equiv1409$ and $z_{8,3}\equiv1971\pmod{2^{11}}$. More generally, $\mathcal E_\infty$ is a rational harmonic function on the quadrant, symmetric and vanishing on the boundary (Proposition~\ref{prop:limit}), with $\mathcal E_\infty(1,1)=17/3$, $\mathcal E_\infty(1,2)=34/3$, and $\mathcal E_\infty(2,2)=583/45$. It is determined by its first row. Is there a closed form for $\mathcal E_\infty$, or for the numbers $z_{k,1}$ and $z_{k,3}$?

At the odd primes the full group is known. In~\cite{rings}, $(K_{m,n})_{(p)}$ is determined for every odd prime $p$, and the proof computes the contribution of each local factor of the finite ring $K_{m,n}\otimes\Z_p$ separately \cite[Lemma~6.3 and \S\S6.5--6.6]{rings}. This also determines $(H_{m,n})_{(p)}$. Via~\eqref{eq:full-ring}, $K_{m,n}$ becomes a ring. As Akyar et al.\ observe \cite[\S1 and Figure~1]{rings}, the reflection $i\mapsto m+1-i$ acts on it as multiplication by the class of the corner $(m,1)$, because $P_{m-1}P_{i-1}\equiv P_{m-i}\pmod{P_m}$. The square of this class is $1$, and the same holds for the other reflection. For odd $p$ the average $e$ of the four products of the two reflections is therefore an idempotent of $K_{m,n}\otimes\Z_p$. It is $0$ or $1$ on each local factor, and $(H_{m,n})_{(p)}=e(K_{m,n}\otimes\Z_p)$ is the sum of the local factors on which $e=1$. The isomorphisms~\eqref{eq:ring} and~\eqref{eq:full-ring} are $\Z[X]$-linear when $X$ acts on arrays by the adjacency matrix of the first path, as their proofs show. Hence, by~\eqref{eq:ring}, these are the factors at the common roots $\mu\in\overline{\F}_p$ of $\overline P_m(X)$ and $\overline P_n(4-X)$ with $\overline f_m(\mu)=\overline f_n(4-\mu)=0$; conjugate roots give the same factor. For example, $(K_{2,5})_{(3)}\simeq\Z/3\Z\oplus\Z/9\Z$, while $(H_{2,5})_{(3)}\simeq\Z/9\Z$, so that $\nu_3L(2,5)=2$ and, by Corollary~\ref{cor:orbits}, the $3$-primary part of the group of orbits is $\Z/3\Z$. In particular, these local factors determine the odd part of Swanson's period $L(m,n)$, the exponent of $H_{m,n}$, and with it the odd part of the group of orbits. Akyar et al.\ also mention a doctoral thesis by D.~S. Tabares Vasquez (CINVESTAV, 2026, under review) that treats the order of the all-ones class at all primes \cite[\S7.7]{rings}; we have not been able to consult it. Can one express $\nu_pL(m,n)$ directly in terms of $m$, $n$, and $p$, as Corollary~\ref{cor:valuation} does for $p=2$?

\section*{Funding}
This research did not receive any specific grant from funding agencies in the public, commercial, or not-for-profit sectors.

\section*{Declaration of competing interest}
The author declares no competing interests.

\section*{Data availability}
Supplementary material S1 contains the verification programs, exact tables, the \mbox{$5\times17$} integer certificate, and the program that generates Figure~\ref{fig:depth}. Two strip recurrences independently recover the formula for $L(2,n)$ at even lengths in Section~\ref{sec:fold} and the width-three case of Corollary~\ref{cor:valuation} for every $n\ge1$. The README gives the commands to reproduce the computations.

\section*{Acknowledgments}
The author thanks Nikita Kalinin for proposing the original problem on odd wired rectangles.

\section*{Declaration of generative AI and AI-assisted technologies in the manuscript preparation process}
During the preparation of this work, the author used ChatGPT (OpenAI) and Claude (Anthropic) to help develop and check the proofs, to draft the verification programs of Supplementary material S1, and to revise the exposition. After using these tools, the author reviewed and edited the content as needed and takes full responsibility for the content of the published article.

\bibliographystyle{elsarticle-num}
\bibliography{references}
\end{document}